\documentclass[a4paper,reqno,12pt]{amsart}
\usepackage{mathrsfs}
\usepackage{txfonts}
\usepackage{amssymb}
\usepackage{amsfonts,amsmath,amsthm,amssymb,stmaryrd,esint,extarrows,chemarrow,esint,color,xcolor}
\usepackage[numbers,sort&compress]{natbib}
\usepackage{booktabs,tabularx}

\newtheorem{Theorem}{Theorem}[section]
\newtheorem{Lemma}{Lemma}[section]

\newtheorem{Remark}{Remark}[section]
\newtheorem{Corollary}{Corollary}[section]
\newtheorem{Definition}{Definition}[section]

\numberwithin{equation}{section}
\usepackage[left=1 in, right=1 in,top=1 in, bottom=1 in]{geometry}

\def\XXint#1#2#3{{\setbox0=\hbox{$#1{#2#3}{\int}$ }
\vcenter{\hbox{$#2#3$ }}\kern-.6\wd0}}

\DeclareMathOperator{\trace}{tr}
\DeclareMathOperator{\diver}{div}

\def\r2{\mathbb{R}^2}
\def\r3{\mathbb{R}^3}

\usepackage{hyperref}
\newcommand{\na}{\nabla}

\newcommand{\pa}{\partial}

\newcommand{\va}{\varepsilon}
\newcommand{\De}{\Delta}

\newcommand{\La}{{\Lambda}}
\newcommand{\Int}[1]{\int_{\mathbb{R}^n} #1 \, dx}
\newcommand{\Q}{\mathcal Q}
\newcommand{\C}{\mathcal C}
\newcommand{\G}{\mathcal G}
\newcommand{\R}{\mathbb{R}}
\newcommand{\F}{\mathbb{F}}
\newcommand{\I}{\mathbb{I}}
\newcommand{\M}{\mathbb{M}}
\newcommand{\HH}{\mathbb{H}}
\newcommand{\Div}{\operatorname{div}}

\def\le{\leq}
\def\ge{\geq}

\makeatletter
\@namedef{subjclassname@2020}{\textup{2020} Mathematics Subject Classification}
\makeatother

\allowdisplaybreaks
\begin{document}

\bibliographystyle{plain}

\title[S\MakeLowercase{trong solutions to the compressible magnetoviscoelastic system}]
{S\MakeLowercase{trong} \MakeLowercase{solutions to the compressible magnetoviscoelastic system with an external magnetic field}}


\author{Weicong Liang}
\address{Weicong Liang \newline School of Mathematical Sciences, Key Laboratory of Mathematical Foundation and Computation in Nonlinear Sciences of Guangdong Higher Education Institutes, South China Normal University, Guangzhou, Guangdong 510631, China}
\email{gerxcong@163.com}

\author{Yong Wang$^\ast$}
\address{Yong Wang \newline School of Mathematical Sciences, Key Laboratory of Mathematical Foundation and Computation in Nonlinear Sciences of Guangdong Higher Education Institutes, South China Normal University, Guangzhou, Guangdong 510631, China}
\email{wangyongxmu@163.com}

\author{Jianquan Yang}
\address{Jianquan Yang \newline School of Mathematical Sciences, Key Laboratory of Mathematical Foundation and Computation in Nonlinear Sciences of Guangdong Higher Education Institutes, South China Normal University, Guangzhou, Guangdong 510631, China}
\email{yangjianquanscnu@163.com}

\thanks{$^\ast$ Corresponding author: Yong Wang (wangyongxmu@163.com)}


\begin{abstract}
In this paper, we study the Cauchy problem for the 2D and 3D compressible magnetoviscoelastic equations with a prescribed external magnetic field. 
The initial data satisfy \((\rho_0-1,\mathbb F_0-\mathbb I)\in W^{1,q}(\mathbb R^n)\cap H^1(\mathbb R^n)\) with \(\inf_{x\in\mathbb R^n}\rho_0(x)>0\) and \((u_0,\nabla M_0)\in H^2(\mathbb R^n)\), where \(2<q<\infty\) for \(n=2\) and \(3<q\leq6\) for \(n=3\).
First, we establish the existence and uniqueness of the local strong solution without vacuum by the Schauder-Tychonoff fixed-point theorem.
Second, we derive a Serrin-type blow-up criterion in terms of the upper bounds of $\rho$ and $\mathbb{F}$ and the Serrin norms of $\nabla M$. When $n=3$, an additional Serrin bound on $u$ is required.
Third, with this blow-up criterion, we prove the global existence and uniqueness of the strong solution near equilibrium provided that the initial perturbation and the external magnetic field in \(L^2(0,\infty;H^2(\mathbb R^n))\) are sufficiently small. 
\end{abstract}

\keywords{Compressible magnetoviscoelastic equations; Strong solutions; Local existence; Blow-up criterion; Global existence.}
\subjclass[2020]{76A10; 76N10; 35Q35; 35B44}

\maketitle

\section{Introduction}
Magnetoelasticity describes the coupling between mechanical deformation and magnetization: an applied magnetic field can deform a material, while mechanical deformation can change its magnetization.
This coupling enables a wide range of applications for magnetoelastic materials, such as magnetic actuators \cite{bib2},  magnetoelastic resonance sensors \cite{bib3}, and ultrasonic transducers \cite{bib1}. 
Early models of magnetoelasticity were developed by Brown \cite{Brown} and Tiersten \cite{Tiersten1,Tiersten2}. Subsequent studies considered both static and quasistatic problems.
DeSimone and Dolzmann~\cite{DeSimone} proved the existence of energy minimizers in 2D case; see also~\cite{James}. Kru\v{z}\'ik, Stefanelli and Zeman~\cite{KruAk} established the existence of energetic solutions for a quasistatic rate-independent model of the incompressible magnetoelasticity.

The Landau-Lifshitz-Gilbert (LLG) equation provides a standard description of the dynamics of magnetization, which has been widely studied; see \cite{bib7,bib8,bib9,LLG2,LLG5,LLG3}.
Coupling the LLG equation with the viscoelastic system yields the magnetoviscoelastic system, which describes the dynamics of magnetoelastic materials with both viscous and elastic effects.
The major difficulty in formulating such coupled models is that elasticity is naturally described in the reference configuration, whereas magnetization is usually defined in the current configuration.
One approach to overcoming this difficulty is to introduce a small-strain assumption, which allows the distinction between the reference and current configurations to be neglected; see~\cite{chipot,carbou}. Another strategy is to express the magnetization in the reference configuration \cite{James,DeSimone}, provided that the deformation map is invertible.

To describe both effects in the same configuration, Forster \cite{bib4} followed the ideas of \cite{liu} and derived a nonlinear magnetoelastic model in the current configuration through an energetic variational approach.
Very recently, Guo et al. \cite{guo2026} applied this approach to derive the compressible Navier-Stokes/Landau-Lifshitz-Gilbert (NS-LLG) model for magnetoelastic materials, i.e., the compressible magnetoviscoelastic system.

In this paper, we consider the following compressible magnetoviscoelastic system:
\begin{equation}\label{eq1}
\left\{
\begin{aligned}
& \partial_t \rho + \diver (\rho u) = 0, \\
& \rho(\partial_t u + u \cdot \nabla u) + \nabla\left(P(\rho) - A|\nabla M|^2 + \mu_0 M \cdot H_{\rm ext}\right) \\
& \quad = \mu\Delta u + (\mu+\xi)\nabla\diver u + \diver(\rho \mathbb{F} \mathbb{F}^\top) - 2A\diver(\nabla M \odot \nabla M) + \mu_0(\nabla H_{\rm ext})^\top M, \\
& \partial_t \mathbb{F} + u\cdot\nabla\mathbb{F} = \nabla u \mathbb{F}, \\
& \partial_t M + u\cdot\nabla M = 2A\lambda\Delta M + \lambda\mu_0 H_{\rm ext} + \Gamma(M)M - \gamma M\times(2A\Delta M + \mu_0 H_{\rm ext}), \\
& |M(t,x)| = 1, (t,x) \in \mathbb{R}^+ \times \mathbb{R}^n, n=2,3.
\end{aligned}
\right.
\end{equation}
In \eqref{eq1}, ${\rho}(t, x)>0$ is the density, $u(t, x) \in \mathbb{R}^n$ is the velocity field, $P(t,x) \in C^2(0,\infty)$ is the pressure, which is a strictly
increasing convex function of the density.
\(\mathbb{F}(t, x)\in\mathbb{M}^{n\times n}\) (the set of \(n\times n\) matrices with positive determinants) is the deformation gradient,
and \({M}(t, x)\in\mathbb{R}^{3}\) is the magnetization. The external magnetic field $H_{\rm ext}(t,x)$ is a prescribed vector-valued function and the Lagrangian multiplier $\Gamma(M)$ is given by $\Gamma(M) = 2\lambda A|\nabla M|^2 - \lambda\mu_0 M\cdot H_{\rm ext}$. 
The tensor $\nabla M \odot \nabla M$ is defined by ${(\nabla {M}\odot\nabla {M})}_{ij}=\partial_i{M}_k\cdot\partial_j{M}_k$, where the summation over the repeated index $k$ is understood.
The physical parameters in \eqref{eq1} satisfy
\begin{align*}
  \gamma>1,\ A>0,\ \lambda>0,\, \mu_0>0,\ \mu>0,\ \mu+\xi>0.
\end{align*}

We impose the following initial and far-field conditions on system~\eqref{eq1}:
\begin{equation}\label{2}
\begin{cases}
(\rho,u,\mathbb{F},M)(0,x)=(\rho_0,u_0,\mathbb{F}_0,M_0)(x), & x\in\mathbb R^n,\\
(\rho,u,\mathbb{F},M)(t,x)\to(1,0,\mathbb{I},M_u), & |x|\to\infty,\quad t\geq0,\\
|M_0(x)|=1, & x\in\mathbb R^n,
\end{cases}
\end{equation}
where $\mathbb{I}$ is the $n\times n$ identity matrix and $M_u$ is some fixed unit vector.
The geometric condition $\eqref{2}_3$ for magnetization is known as the Heisenberg constraint; see \cite{bib10,bib4}. Lemma \ref{Mmochang} ensures that this property is preserved throughout the existence time, provided it is initially valid. 

There have been many results on magnetoviscoelastic flows, mainly focusing on the incompressible case.
Bene\v{s}ov\'{a} et al.\ \cite{bib10} constructed global weak solutions on the smooth bounded domains $\Omega$ in 2D case under a smallness condition involving the initial energy. Their model contains an artificial diffusion term $\kappa\Delta \mathbb{F}$ with $\kappa>0$ in the equation for $\mathbb{F}$. Later, Kalousek, Kortum and Schl\"omerkemper \cite{bib12} extended this analysis by including the stray-field energy and relaxing the assumptions on the elastic energy density; they also established local strong solutions and weak-strong uniqueness. For the case $\kappa=0$, Zhao \cite{Zhao} proved the local well-posedness and blow-up criteria on the periodic domains $\mathbb{T}^n~(n=2, 3)$, with the LLG equation replaced by a gradient-flow equation for $M$ involving a Ginzburg-Landau penalization. 
The artificial diffusion and the Ginzburg-Landau penalization are introduced to address, respectively, the lack of smoothing for the deformation gradient and
the difficulty of handling the constraint
$|{M}|=1$ in approximation schemes at low regularity.
For the case $\kappa=0$ with the constraint $|M|=1$ preserved,  Kalousek and Schl\"omerkemper \cite{kalousek} established the global dissipative solutions for large initial data on bounded domains in both 2D and 3D cases.
In the classical solution framework, Jiang, Liu and Luo \cite{bib13} developed a nonlinear iteration that preserves the magnetic constraint and proved the local well-posedness in $\mathbb{R}^n (n=2,3)$ with large initial data. They further obtained global small solutions near equilibrium when the external magnetic field vanishes.
Subsequently, Wang, Yang and Yuan~\cite{2025Wang} derived a blow-up criterion involving $\|\nabla u\|_{L^1(0,T ;L^\infty)}+\|\nabla {M}\|_{L^2(0,T; L^\infty)}$ and then proved the global existence with small perturbations. In particular, the smallness assumptions on the initial data are weaker than those in~\cite{bib13}. They also investigated the global well-posedness under small-strain assumptions and the weak-strong uniqueness.
More recently, Liang, Wang and Yang~\cite{2026Liang} proved the local existence and uniqueness of the strong solution to the inhomogeneous incompressible magnetoviscoelastic system in $\mathbb{R}^n (n=2,3)$.
For the compressible case, Guo et al.~\cite{guo2026} established the local well-posedness on $\mathbb{T}^3$ and the global well-posedness for small perturbations near equilibrium in the absence of an external magnetic field.
For more discussions on magnetoviscoelastic flows, we refer to \cite{struwe,bib14,li2026decay} and the references cited therein.

When the external magnetic field is absent and the magnetization is constant, system~\eqref{eq1} reduces to the compressible viscoelastic equations of Oldroyd-B type,
whose well-posedness has been extensively studied.
For large initial data away from vacuum, Hu and Wang~\cite{bib6} proved the local existence and uniqueness of the strong solution in $\mathbb{R}^3$.
Later, Tang and Wang~\cite{tang2015} obtained the unique local strong solution with vacuum in 3D bounded domains, provided that the initial data satisfy a suitable compatibility condition.
For the multi-dimensional case, Qian and Zhang~\cite{bib43} proved local well-posedness in critical $L^p(1<p\leq n)$ Besov spaces with the initial density bounded away from zero. They also established global well-posedness for small perturbations near equilibrium in the $L^2$ Besov framework.
A similar global existence result was also obtained independently by Hu and Wang~\cite{hu2011global}. 
Pan and Xu~\cite{pan2019global} subsequently extended these global results to the critical $L^p$ framework and obtained optimal decay estimates. 
In the Sobolev framework, Hu and Wu~\cite{hu2013decay} proved the global existence for small $H^2$ perturbations in $\mathbb{R}^3$ and obtained optimal decay rates under an additional $L^1$ assumption on the initial perturbations.
It is worthy to note that Zhu~\cite{Zhu2022} proved global existence of classical solutions near equilibrium in $\R^3$ without structure assumptions on \(\mathbb{F}\).
Later, Huang, Liu and Zhu~\cite{HuangLiuZhu2026} developed the approaches in \cite{Zhu2022} and obtained uniform-in-time $H^2$ bounds for the density and deformation gradient under additional $L^1$ assumptions on the initial data.
For the initial-boundary value problem in a 3D bounded domain, Hu and Wang~\cite{hu2015boundary} established the global existence of strong solutions near equilibrium by means of the \(L^p\)–\(L^q\) maximal regularity theory. In particular, they obtained uniform $W^{1,q}$ estimates for both the density and the deformation gradient with $q>3$.
For further results on compressible viscoelastic flows and their incompressible counterparts, we refer to
~\cite{bib5,lei2005limit,bib42,bib41,bib40,lin2008boundary,bib15,bib16,PanXuZhu2022,hu2025affine} 
and the references cited therein.

\textit{Main contributions of this paper.}
In this paper, we study the Cauchy problem~\eqref{eq1}--\eqref{2} in $\R^n$ $(n=2,3)$ with a prescribed external magnetic field.
In \cite{guo2026}, they considered the periodic problem in $\mathbb{T}^3$ with initial data satisfying
\begin{align*}
  ({\rho}_{0}, \mathbb{F}_{0},u_{0}, \nabla {M}_{0}) \in H^k(\mathbb{T}^{3}),~ k\geq 3.
\end{align*}
Here, we establish the local existence, blow-up criterion and global existence under the same regularity assumptions on the initial data, namely,
\begin{align*}
  ({\rho}_{0}-1, \mathbb{F}_{0}-\mathbb{I}) \in W^{1,q}(\mathbb{R}^{n}) \cap H^1(\mathbb{R}^{n}), \quad (u_{0}, \nabla {M}_{0})\in H^{2}(\mathbb{R}^{n}),
\end{align*}
where $q\in(2,\infty)$ for $n=2$ and $q\in(3,6]$ for $n=3$. 

Our first goal is to prove the local existence and uniqueness of the strong solution to \eqref{eq1} away from vacuum.
Following the fixed-point argument in \cite{bib6},
we first linearize system~\eqref{eq1} (see \eqref{eq3.1}) and then establish the existence of $\rho$, $\mathbb{F}$ and $M$ with a given velocity field $v$. After that, we solve the linearized momentum equation for $u$, thereby defining a mapping $\mathcal H:v\mapsto u$. 
To employ the Schauder-Tychonoff fixed-point theorem, inspired by \cite{Zelik2013}, we estimate the differences of two solutions with the weight $\omega(x)=e^{-\sqrt{1+|x|^2}}$, which gives the continuity of the map $v\mapsto u$ in $L^2_{\rm loc}((0,T)\times\R^n)$ (see Section \ref{subsec_2.5}).

A main difficulty lies in obtaining the higher regularity of $u$ in the presence of $H_{\rm ext}$ (in Section 2.4). In \cite{bib6}, they set \(t=0\) in the momentum equation to bound \(\|\sqrt{\rho_0}\,\partial_tu(0)\|_{L^2}\) in terms of the initial data.
In our system, the same calculations would require \(H_{\rm ext}(0)\). Formal time differentiation of the momentum equation would also introduce \(\partial_tH_{\rm ext}\). But the assumption \(H_{\rm ext}\in L^\infty(0,T;H^2)\) gives neither an initial trace nor a bound on its time derivative.
To overcome these issues, we introduce 
\begin{align*}
  w = \partial_t u - h, \quad h=\rho^{-1}(A\nabla|\nabla M|^2
  -2A\operatorname{div}(\nabla M\odot\nabla M)
  -\mu_0(\nabla M)^{\mathsf T}H_{\rm ext}).
\end{align*}
Then, $\eqref{eq3.1}_2$ can be rewritten as 
\begin{align*}
  \rho w-\mu\Delta u-(\mu+\xi)\nabla\diver u=-\rho v\cdot\nabla v-\nabla P(\rho)
  +\diver(\rho\mathbb F\mathbb F^{\mathsf T}).
\end{align*}
Thus, the initial value for $w$ comes from $\rho_0$, $u_0$, and $\mathbb{F}_0$. Hereafter, we can use time difference quotients to justify the formal time differentiation of this equation. With the regularities of $\rho$ and $M$ established in Lemmas~\ref{density} and \ref{LLG}, one can obtain the regularity of $\partial_t u$.


Our second goal is to establish a Serrin-type blow-up criterion for strong solutions.
For the compressible viscoelastic equations, Wang and Yang \cite{wang2026blowup} derived a blow-up criterion involving only the upper bounds of \(\rho\) and \(\mathbb F\) in 2D case with positive far-field density. In 3D case, they further required a Serrin-type condition on \(\sqrt{\rho}u\).
In this paper, under the upper bounds of \(\rho\) and \(\mathbb F\), we impose a Serrin-type condition on \(\nabla M\) in two dimensions and on both \(u\) and \(\nabla M\) in three dimensions.
Since the non-vacuum case is considered here, we point out that the assumption \eqref{det_init} is needed to obtain a positive lower bound for the density (see \eqref{rho_inv_bound}).
Because we consider the Serrin-type assumption on \(u\) instead of the BKM-type (\(\|\nabla u\|_{L^1(0,T^*;L^\infty)}\)), we can not derive the positive lower bound for the density from the continuity equation directly.
For the Cauchy problem with non-vacuum far fields, in \cite{wang2026blowup} and \cite{2025Wang}, they imposed \(\operatorname{div}(\rho_0\mathbb F_0^\top)=0\) to derive the basic energy estimate. Here we do not require this condition. Thanks to the positive lower bound for the density obtained, we can deal with the additional term as follows (see \eqref{eq:guodu3}):
\begin{align*}
  -\int_{\mathbb{R}^n}\rho\mathbb{H}^\top:\nabla u\,dx - \int_{\mathbb{R}^n}(\rho-1)\diver u\,dx \leq
  \frac{\mu}{4}\|\nabla u\|_{L^2}^2 + C_1\int_{\mathbb{R}^n}\big(\rho|\mathbb{H}|^2 + G(\rho)\big)\,dx.
\end{align*}
Another difficulty is obtaining the \(W^{1,q}\) estimates for \(\rho-1\) and \(\mathbb{F}-\mathbb{I}\). Following the ideas in \cite{SunWangZhang2011,du2014blowup}, we decompose the velocity \(u\) as \(u=v+w\), where \(v\) and \(w\) solve the following two Lamé systems, respectively, (see \eqref{v_def} and \eqref{w_def})
\begin{equation*}
-\mu\Delta v - (\mu+\xi)\nabla\diver v = -\diver\Theta
\end{equation*}
and
\begin{equation*}
-\mu\Delta w - (\mu+\xi)\nabla\diver w
 = -\rho\dot{u} + A\nabla|\nabla M|^2 - 2A\diver(\nabla M\odot\nabla M) - \mu_0(\nabla M)^\top H_{\mathrm{ext}}.
\end{equation*}
Under the upper bounds on \(\rho\) and \(\mathbb{F}\), one can obtain a logarithmic estimate for \(\nabla v\) (see \eqref{eq:nabla_v_log}). In our case, the equation for \(w\) contains additional terms \(A\nabla|\nabla M|^2 - 2A\diver(\nabla M\odot\nabla M) - \mu_0(\nabla M)^\top H_{\mathrm{ext}}\). Thus, the estimate of \(\nabla^2w\) also requires higher-order estimates of \(M\).
Notice that the estimate of \(\dot u\) involves \(\nabla M_t\), while the estimate of \(\nabla M_t\) involves \(u_t\). To overcome this, we estimate \(\dot u\) and \(M_t\) together and derive the desired estimate (see the proof of Lemma \ref{lem_44}):
\begin{equation*}
\sup_{0\le t\le T}\int_{\mathbb{R}^n}\big(\rho|\dot{u}|^2 + |\nabla M_t|^2\big)\,dx + \int_0^T\big(\|\nabla\dot{u}\|_{L^2}^2 + \|\Delta M_t\|_{L^2}^2\big)\,dt \le C_1,
\end{equation*}
which further yields (see \eqref{est_cor42})
\begin{equation*}
\sup_{0\le t\le T}\|\nabla\Delta M\|_{L^2} + \int_0^T\big(\|\nabla w\|_{L^\infty}^2 + \|\nabla^2 w\|_{L^q}^2\big)\,dt \le C_1.
\end{equation*}
Combining the above estimate and \eqref{eq:nabla_v_log} gives the desired \(W^{1,q}\) estimates.

Our final result focuses on the global existence of strong solutions provided that the initial perturbation and $\|H_{\rm ext}\|_{L^2(0,\infty;H^2(\R^n))}$ are small. We keep the same regularity of the initial data as in Theorem~\ref{th11}. By using the above blow-up criterion, we prove the existence of global solutions near $(1,0,\I,M_u)$.
The main difficulty is deriving uniform \(W^{1,q}\) bounds for \(a=\rho-1\) and \(\mathbb{H}=\mathbb{F}-\mathbb{I}\). For compressible viscoelastic flows in a 3D bounded domain, the authors in~\cite{hu2015boundary} used conservation laws and Poincar\'e's inequality to control the $L^q$ norms of \((a,\mathbb{H})\) by those of their gradients. But Poincar\'e's inequality can not be used in the whole space. Here, we use the basic $L^2$ energy estimate together with the embedding $H^1\hookrightarrow L^q$ to control the $L^q$ norms. To estimate the gradients, we need to prove that
\begin{align*}
\int_0^T\!\big(\|\nabla a\|_{L^r}^2+\|\nabla\HH\|_{L^r}^2+\|\nabla^2u\|_{L^r}^2\big)\,dt\le C,\qquad r=2,q.
\end{align*}
Since neither \(a\) nor \(\mathbb H\) has a diffusion term, we have to use their coupling with the momentum equation to derive the above estimates. Compared with the compressible viscoelastic equations, the momentum equation \(\eqref{eq1}_2\) contains an additional magnetic force. We first estimate this force in \(L^2(0,T;L^r)\) as in \cite{2025Wang} (see Lemma \ref{lem_52}). Then, it remains to derive the dissipation of \(a\) and \(\mathbb H\) from their coupling with \(u\). For this purpose, we treat the low and high frequencies separately.
At low frequencies, inspired by the ideas in \cite{Zhu2022}, we introduce the effective flux \(\G=\Div\HH-c_0\nabla a\) (see Lemma \ref{lem:lowfreq}) and then use the constraints \eqref{struct} together with div-curl identities (see Lemma \ref{lem:divcurl}) to obtain the estimates for \(\nabla a^\ell\) and \(\nabla\mathbb H^\ell\).
At high frequencies, following \cite{pan2019global}, we introduce two effective velocities (see Lemmas \ref{lem:high_a}--\ref{lem:high_E})
\begin{align*}
w=\Q u^h+\frac{1+c_0}{\nu_0}\nabla(-\Delta)^{-1}a^h,\qquad
Z=u^h+\frac1\mu\Delta^{-1}\Div\HH^h.
\end{align*}
In the related work \cite{2025Wang}, they introduced $\omega=\Delta u+\mu^{-1}\Div\HH$ to estimate the dissipation of $\HH$. Our choice of $Z$ gives $\Delta Z=\omega^h$. 
But in the compressible case, the equation for $Z$ also contains $(\mu+\xi)\nabla\Div u^h-c_0\nabla a^h$, which we must also handle.
With these two effective velocities, we obtain the damping terms $a^h$ and $\mathbb{H}^h$ (see \eqref{eq:w} and \eqref{eq:Z}). Together with the maximal \(L^2(0,T;L^r)\) regularity for \(w\) and \(Z\), this gives the desired high-frequency estimates.

Before presenting the main results of this paper, we introduce some notations 
and the definition of strong solutions to the system~\eqref{eq1}--\eqref{2}.

\noindent
\textbf{Notations.}
Let $n=2,3$. For $1\leq p \leq\infty$ and $k\in\mathbb N$, we denote the standard Lebesgue and Sobolev spaces by
\begin{align*}
  L^p=L^p(\mathbb R^n), \quad W^{k,p}=W^{k,p}(\mathbb R^n), \quad H^k=W^{k,2}.
\end{align*}
Given a Banach space $X$ and $T>0$, the space $L^p(0,T;X)$ consists of all strongly measurable functions $f:[0,T]\to X$ with the norm
\begin{align*}
\|f\|_{L^p(0,T;X)}=
\begin{cases}
\displaystyle\left(\int_0^T\|f(t)\|_X^p\,dt\right)^{1/p}, & 1\le p<\infty,\\[4pt]
\displaystyle\operatorname*{ess\,sup}_{0<t<T}\|f(t)\|_X, & p=\infty.
\end{cases}
\end{align*}
We write $C([0,T];X)$ for the space of continuous $X$-valued functions, endowed with the norm 
\begin{align*}
\|f\|_{C([0,T];X)}=\sup_{0\le t\le T}\|f(t)\|_X.  
\end{align*}
We also set $Q_T=[0,T]\times\R^n$ and identify $L^2(Q_T)$ with $L^2(0,T;L^2)$.
For simplicity, we write
\begin{align*}
    \|(f_1,f_2)\|_X
    :=\left(\|f_1\|_X^2+\|f_2\|_X^2\right)^{\frac{1}{2}},\quad
    \|f\|_{X\cap Y}:=\|f\|_X+\|f\|_Y,
\end{align*}
where $X$ and $Y$ are Banach spaces. 
For any vectors $u=(u_i)_{1\leq i\leq n}$ and $v=(v_i)_{1\leq i\leq n}$ in $\R^n$, and two matrices $\mathbb{M}=(m_{ij})_{1\leq i,j\leq n}$ and $ \mathbb{N}=(n_{ij})_{1\leq i,j\leq n}$ in $\R^{n \times n}$, we use the following notation:
\begin{align*}
    &(\nabla u)_{ij}=\partial_j u_i,\qquad
    (u\cdot\nabla v)_i=u_k\partial_kv_i,\qquad
    (u\otimes v)_{ij}=u_iv_j,\\
    &(\nabla u\mathbb M)_{ij}=\partial_k u_i m_{kj},\qquad
    (\operatorname{div}\mathbb M)_i=\partial_jm_{ij},\qquad
    \mathbb M:\mathbb N=\operatorname{tr}(\mathbb M^\top\mathbb N)=m_{ij}n_{ij}.
\end{align*}
The material derivative of \(f\) is denoted by 
\begin{align*}
  \dot{f}:=\frac{Df}{Dt}=\partial_t f+u\cdot\nabla f.
\end{align*}
We denote by $\mathcal F$ and $\mathcal F^{-1}$ the Fourier transform and its inverse, respectively. For any Schwartz function $f$ on $\R^n$, we write
\begin{align*}
    \widehat f(\eta)=\mathcal Ff(\eta)
    &:=\frac{1}{(2\pi)^{n/2}}\int_{\R^n}e^{-ix\cdot\eta}f(x)\,dx,\\
    \mathcal F^{-1}f(x)
    &:=\frac{1}{(2\pi)^{n/2}}\int_{\R^n}e^{ix\cdot\eta}f(\eta)\,d\eta.
\end{align*}
Throughout this paper, $C$ denotes a generic positive constant that may vary from line to line.

\begin{Definition}\label{def1}
  Let $n=2, 3$. For some constant $T>0$, a quadruple $({\rho}, u, \mathbb{F}, {M})$ is called a strong solution to the Cauchy problem \eqref{eq1}--\eqref{2} on $[0, T]$, if for some constant $q$ satisfying
  \begin{align}\label{qq}
  \begin{cases}
    q \in (2, \infty), \quad &n = 2,\\
    q \in (3,6], \quad &n = 3,
  \end{cases}
\end{align}
it holds that
\begin{align}\label{regu}
  \begin{cases}
{\rho}-1 \in C\Big([0,T]; W^{1,q}(\mathbb{R}^n) \cap H^1(\mathbb{R}^n)\Big), ~~ {\partial_t \rho} \in L^\infty\Big(0,T; L^q(\mathbb{R}^n) \cap L^2(\mathbb{R}^n)\Big), \\
\mathbb{F} - \mathbb{I} \in C\Big([0,T]; W^{1,q}(\mathbb{R}^n) \cap H^1(\mathbb{R}^n)\Big), ~~ \partial_t\mathbb{F} \in L^\infty\Big(0,T; L^q(\mathbb{R}^n) \cap L^2(\mathbb{R}^n)\Big), \\
u \in C\Big([0,T]; H^2(\mathbb{R}^n)\Big) \cap L^2\Big(0,T; H^2(\mathbb{R}^n) \cap W^{2,q}(\mathbb{R}^n)\Big), ~~\\ \partial_t u \in L^\infty\Big(0,T; L^2(\mathbb{R}^n)\Big) \cap L^2\Big(0,T; H^1(\mathbb{R}^n)\Big), \\
\nabla {M} \in C\Big([0,T]; H^2(\mathbb{R}^n)\Big) \cap L^2\Big(0,T; H^3(\mathbb{R}^n)\Big), ~~ |{M}| = 1 ~ \text{in} ~ [0,T] \times \mathbb{R}^n,\\
\nabla {\partial_t M} \in L^\infty\Big(0,T; L^2(\mathbb{R}^n)\Big) \cap L^2\Big(0,T; H^1(\mathbb{R}^n)\Big);
  \end{cases}
\end{align}
and $({\rho}, u, \mathbb{F}, {M})$ satisfies \eqref{eq1}--\eqref{2} a.e.\ in $[0,T] \times \mathbb{R}^n$.
\end{Definition}

Our first result is the local existence and uniqueness of the strong solution, which is stated as follows:
\begin{Theorem}[\textbf{Local solutions}]\label{th11}
  Let \(n = 2,3\) and  $q$ be some constant satisfying~\eqref{qq}. Assume that
\begin{align*}
  ({\rho}_{0}-1, \mathbb{F}_{0}-\mathbb{I}) \in W^{1,q}(\mathbb{R}^{n}) \cap H^1(\mathbb{R}^{n}), \quad (u_{0}, \nabla {M}_{0})\in H^{2}(\mathbb{R}^{n})
\end{align*}
satisfying $\eqref{2}$, $\alpha \leq {\rho}_0 \leq \beta$ for positive constants $\alpha, \beta$, and $H_{\rm ext} \in L^\infty(0,T; H^2(\mathbb{R}^n))$ for some ${T} > 0$.
Then there exist positive constants \(\tilde{T}\), $\tilde{\alpha}$,  and $\tilde{\beta}$ depending only on the initial data and $H_{\rm ext}$, such that the Cauchy problem \eqref{eq1}--\eqref{2} admits a unique strong solution $({\rho}, u, \mathbb{F}, {M})$ on the time interval $[0, \tilde{T}]$ satisfying
$\tilde{\alpha} \leq {\rho} \leq \tilde{\beta}$
and the regularities in~\eqref{regu}.
\end{Theorem}

\begin{Remark}
  The assumptions on the initial data in Theorem~\ref{th11} are weaker than those in \cite{guo2026}.
  The regularity framework in Definition~\ref{def1} is commonly used in the study of several other models, such as Navier-Stokes equations, viscoelastic flows, magnetohydrodynamics models, and liquid crystal systems; see \cite{HuangLi2013, bib6, huang2012strong}.
\end{Remark}

\begin{Remark}
The restriction on $q$ in~\eqref{qq} is standard in the local well-posedness theory for compressible flows in the Sobolev framework; see \cite{cho2006, bib6, huang2012strong, ChenZang2017}. Specifically, the constraint $q > n$ ensures the Sobolev embedding $W^{1,q}(\mathbb{R}^n) \hookrightarrow L^\infty(\mathbb{R}^n)$, which is essential for controlling the $L^\infty$-norm of  $\mathbb{F}$. 
Besides, the upper bound $q \leq 6$ for $n=3$ comes from the  embedding $H^1(\mathbb{R}^n) \hookrightarrow L^q(\mathbb{R}^n)$ (when $n=2$, this embedding holds for any $q>2$), which is used to bound the $L^q$-norm of the right-hand side of the momentum equation. For instance, to obtain \eqref{examp1}, we need to estimate the magnetic terms as follows:
\begin{align*}
&\|\nabla|\nabla M|^2\|_{L^q}
+\|\diver(\nabla M\odot\nabla M)\|_{L^q}
+\|(\nabla M)^{\mathsf T}H_{\rm ext}\|_{L^q}\notag\\
&\quad\leq
C\|\nabla M\|_{L^\infty}\|\nabla^2M\|_{L^q}
+C\|\nabla M\|_{L^q}\|H_{\rm ext}\|_{L^\infty}\leq
C\|\nabla M\|_{H^2}^2
+C\|\nabla M\|_{H^2}\|H_{\rm ext}\|_{H^2},
\end{align*}
where we also use the embedding $H^2(\mathbb{R}^n) \hookrightarrow L^\infty(\mathbb{R}^n)$ for $\nabla M$ and $H_{\rm ext}$.
\end{Remark}

Our second result gives a blow-up criterion of strong solutions:
\begin{Theorem}[\textbf{Blow-up Criterion}]\label{Blowup}
  Let $n=2,3$ and $q$ be some constant satisfying \eqref{qq}. Suppose that 
  \begin{equation*}
  (\rho_0-1,\mathbb{F}_0-\mathbb{I}) \in W^{1,q}(\mathbb{R}^n)\cap H^1(\mathbb{R}^n), \quad (u_0,\nabla M_0)\in H^2(\mathbb{R}^n)
  \end{equation*} satisfying \eqref{2}, $\alpha \leq \rho_0 \leq \beta$, and
\begin{equation}\label{det_init}
\rho_0 \det \mathbb{F}_0 = 1.
\end{equation}
Assume further that for any $T>0$, the external magnetic field satisfies
\begin{equation}\label{Hext_reg}
H_{\mathrm{ext}} \in L^\infty(0,T; H^2(\mathbb{R}^n)), \qquad \partial_t H_{\mathrm{ext}} \in L^2(0,T; L^2(\mathbb{R}^n)).
\end{equation}
Let $(\rho,u,\mathbb{F},M)$ be the unique strong solution to \eqref{eq1}--\eqref{2} on $[0,T^*)$ given by Theorem~\ref{th11}, where $0 < T^* < \infty$ is the maximal existence time. Then
\begin{equation}\label{blowup_cond}
\begin{cases}
\displaystyle\lim_{T\to T^*} \Big(\|(\rho-1, \mathbb{F}-\mathbb{I})\|_{L^\infty(0,T; L^\infty(\mathbb{R}^2))} + \|\nabla M\|_{L^{s_1}(0,T; L^{r_1}(\mathbb{R}^2))}\Big) = \infty, & n=2,\\[8pt]
\displaystyle\lim_{T\to T^*} \Big(\|(\rho-1, \mathbb{F}-\mathbb{I})\|_{L^\infty(0,T; L^\infty(\mathbb{R}^3))} + \|u\|_{L^{s_2}(0,T; L^{r_2}(\mathbb{R}^3))} + \|\nabla M\|_{L^{s_3}(0,T; L^{r_3}(\mathbb{R}^3))}\Big) = \infty, & n=3,
\end{cases}
\end{equation}
where $r_i$ and $s_i$ ($i=1,2,3$) satisfy
\begin{equation}\label{serrin}
\frac{2}{s_i} + \frac{n}{r_i} \le 1, \qquad 2 \le s_i \le \infty, \qquad n < r_i \le \infty.
\end{equation}
\end{Theorem}

Our third result states the global solutions with small perturbations:
\begin{Theorem}[\textbf{Global solutions}]\label{Globalexi}
  Let \(n=2,3\) and \(q\) be some constant satisfying \eqref{qq}. Assume that
\begin{align*}
  ({\rho}_{0}-1, \mathbb{F}_{0}-\mathbb{I}) \in W^{1,q}(\mathbb{R}^{n}) \cap H^1(\mathbb{R}^{n}), \quad (u_{0}, \nabla {M}_{0})\in H^{2}(\mathbb{R}^{n})
\end{align*}
satisfying $\eqref{2}$, $\alpha \leq \rho_0 \leq \beta$, and 
\begin{equation}\label{struct}
\rho_0 \det \mathbb{F}_0 = 1, \quad \diver({\rho_0}\mathbb{F}_0^{\top})=0, \quad \mathbb{F}_0^{lj}\pa_l\mathbb{F}_0^{ik}=\mathbb{F}_0^{lk}\pa_l\mathbb{F}_0^{ij}.
\end{equation}
Suppose further that $H_{\rm ext}\in L^2(0,\infty;H^2(\R^n))$ and that, for every $T>0$,
\begin{align*}
H_{\rm ext}\in L^\infty(0,T;H^2(\R^n)),\qquad
\partial_t H_{\rm ext}\in L^2(0,T;L^2(\R^n)).
\end{align*}
Set
\begin{align*}
\varpi=\|(a_0,\HH_0)\|_{W^{1,q}(\R^n)\cap H^1(\R^n)}+\|(u_0,\nabla M_0)\|_{H^2(\R^n)}.
\end{align*}
Then there exist constants $\varepsilon_0,C>0$, depending only on $n$, $q$, $P'(1)$ and local $C^2$ bounds for $P$ near $1$, such that if
\begin{equation}\label{eq:small_ic}
\varpi+\|H_{\rm ext}\|_{L^2(0,\infty;H^2(\R^n))}\le \varepsilon_0,
\end{equation}
the Cauchy problem \eqref{eq1}--\eqref{2} admits a unique global strong solution $(\rho,u,\F,M)$ satisfying \eqref{regu} on $[0,T]$ for every $T>0$, together with
\(\frac12\le \rho(t,x)\le \frac32.\)
Moreover, for all $T>0$,
\begin{equation}\label{eq:global_bound}
\begin{aligned}
&\sup_{0\le t\le T}\Big(\|(\rho-1,\mathbb{F}-\mathbb{I})(t)\|_{W^{1,q}(\R^n)\cap H^1(\R^n)}
+\|u(t)\|_{H^1(\R^n)}+\|\nabla M(t)\|_{H^2(\R^n)}\Big)\\
&\quad+\|\nabla u\|_{L^2(0,T;L^2(\R^n))}
+\|\nabla^2 M\|_{L^2(0,T;H^2(\R^n))}+\|(\nabla \rho,\nabla\mathbb{F},\nabla^2 u)\|_{L^2(0,T;L^2(\R^n)\cap L^q(\R^n))}\\
&\quad\le C\Big(\varpi+\|H_{\rm ext}\|_{L^2(0,\infty;H^2(\R^n))}\Big).
\end{aligned}
\end{equation}
\end{Theorem}

The rest of this paper is arranged as follows. 
In Section 2, we establish the local existence and uniqueness of the strong solution by a fixed-point argument and energy estimates. Next, in Section 3, we establish a blow-up criterion. Finally, Section 4 is devoted to the global existence of strong solutions for small initial perturbations and the external magnetic field.

\section{Local existence and uniqueness}
In this section, we are devoted to proving the local existence of strong solutions. First, we introduce the following two spaces:
\begin{align}\label{A'}
\mathcal{S}^{\prime}=\left\{v \in L^{2}\big(0,T;H^{2}\big)\colon v_t \in L^{2}(Q_{T})\right\}
\end{align}
with the natural norm $\|v\|_{\mathcal{S}^{\prime}} = \|v\|_{L^{2}(0,T;H^{2})}+\|v_t\|_{L^{2}(Q_{T})}$ and for some constant $q$ satisfying~\eqref{qq},
\begin{align*}
  \mathcal{S}=&\mathcal{S}^{\prime}\cap L^{2}(0,T;W^{2,q})\cap L^{\infty}(0,T;H^{2})\\
  &\cap\Big\{v\in L^{2}(0,T;H^{2}) \colon v_{t}\in L^{\infty}\big(0,T;L^{2}\big),\:\nabla v_{t}\in L^{2}(Q_{T}),\:v(0)=u_{0}\Big\}.
\end{align*}
Consider the following linearized system
\begin{equation}\label{eq3.1}
  \begin{cases}
 \partial_t \rho + \diver (\rho v) = 0, \\
 \rho\partial_t u  -\mu\Delta u - (\mu+\xi)\nabla \diver u \\
 \  = -\rho v\cdot\nabla v-\nabla P(\rho)+\diver(\rho\mathbb F\mathbb F^{\mathsf T})+A\nabla|\nabla M|^2-2A\diver(\nabla M\odot\nabla M)-\mu_0(\nabla M)^{\mathsf T}H_{\rm ext}, \\
 \partial_t \mathbb{F} + v\cdot\nabla\mathbb{F} = \nabla v \mathbb{F}, \\
 \partial_t M + v\cdot\nabla M = 2A\lambda\Delta M + \lambda\mu_0 H_{\rm ext} + \Gamma(M)M - \gamma M\times(2A\Delta M + \mu_0 H_{\rm ext})
    \end{cases}
\end{equation}
with the given $v\in \mathcal{S}$ and the initial condition $\eqref{2}$. 
The equation $\eqref{eq3.1}_2$ has been rewritten by the following identity
\begin{align*}
  \nabla(M\cdot H_{\rm ext})
  =
  (\nabla M)^{\mathsf T}H_{\rm ext}
  +(\nabla H_{\rm ext})^{\mathsf T}M.
\end{align*}

For a prescribed velocity field $v\in\mathcal S$, we first solve
the equations for $\rho$, $\mathbb F$, and $M$. We then invoke
the Lax-Milgram theorem to obtain a solution
$u\in\mathcal S'$ of $\eqref{eq3.1}_2$, which is further shown to belong to $\mathcal S$. Applying the
Schauder-Tychonoff fixed-point theorem to the resulting
solution map $v\mapsto u$ yields a fixed point and hence
a local strong solution to the system~\eqref{eq1}.
Finally, we prove the uniqueness of the strong solution.
We start with the solvability of the density
with a given velocity.

\subsection{Solvability of the density with a given velocity}

\

Since $v\in L^2(0,T;W^{2,q})$ with $q>n$, we note that $\nabla v\in L^1(0,T;L^\infty)$.  Thus, we can apply the method of characteristics to obtain the unique solution to $\eqref{eq3.1}_1$. The rigorous construction can be found in \cite [Lemma 9.3]{bib19} or \cite[Lemma 3.3]{bib6}. Below, we only establish the energy estimates required in the later analysis.

\begin{Lemma}\label{density}
Under the hypotheses of Theorem~\ref{th11}, the equation $\eqref{eq3.1}_1$ admits a unique strictly positive solution
$\rho=\mathcal{I}(v)$ with
\begin{align*}
{\rho}-1 \in C([0,T];W^{1,q} \cap H^1), \quad\rho_t \in L^\infty(0,T;L^q\cap L^2).
\end{align*}
Moreover, the following estimates hold:
\begin{align*}
\|\nabla {\rho}\|_{L^\infty(0,T;L^q \cap L^2)} \leq \Big(\|\nabla {\rho}_0\|_{L^q \cap L^2} + C\sqrt{T}\|v\|_{\mathcal{S}}\Big)\exp\Big(C\sqrt{T}\|v\|_{\mathcal{S}}\Big).
\end{align*}
\end{Lemma}

\begin{proof}
  We first prove the boundedness of ${\rho}(t,x)$. Along the characteristics $\frac{d}{dt}x(t)=v$, the equation $\eqref{eq3.1}_1$ can be written as
  \begin{align*}
    \displaystyle \frac{D}{Dt}{\rho}(t,x(t)) = -\rho(t,x(t))\diver v(t,x(t)),\quad x(0)=X.
  \end{align*}
Then, we have the explicit formula for ${\rho}$:
  \begin{align*}
    {\rho}(t,x(t)) = {\rho}_0(X)\exp\Big(-\int_0^t \diver v(\tau,x(\tau))d\tau\Big),
  \end{align*}
which yields
  \begin{align*}
    \alpha\exp\Big(-\sqrt{T}\|v\|_{\mathcal{S}}\Big) 
    &\leq \alpha\exp\Big(-\int_0^t \|\diver v(\tau)\|_{L^\infty}d\tau\Big) \leq {\rho}(t,x(t)) \\
    &\leq \beta\exp\Big(\int_0^t \|\diver v(\tau)\|_{L^\infty}d\tau\Big)\leq \beta \exp\Big(\sqrt{T}\|v\|_{\mathcal{S}}\Big).
  \end{align*}

  Next, let $p\in\{2,q\}$. Taking the gradient of $\eqref{eq3.1}_1$,
  multiplying the resulting equation by $|\nabla {\rho}|^{p-2}\nabla {\rho}$ and integrating it over $\mathbb{R}^n$ by parts, it follows from H\"{o}lder's and Young's inequalities and the Sobolev embedding $W^{1,q} \hookrightarrow L^\infty$ as $q>n$ that
\begin{align*}
  \frac{1}{p}\frac{d}{dt}
  \|\nabla\rho\|_{L^p}^p
  \leq{}&
  C\int_{\mathbb R^n}
  |\nabla v||\nabla\rho|^p\,dx
  +C\int_{\mathbb R^n}
  |\diver v||\nabla\rho|^p\,dx+\int_{\mathbb R^n}
  |\rho|\,|\nabla\diver v|\,
  |\nabla\rho|^{p-1}\,dx\\
  \leq{}&
  C\|\nabla v\|_{L^\infty}
  \|\nabla\rho\|_{L^p}^p+
  C\|\rho\|_{L^\infty}
  \|\nabla\diver v\|_{L^p}
  \|\nabla\rho\|_{L^p}^{p-1},
\end{align*}
which implies that
\begin{align}
  \frac{d}{dt}
  \|\nabla\rho\|_{L^p}
  \leq{}&
  C\|\nabla v\|_{L^\infty}
  \|\nabla\rho\|_{L^p}+
  C\|\rho\|_{L^\infty}
  \|\nabla^2 v\|_{L^p}.\label{eq-density-gradient-differential}
\end{align}
Applying Gronwall's and Hölder's inequalities to
\eqref{eq-density-gradient-differential}, we conclude that
\begin{align}
  \|\nabla\rho(t)\|_{L^p}
  \leq{}&
  \Big(
    \|\nabla\rho_0\|_{L^p}
    +C\int_0^t\|v(s)\|_{W^{2,q} \cap H^2}\,ds
  \Big)
  \exp\Big(
    C\int_0^t\|v(s)\|_{W^{2,q} \cap H^2}\,ds
  \Big) \nonumber\\
  \leq{}&
  \Big(
    \|\nabla\rho_0\|_{L^p}
    +C\sqrt{t}\,\|v\|_{\mathcal S}
  \Big)
  \exp\Big(  
    C\sqrt{t}\,\|v\|_{\mathcal S}
  \Big).
  \label{eq-density-gradient-estimate}
\end{align}

It follows from  $\eqref{eq3.1}_1$ that
  \begin{align*}
    \|\rho_t\|_{L^\infty(0,T;L^q \cap L^2)}
    &\leq \|v\cdot\nabla\rho\|_{L^\infty(0,T;L^q \cap L^2)}+\|\rho\diver v\|_{L^\infty(0,T;L^q \cap L^2)}\\
    &\leq C\|v\|_{\mathcal{S}}\|\nabla\rho\|_{L^{\infty}(0,T;L^q \cap L^2)}+ C\|\rho\|_{L^\infty(Q_T)}\|v\|_{\mathcal{S}}
    \leq C,
  \end{align*}
which together with the fact that $\rho-1 \in L^\infty(0, T; L^q\cap L^2)$ yields $\rho-1 \in C([0,T];L^q\cap L^2)$. Also, in view of \eqref{eq-density-gradient-differential} and \eqref{eq-density-gradient-estimate}, we have 
\begin{align*}
  \frac{d}{dt} \|\nabla \rho\|_{L^p}^p \in L^1(0,T),
\end{align*}
which combined with \eqref{eq-density-gradient-estimate} implies $\nabla \rho \in C([0,T];L^q\cap L^2)$. Hence, we have completed the proof of Lemma~\ref{density}.
\end{proof}

\subsection{Solvability of the deformation gradient with a given velocity}

\

\begin{Lemma}\label{deformation}
  Under the hypotheses of Theorem~\ref{th11}, there exists a unique function $\mathbb{F} :=\mathcal{T}(v)$ satisfying $\eqref{eq3.1}_3$ and the following regularities
    \begin{align*}
    \mathbb{H} :=\mathbb{F}-\mathbb{I} \in C([0,T];W^{1,q} \cap H^1),\quad \mathbb{H}_t \in L^\infty(0,T ;L^q\cap L^2).
    \end{align*}
  Moreover, the following estimates hold:
  \begin{align*}
  \| \mathbb{H}\|_{L^\infty(0,T;W^{1,q} \cap H^1)} \leq \Big(\| \mathbb{H}_0\|_{W^{1,q} \cap H^1} + C\sqrt{T}\|v\|_{\mathcal{S}}\Big)\exp\Big(C\sqrt{T}\|v\|_{\mathcal{S}}\Big).
  \end{align*}
  \end{Lemma}

\begin{proof}
Due to the transport structure of $\eqref{eq3.1}_3$, one can also use the method of characteristics to obtain the existence of $\mathbb{F}$.
The corresponding energy estimate follows by an argument similar to that in the proof of Lemma \ref{density}. We refer to \cite{2026Liang,bib6} for the details.
\end{proof}

\subsection{Solvability of the LLG equation with a given velocity}
 \begin{Lemma}\label{LLG}
    Under the hypotheses of Theorem~\ref{th11}, there exists a $T_0 \in (0,T]$, depending only on $\nabla {M}_0$, $\|v\|_{L^{\infty}{(0,T;H^2)}}$ and $H_{\rm ext}$, such that $\eqref{eq3.1}_4$ has a unique solution ${M} :=\mathcal{U}(v)$ satisfying $|{M}|=1$ and the following regularities
    \begin{align*}
    \nabla {M} \in L^\infty \big(0,T_0; H^2\big) \cap L^2\big(0,T_0; H^3\big), \quad
    \nabla {M}_t \in L^\infty\big(0,T_0; L^2\big) \cap L^2\big(0,T_0; H^1\big).
  \end{align*}
    Moreover, the following estimate holds:
  \begin{align*}
    \|\nabla {M}\|_{L^\infty(0,T_0; H^2)} + \|\nabla {M}\|_{L^2(0,T_0; H^3)} \leq C_0,
  \end{align*}
  where $C_0>0$ depends only on $\nabla {M}_0$, $\|v\|_{L^{\infty}{(0,T;H^2)}}$ and $H_{\rm ext}$.
  \end{Lemma}
\begin{proof}
  By the definition
  \begin{align*}
    \Gamma(M)
    =
    2A\lambda|\nabla M|^2
    -\lambda\mu_0M\cdot H_{\rm ext},
  \end{align*}
  the LLG equation $\eqref{eq3.1}_4$ can be rewritten as
  \begin{align}
    M_t+v\cdot\nabla M
    ={}&
    2A\lambda\Delta M
    +2A\lambda|\nabla M|^2M
    +\lambda\mu_0H_{\rm ext}
    \nonumber\\
    &-\lambda\mu_0(M\cdot H_{\rm ext})M
    -2A\gamma M\times\Delta M
    -\gamma\mu_0M\times H_{\rm ext},
    \label{Mt1}
  \end{align}
  with the initial condition
   $ M(0,x)=M_0(x)$ satisfying
   $|M_0(x)|=1$.

  The proof proceeds in three steps. Briefly, we construct an approximate system by mollification, derive a uniform energy bound of the approximate system on $[0,T_0]$, and extract a solution through compactness arguments.

  \noindent
  \textbf{(i) Construction of the approximate system.}

  Define the mollifier operator
  \begin{align*}
    \mathcal J_\varepsilon f
    :=
    \mathcal F^{-1}
    \Big(
      \mathbf 1_{|\xi|\leq\frac{1}{\varepsilon}}
      \mathcal F(f)
    \Big),
  \end{align*}
  where $\mathcal{F}$ denotes the Fourier transform operator and $\mathcal{F}^{-1}$ is its inverse transform. We point out that $\mathcal{J}_\varepsilon$ has two key properties: $\mathcal{J}_\varepsilon^2=\mathcal{J}_\varepsilon$ and $(\mathcal{J}_\varepsilon f, g) = (f, \mathcal{J}_\varepsilon g)$, which are important for integration by parts in the next step.
  We construct the following approximate system:
  \begin{equation}\label{appro}
    \begin{cases}
      \begin{aligned}
        \partial_tM^\varepsilon
        ={}&
        -\mathcal J_\varepsilon
        \bigl(
          (v\cdot\nabla)
          \mathcal J_\varepsilon M^\varepsilon
        \bigr)
        +2A\lambda
        \Delta\mathcal J_\varepsilon M^\varepsilon
        +
        2A\lambda\mathcal J_\varepsilon
        \left(
          |\nabla\mathcal J_\varepsilon M^\varepsilon|^2
          \mathcal J_\varepsilon M^\varepsilon
        \right)
         \\
        & +\lambda\mu_0\mathcal J_\varepsilon H_{\rm ext}-
        \lambda\mu_0\mathcal J_\varepsilon
        \left(
          \bigl(
            \mathcal J_\varepsilon M^\varepsilon
            \cdot H_{\rm ext}
          \bigr)
          \mathcal J_\varepsilon M^\varepsilon
        \right)-
        2A\gamma\mathcal J_\varepsilon
        \left(
          \mathcal J_\varepsilon M^\varepsilon
          \times
          \Delta\mathcal J_\varepsilon M^\varepsilon
        \right)
        \\
        &-
        \gamma\mu_0\mathcal J_\varepsilon
        \left(
          \mathcal J_\varepsilon M^\varepsilon
          \times H_{\rm ext}
        \right),
      \end{aligned}\\
      M^\varepsilon(0,x)=\mathcal J_\varepsilon M_0(x).
    \end{cases}
  \end{equation}
  By the standard ODE theory, for every $\varepsilon>0$,
  there exists a maximal time
  $T_\varepsilon\in(0,T]$ such that \eqref{appro} admits a
  unique solution satisfying
  \begin{align*}
    M^\varepsilon\in
    L^\infty([0,T_\varepsilon)\times\mathbb R^n),
    \qquad
    \nabla M^\varepsilon
    \in C([0,T_\varepsilon);H^2).
  \end{align*}
  Since
  $\mathcal J_\varepsilon^2=\mathcal J_\varepsilon$, we observe that \(M^\varepsilon\) also solves
  \begin{equation}\label{ap1}
    \begin{cases}
      \begin{aligned}
        \partial_tM^\varepsilon
        ={}&
        -\mathcal J_\varepsilon
        \bigl((v\cdot\nabla)M^\varepsilon\bigr)
        +2A\lambda\Delta M^\varepsilon+
        2A\lambda\mathcal J_\varepsilon
        \bigl(
          |\nabla M^\varepsilon|^2M^\varepsilon
        \bigr)
        +\lambda\mu_0\mathcal J_\varepsilon H_{\rm ext}
        \\
        &-
        \lambda\mu_0\mathcal J_\varepsilon
        \bigl(
          (M^\varepsilon\cdot H_{\rm ext})
          M^\varepsilon
        \bigr)-
        2A\gamma\mathcal J_\varepsilon
        \bigl(
          M^\varepsilon\times\Delta M^\varepsilon
        \bigr)
        -
        \gamma\mu_0\mathcal J_\varepsilon
        \bigl(
          M^\varepsilon\times H_{\rm ext}
        \bigr),
      \end{aligned}\\
      M^\varepsilon(0,x)=\mathcal J_\varepsilon M_0(x).
    \end{cases}
  \end{equation}

 \noindent
\textbf{(ii) Uniform energy estimates.}
Arguing as in Step~2 of the proof of \cite[Proposition~3.1]{bib13}, we apply \(\partial^m (0\leq m\leq2)\) to $\eqref{ap1}_1$ and take the \(L^2\) inner product of the resulting equation with \(-\Delta \partial^m M^\varepsilon\).
Using the cancellation 
\((M^\varepsilon\times\Delta\partial^mM^\varepsilon)\cdot\Delta\partial^mM^\varepsilon=0,\)
the Sobolev embeddings \(H^2\hookrightarrow L^\infty\) and \(H^1\hookrightarrow L^4\), and Hölder's and Young's inequalities, we obtain, after summation over \(m\),
\begin{align}
  &\frac{d}{dt}
  \|\nabla M^\varepsilon\|_{H^2}^2
  +
  A\lambda
  \|\Delta M^\varepsilon\|_{H^2}^2
  \notag\\
  &\quad\leq
  C\Big(
    1+\|v\|_{H^2}^2
    +\|H_{\rm ext}\|_{H^2}^2
  \Big)
  \Big(
    1+\|M^\varepsilon\|_{L^\infty}^4
    +\|\nabla M^\varepsilon\|_{H^2}^4
  \Big)
  \Big(
    1+\|\nabla M^\varepsilon\|_{H^2}^2
  \Big).
  \label{eqhigh}
\end{align}

Next, we notice that the norm $\|M^\varepsilon\|_{L^\infty}$ appears on the right-hand side of $\eqref{eqhigh}$ and needs to be controlled. To this end, we estimate it as follows:
\begin{align}
  \|M^\varepsilon\|_{L^\infty}
  &\leq
  \|M^\varepsilon-\mathcal J_\varepsilon M_0\|_{L^\infty}
  +
  \|\mathcal J_\varepsilon M_0\|_{L^\infty} \leq
  C\|M^\varepsilon-\mathcal J_\varepsilon M_0\|_{H^2}
  +C
  \notag\\
  &\leq
  C\|M^\varepsilon-\mathcal J_\varepsilon M_0\|_{L^2}
  +
  C\|\nabla M^\varepsilon
  -\nabla\mathcal J_\varepsilon M_0\|_{H^1}
  +C
  \notag\\
  &\leq
  C\|M^\varepsilon-\mathcal J_\varepsilon M_0\|_{L^2}
  +
  C\|\nabla M^\varepsilon\|_{H^1}
  +
  C\|\nabla M_0\|_{H^1}
  +C,
  \label{M33}
\end{align}
where we have used the Sobolev embedding $H^2\hookrightarrow L^\infty$.
It suffices to estimate $\|M^\varepsilon-\mathcal J_\varepsilon M_0\|_{L^2}$, which vanishes at $t=0$. Precisely, we set
$
R^\varepsilon := M^\varepsilon-\mathcal J_\varepsilon M_0.
$
Taking the $L^2$ inner product of $\eqref{ap1}_1$ with
$R^\varepsilon$, we obtain
\begin{align}
  \frac{1}{2}\frac{d}{dt}\|R^\varepsilon\|_{L^2}^2
  &=\int_{\mathbb R^n}
  \Big[
    -\mathcal J_\varepsilon
    \bigl((v\cdot\nabla)M^\varepsilon\bigr)
    +2A\lambda\Delta M^\varepsilon
    +2A\lambda\mathcal J_\varepsilon
    \bigl(|\nabla M^\varepsilon|^2M^\varepsilon\bigr)
    \notag\\
  &\qquad\quad
    +\lambda\mu_0\mathcal J_\varepsilon H_{\rm ext}
    -\lambda\mu_0\mathcal J_\varepsilon
    \bigl((M^\varepsilon\cdot H_{\rm ext})
    M^\varepsilon\bigr)
    \notag\\
  &\qquad\quad
    -2A\gamma\mathcal J_\varepsilon
    \bigl(M^\varepsilon\times\Delta M^\varepsilon\bigr)
    -\gamma\mu_0\mathcal J_\varepsilon
    \bigl(M^\varepsilon\times H_{\rm ext}\bigr)
  \Big]\cdot R^\varepsilon\,dx:=\sum_{i=1}^{7}L_i.
  \label{ML}
\end{align}
Using the Sobolev embeddings $H^2\hookrightarrow L^\infty$ and $H^1\hookrightarrow L^4$ together with H\"older's inequality, we estimate each term as follows:
\begin{align}
  |L_1|
  &\leq
  \|v\|_{L^4}
  \|\nabla M^\varepsilon\|_{L^4}
  \|R^\varepsilon\|_{L^2}
  \leq
  C\|v\|_{H^2}
  \|\nabla M^\varepsilon\|_{H^2}
  \|R^\varepsilon\|_{L^2},
  \notag\\
  |L_2|
  &\leq
  C\|\Delta M^\varepsilon\|_{L^2}
  \|R^\varepsilon\|_{L^2}
  \leq
  C\|\nabla M^\varepsilon\|_{H^2}
  \|R^\varepsilon\|_{L^2},
  \notag\\
  |L_3|
  &\leq
  C\Int{
    |\nabla M^\varepsilon|^2
    |R^\varepsilon|^2}
  +
  C\Int{
    |\nabla M^\varepsilon|^2
    |\mathcal J_\varepsilon M_0|
    |R^\varepsilon|
  }
  \notag\\
  &\leq
  C\|\nabla M^\varepsilon\|_{L^\infty}^2
  \|R^\varepsilon\|_{L^2}^2
  +
  C\|\mathcal J_\varepsilon M_0\|_{L^\infty}
  \|\nabla M^\varepsilon\|_{L^4}^2
  \|R^\varepsilon\|_{L^2}
\leq
  C\|\nabla M^\varepsilon\|_{H^2}^2
  \big(
    \|R^\varepsilon\|_{L^2}^2
    +
    \|R^\varepsilon\|_{L^2}
  \big),
  \notag\\
  |L_4|+|L_5|
  &\leq
  C\|H_{\rm ext}\|_{L^2}
  \|R^\varepsilon\|_{L^2}+C\|M^\varepsilon\|_{L^\infty}^2
  \|H_{\rm ext}\|_{L^2}
  \|R^\varepsilon\|_{L^2},
  \notag\\
  |L_6|
  &\leq
  C\|M^\varepsilon\times\Delta M^\varepsilon\|_{L^2}
  \|R^\varepsilon\|_{L^2}
  \notag\leq
  C\|M^\varepsilon\|_{L^\infty}
  \|\Delta M^\varepsilon\|_{L^2}
  \|R^\varepsilon\|_{L^2} \leq
  C\|M^\varepsilon\|_{L^\infty}
  \|\nabla M^\varepsilon\|_{H^2}
  \|R^\varepsilon\|_{L^2},
  \notag\\
  |L_7|
  &\leq
  C\|M^\varepsilon\times H_{\rm ext}\|_{L^2}
  \|R^\varepsilon\|_{L^2}
  \notag\leq
  C\|M^\varepsilon\|_{L^\infty}
  \|H_{\rm ext}\|_{L^2}
  \|R^\varepsilon\|_{L^2}.
\end{align}
Substituting the above estimates of $L_i~(1 \leq i \leq 7)$ into \eqref{ML} and using \eqref{M33}, we deduce
\begin{align}
  \frac{d}{dt}\|R^\varepsilon\|_{L^2}^2
  &\leq
  C\Big[
    \|v\|_{H^2}
    \|\nabla M^\varepsilon\|_{H^2}
    \|R^\varepsilon\|_{L^2}
    +
    \|\nabla M^\varepsilon\|_{H^2}
    \|R^\varepsilon\|_{L^2}+
    \|\nabla M^\varepsilon\|_{H^2}^2
    \big(
      \|R^\varepsilon\|_{L^2}^2
      +
      \|R^\varepsilon\|_{L^2}
    \big)
    \notag\\
  &\quad
    +
    \|H_{\rm ext}\|_{H^2}
    \|R^\varepsilon\|_{L^2}+
    \|H_{\rm ext}\|_{H^2}
    \big(
      1+\|\nabla M^\varepsilon\|_{H^2}
      +\|R^\varepsilon\|_{L^2}
    \big)^2
    \|R^\varepsilon\|_{L^2}
    \notag\\
  &\quad+
    \big(
      1+\|\nabla M^\varepsilon\|_{H^2}
      +\|R^\varepsilon\|_{L^2}
    \big)
    \|\nabla M^\varepsilon\|_{H^2}
    \|R^\varepsilon\|_{L^2}
  \Big]
  \notag\\
  &\leq
  C\big(
    1+\|v\|_{H^2}^2
    +\|H_{\rm ext}\|_{H^2}^2
  \big)
  \big(
    1+\|\nabla M^\varepsilon\|_{H^2}^2
    +\|R^\varepsilon\|_{L^2}^2
  \big)^3.
  \label{ML1}
\end{align}
Now we introduce the approximate energy functional
\begin{align*}
  E_\varepsilon(t)
  &:=
  \|\nabla M^\varepsilon(t)\|_{H^2}^2
  +
  \|R^\varepsilon(t)\|_{L^2}^2,
\end{align*}
and the corresponding dissipation functional
\begin{align*}
    D_\varepsilon(t)
  &:=
  \|\Delta M^\varepsilon(t)\|_{H^2}^2.
\end{align*}
It follows from \eqref{M33} that
\begin{align*}
  \|M^\varepsilon\|_{L^\infty}
  &\leq
  C\|R^\varepsilon\|_{L^2}+C\|\nabla M^\varepsilon\|_{H^1}+C\|\nabla M_0\|_{H^1}+C
  \leq
  C\big(
    1+\|\nabla M_0\|_{H^2}
    +E_\varepsilon^{\frac12}(t)
  \big),
\end{align*}
and hence
\begin{align*}
  1+\|M^\varepsilon\|_{L^\infty}^4
  +\|\nabla M^\varepsilon\|_{H^2}^4
  &\leq
  C\big(
    1+\|\nabla M_0\|_{H^2}^4
    +E_\varepsilon^2(t)
  \big)
\leq
  C\bigl(1+E_\varepsilon(t)\bigr)^2,
\end{align*}
where the constant $C$ depends only on the initial data. Therefore, adding \eqref{eqhigh} and
\eqref{ML1}, together with the above estimate, we obtain
\begin{align}
  \frac{d}{dt}E_\varepsilon(t)
  +A\lambda D_\varepsilon(t)
  &\leq
  C\left(
    1+\|v(t)\|_{H^2}^2
    +\|H_{\rm ext}(t)\|_{H^2}^2
  \right)
  \bigl(1+E_\varepsilon(t)\bigr)^3.
  \label{energy1}
\end{align}

Eventually,
we establish a uniform bound of $E_\varepsilon$ on a time interval
independent of $\varepsilon$. Notice that
\begin{align*}
  E_\varepsilon(0)
  &=
  \|\nabla\mathcal J_\varepsilon M_0\|_{H^2}^2
  \leq
  \|\nabla M_0\|_{H^2}^2
  :=E_0.
\end{align*}
Set
$
  \overline E_0:=1+E_0
$
and define
\begin{align*}
  T_\varepsilon^1
  :=
  \sup
  \Big\{
    s\in[0,T_\varepsilon):
    \sup_{0\leq t\leq s}E_\varepsilon(t)
    \leq2\overline E_0 
  \Big\}\geq 0.
\end{align*}
Since $E_\varepsilon(t)$ is continuous on $[0,T_\varepsilon)$ and
$E_\varepsilon(0)\leq E_0<2\overline E_0$, we have
$T_\varepsilon^1>0$ and then \eqref{energy1} implies that for any
$t\in[0,T_\varepsilon^1)$,
\begin{align}
  \frac{d}{dt}E_\varepsilon(t)
  +A\lambda D_\varepsilon(t)
  &\leq
  C\bigl(1+2\overline E_0\bigr)^2
  \big(
    1+\|v(t)\|_{H^2}^2
    +\|H_{\rm ext}(t)\|_{H^2}^2
  \big)\bigl(1+E_\varepsilon(t)\bigr)\notag\\
  &\leq
  \eta(t)\bigl(1+E_\varepsilon(t)\bigr),
  \label{energy1-1}
\end{align}
where
$\eta(t):=C\bigl(1+2\overline E_0\bigr)^2 \big(1+\|v(t)\|_{H^2}^2+\|H_{\rm ext}(t)\|_{H^2}^2 \big) \in L^\infty(0,T)$ by the assumptions of Lemma \ref{LLG}.
Applying Gronwall's inequality,
we obtain, for $t\in[0,T_\varepsilon^1)$,
\begin{align*}
  E_\varepsilon(t)
  &\leq
  \left(
    E_\varepsilon(0)
    +
    \int_0^t\eta(s)\,ds
  \right)
  \exp\left(
    \int_0^t\eta(s)\,ds
  \right)
\leq
  \left(
    E_0+
    t\|\eta\|_{L^\infty(0,T)}
  \right)
  \exp\left(
    t\|\eta\|_{L^\infty(0,T)}
  \right)
  :=g(t),
\end{align*}
where the function $g$ is continuous and increasing on $[0,T_\varepsilon^1]$, with
  $g(0)=E_0<2\overline E_0.$
Hence, we can select some suitable $T_0\in(0,T]$, depending only on
$E_0$,
$\|v\|_{L^\infty(0,T;H^2)}$,
$\|H_{\rm ext}\|_{L^\infty(0,T;H^2)}$, such that
$g(t)<2\overline E_0$ for all $0\leq t\leq T_0$.
Thus, from the definition of $T_\varepsilon^1$, one obtains
$
  T_\varepsilon^1\geq T_0>0
$
and
\begin{align*}
  \sup_{0\leq t\leq T_0}E_\varepsilon(t)
  \leq2\overline E_0,
\end{align*}
which, combined with \eqref{energy1-1}, further implies that 
\begin{align*}
  E_\varepsilon(t)
  +A\lambda\int_0^tD_\varepsilon(s)\,ds
  &\leq
  E_\varepsilon(0)
  +
  \int_0^t
  \eta(s)\bigl(1+E_\varepsilon(s)\bigr)\,ds
  \\
  &\leq
  E_0+
  \|\eta\|_{L^\infty(0,T)}
  \int_0^t
  \bigl(1+E_\varepsilon(s)\bigr)\,ds
  \\
  &\leq
  E_0+
  t\|\eta\|_{L^\infty(0,T)}
  \bigl(1+2\overline E_0\bigr)
  \\
  &\leq
  E_0+
  T_0\|\eta\|_{L^\infty(0,T)}
  \bigl(1+2\overline E_0\bigr):=C_0
\end{align*}
holds for all $t\in[0,T_0]$.
In particular,
\begin{align}
  &\sup_{0\leq t\leq T_0}
  \left(
    \|\nabla M^\varepsilon(t)\|_{H^2}^2
    +
    \|M^\varepsilon(t)
    -\mathcal J_\varepsilon M_0\|_{L^2}^2
  \right)+
  A\lambda
  \int_0^{T_0}
  \|\Delta M^\varepsilon(t)\|_{H^2}^2\,dt
  \leq C_0.
  \label{energy2-expanded}
\end{align}

\noindent
\textbf{(iii) Passing to the limit.}

It follows from \eqref{M33} and \eqref{energy2-expanded} that
\begin{align}
  \|M^\varepsilon\|_{L^\infty(Q_{T_0})}
  &\leq
  C\|M^\varepsilon-\mathcal J_\varepsilon M_0\|_
  {L^\infty(0,T_0;L^2)}+
  C\|\nabla M^\varepsilon\|_
  {L^\infty(0,T_0;H^1)}
  +C\|\nabla M_0\|_{H^1}
  +C
  \notag\\
  &\leq
  C\sqrt{C_0}
  +C\|\nabla M_0\|_{H^2}
  +C.
  \label{M333}
\end{align}
Thus, up to a subsequence, there exists a function $M \in L^{\infty}(Q_{T_0})$ satisfying $\nabla M \in L^{\infty}(0,T_0;H^2)$ and $\Delta M \in L^2(0,T_0;H^2)$ such that
\begin{align*}
  M^\varepsilon
  &\stackrel{*}{\rightharpoonup}M
  &&\text{in }L^\infty(Q_{T_0}),
  \notag\\
  \nabla M^\varepsilon
  &\stackrel{*}{\rightharpoonup}\nabla M
  &&\text{in }L^\infty(0,T_0;H^2),
  \notag\\
  \Delta M^\varepsilon
  &\rightharpoonup\Delta M
  &&\text{in }L^2(0,T_0;H^2)
\end{align*}
as $\varepsilon\to 0$. After passing to the limit in \eqref{ap1}, we can show that $M$ satisfies $\eqref{Mt1}$ with $M(0)=M_0$.
Also, it holds that $|M|=1$ on
$Q_{T_0}$ by Lemma~\ref{Mmochang}.
It is straightforward to verify that $\nabla M_t \in L^\infty(0,T_0;L^2) \cap L^2(0,T_0;H^1)$ and $\nabla M \in C([0,T_0];H^2)$ as in the final part of the proofs of Lemmas~\ref{density} and \ref{deformation}. 
The proof of Lemma~\ref{LLG} is finished.
\end{proof}

\subsection{Solvability of the momentum equation with a given velocity}

\
For simplicity, we write \(T\) for the existence time \(T_0\) obtained in Lemma \ref{LLG}.
Now we apply the Lax-Milgram theorem to solve
$\eqref{eq3.1}_2$. To achieve this, we start by introducing the bilinear form
\begin{align}
  \mathcal{B}(u,\sigma )
  :={}&
  \int_0^T\int_{\mathbb R^n}
  \Big(
    \rho\partial_tu
    -\mu\Delta u
    -(\mu+\xi)\nabla\diver u
  \Big)
  \cdot
  \Big[
    \partial_t\sigma 
    -k\big(
      \mu\Delta\sigma 
      +(\mu+\xi)\nabla\diver\sigma 
    \big)
  \Big]\,dxdt
  \notag\\
  &+
  \int_{\mathbb R^n}
  u(0)\cdot\sigma (0)\,dx
  +\mu\int_{\mathbb R^n}
  \nabla u(0):\nabla\sigma (0)\,dx
  \notag\\
  &+
  (\mu+\xi)\int_{\mathbb R^n}
  \diver u(0)\diver\sigma (0)\,dx,
  \label{bilinear-u}
\end{align}
and the linear functional
\begin{align}
  \mathcal{L}(\sigma )
  :={}&
  \int_0^T\int_{\mathbb R^n}
  \Big[
    -\rho v\cdot\nabla v-\nabla P(\rho)+\diver(\rho\mathbb F\mathbb F^{\mathsf T})+A\nabla|\nabla M|^2-2A\diver(\nabla M\odot\nabla M)\notag\\
  &\qquad\qquad
  -\mu_0(\nabla M)^{\mathsf T}H_{\rm ext}
  \Big]\cdot
  \Big[
    \partial_t\sigma 
    -k\big(
      \mu\Delta\sigma 
      +(\mu+\xi)\nabla\diver\sigma 
    \big)
  \Big]\,dxdt
  \notag\\
  &+
  \int_{\mathbb R^n}u_0\cdot\sigma (0)\,dx
  +\mu\int_{\mathbb R^n}
  \nabla u_0:\nabla\sigma (0)\,dx
+
  (\mu+\xi)\int_{\mathbb R^n}
  \diver u_0\,\diver\sigma (0)\,dx,
  \label{linear-u}
\end{align}
where
$k=(2\|\rho\|_{L^\infty(Q_T)})^{-1}$ and
$\sigma \in\mathcal S'$.
We first estimate the term $\|\sigma (0)\|_{H^1}$.
It follows from the standard theory of Bochner spaces that
$\sigma \in C([0,T];H^1(\mathbb R^n))$
with the following estimate
\begin{align*}
  \max_{0\leq t\leq T}\|\sigma (t)\|_{H^1}
  \leq
  C\Big(
    \|\sigma \|_{L^2(0,T;H^2)}
    +\|\partial_t\sigma \|_{L^2(Q_T)}
  \Big)
  \leq C\|\sigma \|_{\mathcal S'}.
\end{align*}
Hence, $\mathcal{B}(u,\sigma )$ and $\mathcal{L}(\sigma )$ are well-defined for $\sigma, u \in\mathcal S'$.

By the regularities of $\rho$, $\mathbb F$,
and $M$ established in the preceding lemmas, it is easy to see that $\mathcal{B}(u,\sigma )$ and $\mathcal{L}(\sigma )$ are bounded linear functionals on $\mathcal S'$.
For $\sigma \in\mathcal S'$, by integration by parts and Young's inequality, and the choice of $k$, one has
\begin{align}
  \mathcal{B}(\sigma ,\sigma )
  &\geq \frac34\int_0^T
    \|\sqrt{\rho}\,\partial_t\sigma \|_{L^2}^2\,dt
    +\frac{k}{2}\int_0^T
    \|\mu\Delta\sigma +(\mu+\xi)\nabla\diver\sigma \|_{L^2}^2\,dt
    +\|\sigma (0)\|_{L^2}^2 \notag\\
  &\quad+\frac{\mu}{2}
    \Big(\|\nabla\sigma (T)\|_{L^2}^2+\|\nabla\sigma (0)\|_{L^2}^2\Big)
    +\frac{\mu+\xi}{2}
    \Big(\|\diver\sigma (T)\|_{L^2}^2+\|\diver\sigma (0)\|_{L^2}^2\Big).
    \label{coercivity-u-1}
\end{align}
By the Lam\'e estimates (see Lemma \ref{lem_lame}), we have
\begin{align}
  \|\nabla^2\sigma \|_{L^2}
  \leq
  C\|
    \mu\Delta\sigma 
    +(\mu+\xi)\nabla\diver\sigma 
  \|_{L^2}.
  \label{lame-elliptic}
\end{align}
Moreover,
\begin{align}
  \int_0^T\|\sigma (t)\|_{L^2}^2\,dt
  &\leq
  2T\|\sigma (0)\|_{L^2}^2
  +2T^2\|\partial_t\sigma \|_{L^2(Q_T)}^2.
  \label{low-frequency-u}
\end{align}
Recalling \eqref{A'} for the definition of $\mathcal S'$, it follows from \eqref{coercivity-u-1}--\eqref{low-frequency-u}
and the lower bound of $\rho$ that, for some $d_0>0$,
\begin{align*}
  \mathcal{B}(\sigma ,\sigma )
  \geq d_0\|\sigma \|_{\mathcal S'}^2.
\end{align*}
Therefore, by the Lax-Milgram theorem (see Lemma \ref{Lax-Milgram}), there
exists a $u\in\mathcal S'$ such that
\begin{align}
  \mathcal{B}(u,\sigma )=\mathcal{L}(\sigma )
  \label{weak-u}
\end{align}
for every $\sigma \in\mathcal S'$.

Now suppose that $\bar{\sigma }$ satisfies the following equation
\begin{align*}
  \begin{cases}
  \partial_t\bar{\sigma }
  -k\big(
    \mu\Delta\bar{\sigma }
    +(\mu+\xi)\nabla\diver\bar{\sigma }
  \big)=0,
  \\
  \bar{\sigma }(0)=p(x),
\end{cases}
\end{align*}
where $p(x)$ is sufficiently smooth. Taking 
$\sigma  = \bar{\sigma }$ in \eqref{weak-u}, we obtain
\begin{align*}
  &\int_{\mathbb R^n}
  (u(0)-u_0)\cdot (\mu \Delta p + (\mu+\xi)\nabla\diver p-p) \,dx=0,
\end{align*}
which implies that
$u(0)=u_0.$
Besides, let $\widetilde{\sigma }$ be the solution of
\begin{align*}
  \begin{cases}
     \partial_t\widetilde{\sigma }
  -k\big(
    \mu\Delta\widetilde{\sigma }
    +(\mu+\xi)\nabla\diver\widetilde{\sigma }
  \big)=q(t,x),
  \\
  \widetilde{\sigma }(0)=0, 
  \end{cases}
\end{align*}
where
$q(t,x)$ is sufficiently smooth.
Taking $\sigma  = \widetilde{\sigma }$ in \eqref{weak-u}, we derive
\begin{align*}
  \int_0^T\int_{\mathbb R^n}
  \Big[
    &\rho\partial_tu
    -\mu\Delta u
    -(\mu+\xi)\nabla\diver u
    +\rho v\cdot\nabla v
    \\
    &+\nabla\big(
      P(\rho)-A|\nabla M|^2
      +\mu_0M\cdot H_{\rm ext}
    \big)
    -\diver(\rho\mathbb F\mathbb F^{\mathsf T})
    \\
    &+2A\diver(\nabla M\odot\nabla M)
    -\mu_0(\nabla H_{\rm ext})^{\mathsf T}M
  \Big]\cdot q(t,x)\,dx dt=0,
\end{align*}
which shows that $(\rho,u,\mathbb F,M)$ satisfies
$\eqref{eq3.1}_2$ a.e.  in
$(0,T)\times\mathbb R^n$.

Next, we prove that $u\in\mathcal S$.
In the estimates below, we formally test $\eqref{eq3.1}_2$
with $\partial_tu$, which at this stage is only known to
belong to $L^2(0,T;L^2)$. These calculations can be justified
rigorously by a standard difference quotient argument; cf.
\cite{salvi1988,salvi1993}.
Now, taking the $L^2$ inner product of
$\eqref{eq3.1}_2$ with $\partial_tu$, integrating the
resulting equation over $(0,t)$, and using
integration by parts, we obtain
\begin{align}
  &\int_0^t
  \|\sqrt{\rho}\,\partial_tu\|_{L^2}^2\,ds
  +\frac{\mu}{2}\|\nabla u(t)\|_{L^2}^2
  +\frac{\mu+\xi}{2}\|\diver u(t)\|_{L^2}^2
  \notag\\
  &\quad=
  \frac{\mu}{2}\|\nabla u_0\|_{L^2}^2
  +\frac{\mu+\xi}{2}\|\diver u_0\|_{L^2}^2
  -\int_0^t\int_{\mathbb R^n}
  \rho(v\cdot\nabla v)\cdot\partial_tu\,dxds
  \notag\\
  &\quad-\int_0^t\int_{\mathbb R^n}
  \nabla P(\rho)\cdot\partial_tu\,dxds
  +\int_0^t\int_{\mathbb R^n}
  \diver(\rho\mathbb F\mathbb F^{\mathsf T})
  \cdot\partial_tu\,dxds
  \notag\\
  &\quad+A\int_0^t\int_{\mathbb R^n}
  \nabla|\nabla M|^2\cdot\partial_tu\,dxds
  -2A\int_0^t\int_{\mathbb R^n}
  \diver(\nabla M\odot\nabla M)
  \cdot\partial_tu\,dxds
  \notag\\
  &\quad-\mu_0\int_0^t\int_{\mathbb R^n}
  (\nabla M)^{\mathsf T}H_{\rm ext}
  \cdot\partial_tu\,dxds.
  \label{u-first-energy}
\end{align}
Recall that
$\mathbb H=\mathbb F-\mathbb I$. 
By integration by parts, H\"older's and
Young's inequalities, and the lower bound of $\rho$, we have
\begin{align}
  &\left|
  \int_0^t\int_{\mathbb R^n}
  \diver(\rho\mathbb F\mathbb F^{\mathsf T})
  \cdot\partial_tu\,dxds
  \right| = 
  \left|\int_0^t\int_{\mathbb R^n}
    \Big(
      \rho\mathbb H\mathbb H^{\mathsf T}
      +\rho\mathbb H
      +\rho\mathbb H^{\mathsf T}
      +(\rho-1)\mathbb I
    \Big)
    :\nabla\partial_tu\,dxds\right|\notag\\
  &\quad\leq
  \int_0^t
  \Big(
    \|\rho\|_{L^\infty}
    \|\mathbb H\|_{L^\infty}
    \|\mathbb H\|_{L^2}
    +C\|\rho\|_{L^\infty}\|\mathbb H\|_{L^2}
    +C\|\rho-1\|_{L^2}
  \Big)
  \|\nabla\partial_tu\|_{L^2}\,ds
  \notag\\
  &\quad\leq
  C+\frac{1}{16}
  \int_0^t\|\nabla\partial_tu\|_{L^2}^2\,ds,
  \label{elastic-first}
\end{align}
and
\begin{align}
  &\left|
  A\int_0^t\int_{\mathbb R^n}
  \nabla|\nabla M|^2\cdot\partial_tu\,dxds
  -2A\int_0^t\int_{\mathbb R^n}
  \diver(\nabla M\odot\nabla M)
  \cdot\partial_tu\,dxds
  \right|
  \notag\\
  &\quad\leq
  C\int_0^t
  \|\nabla M\|_{L^\infty}
  \|\nabla M\|_{L^2}
  \|\nabla\partial_tu\|_{L^2}\,ds
  \leq
  C+\frac{1}{16}
  \int_0^t\|\nabla\partial_tu\|_{L^2}^2\,ds.
  \label{magnetic-first}
\end{align}
The remaining terms are estimated as follows:
\begin{align}
  &\left|
  \int_0^t\int_{\mathbb R^n}
  \rho(v\cdot\nabla v)\cdot\partial_tu\,dxds
  \right|
  +
  \left|
  \int_0^t\int_{\mathbb R^n}
  \nabla P(\rho)\cdot\partial_tu\,dxds
  \right|+
  \mu_0\left|
  \int_0^t\int_{\mathbb R^n}
  (\nabla M)^{\mathsf T}H_{\rm ext}
  \cdot\partial_tu\,dxds
  \right|
  \notag\\
  &\leq
  C\int_0^t
  \Big(
    \|v\|_{L^4}^2\|\nabla v\|_{L^4}^2
    +\|\nabla\rho\|_{L^2}^2
    +\|\nabla M\|_{L^2}^2
      \|H_{\rm ext}\|_{L^\infty}^2
  \Big)\,ds+
  \frac14\int_0^t
  \|\sqrt{\rho}\,\partial_tu\|_{L^2}^2\,ds.
  \label{remaining-first}
\end{align}
Plugging \eqref{elastic-first}--\eqref{remaining-first} into
\eqref{u-first-energy}, we deduce that
\begin{align}
&\frac34\int_0^t
\|\sqrt{\rho}\,\partial_tu\|_{L^2}^2\,ds
+\frac{\mu}{2}\|\nabla u(t)\|_{L^2}^2
+\frac{\mu+\xi}{2}\|\diver u(t)\|_{L^2}^2
\notag\\
&\quad\leq
\frac{\mu}{2}\|\nabla u_0\|_{L^2}^2
+\frac{\mu+\xi}{2}\|\diver u_0\|_{L^2}^2
+C\int_0^t
\|v\|_{H^1}^2
\|\nabla v\|_{H^1}^2\,ds+
C+\frac18\int_0^t
\|\nabla\partial_tu\|_{L^2}^2\,ds,
\label{u-first-final}
\end{align}
where the Sobolev embedding $H^1 \hookrightarrow L^4$ has been used.

Second, we introduce
\begin{align}\label{modified ut}
  w=\partial_tu-h,\qquad h=\rho^{-1}b,
\end{align}
where
\begin{align*}
  b={}&A\nabla|\nabla M|^2
  -2A\diver(\nabla M\odot\nabla M)
  -\mu_0(\nabla M)^{\mathsf T}H_{\rm ext}.
\end{align*}
Then, we derive from Lemma \ref{LLG} that
\begin{align}\label{b-estimate}
  \|b\|_{H^1}
  \leq C\|\nabla M\|_{H^2}^2
  +C\|\nabla M\|_{H^2}\|H_{\rm ext}\|_{H^2} \leq C.
\end{align}
Using the lower bound of $\rho$ and the Sobolev embedding
$H^1\hookrightarrow L^{\frac{2q}{q-2}}$ as $q>n$, we obtain
\begin{align}
  \|h\|_{H^1}
  &\leq \|h\|_{L^2} +  \|\nabla h\|_{L^2} \leq  \|h\|_{L^2}+ C\|\nabla b\|_{L^2}
  +C\|\nabla\rho\|_{L^q}
    \|b\|_{L^{\frac{2q}{q-2}}}\notag\\
  &\leq C\|b\|_{H^1}
  +C\|\nabla\rho\|_{L^q}\|b\|_{L^{\frac{2q}{q-2}}}
\leq C\bigl(1+\|\nabla\rho\|_{L^q}\bigr)
  \big(
    \|\nabla M\|_{H^2}^2
    +\|\nabla M\|_{H^2}\|H_{\rm ext}\|_{H^2}
  \big),
  \label{magnetic-correction-bound}
\end{align}
which implies that $h\in L^\infty(0,T;H^1)$. 
By \eqref{modified ut}, $\eqref{eq3.1}_2$
can be rewritten as
\begin{align}\label{rhow-equation}
  \rho w-\mu\Delta u-(\mu+\xi)\nabla\diver u=-\rho v\cdot\nabla v-\nabla P(\rho)
  +\diver(\rho\mathbb F\mathbb F^{\mathsf T}).
\end{align}
For $\|\sqrt{\rho(0)}w(0)\|_{L^2}$, taking the $L^2$ inner product of \eqref{rhow-equation} with $w$ and setting $t=0$, one has
\begin{align}
  \|\sqrt{\rho_0}\,w(0)\|_{L^2}
  \leq C\Bigl(
    \|u_0\|_{H^2}
    +\|u_0\|_{L^\infty}\|\nabla u_0\|_{L^2}
    +\|\nabla\rho_0\|_{L^2}
    +\|\nabla\mathbb F_0\|_{L^2}
  \Bigr)
  \leq C.
  \label{w-initial-bound}
\end{align}
Now differentiating \eqref{rhow-equation} with respect to $t$, we obtain
\begin{align}
  \rho_t w+\rho\partial_tw
  -\mu\Delta w-(\mu+\xi)\nabla\diver w
  &=
  -\rho_t v\cdot\nabla v
  -\rho\partial_tv\cdot\nabla v
  -\rho v\cdot\nabla\partial_tv
  -\nabla \big(P'(\rho)\rho_t\big)
  \notag\\
  &\quad +\diver\partial_t
    (\rho\mathbb F\mathbb F^{\mathsf T})
  +\mu\Delta h+(\mu+\xi)\nabla\diver h.
  \label{time-differentiated-u}
\end{align}
Multiplying \eqref{time-differentiated-u} by $w$
and integrating it over $\mathbb R^n$, we have
\begin{align}
  &\frac12\frac{d}{dt}\|\sqrt{\rho}\,w\|_{L^2}^2
  +\frac12\int_{\mathbb R^n}\rho_t|w|^2\,dx
  +\mu\|\nabla w\|_{L^2}^2
  +(\mu+\xi)\|\diver w\|_{L^2}^2
  \notag\\
  ={}&
  -\int_{\mathbb R^n}
  \bigl(
    \rho_t v\cdot\nabla v
    +\rho\partial_tv\cdot\nabla v
    +\rho v\cdot\nabla\partial_tv
  \bigr)\cdot w\,dx
  +\int_{\mathbb R^n}P'(\rho)\rho_t\,\diver w\,dx\notag\\
  &-\int_{\mathbb R^n}
  \partial_t(\rho\mathbb F\mathbb F^{\mathsf T})
  :\nabla w\,dx
  -\mu\int_{\mathbb R^n}\nabla h:\nabla w\,dx
  -(\mu+\xi)\int_{\mathbb R^n}
    \diver h\,\diver w\,dx.
  \label{ut-energy}
\end{align}
Using the continuity and deformation equations, the Sobolev
embeddings $H^1\hookrightarrow L^4$ and
$H^2\hookrightarrow L^\infty$, and H\"older's and Young's
inequalities to estimate the remaining terms in
\eqref{ut-energy}, we obtain, for any sufficiently small
$\delta>0$,
\begin{align}
  &\frac12\|\sqrt{\rho}\,w(t)\|_{L^2}^2
  +\mu\int_0^t\|\nabla w\|_{L^2}^2\,ds
  +(\mu+\xi)\int_0^t\|\diver w\|_{L^2}^2\,ds
  \notag\\
  &\quad\leq
  \frac12\|\sqrt{\rho_0}\,w(0)\|_{L^2}^2
  +\delta\int_0^t
    \bigl(
      \|\nabla w\|_{L^2}^2
      +\|\nabla\partial_tv\|_{L^2}^2
    \bigr)\,ds
  +C_\delta\int_0^t
    \bigl(1+\|v\|_{H^2}^2\bigr)
    \|\sqrt{\rho}\,w\|_{L^2}^2\,ds
  \notag\\
  &\qquad
  +C_\delta\int_0^t
  \Bigl[
    1+\|v\|_{H^2}^6
    +\|v\|_{H^2}^2\|\partial_tv\|_{L^2}^2
    +\|\nabla h\|_{L^2}^2
    +\bigl(1+\|v\|_{H^2}^2\bigr)
    \bigl(
      \|\nabla\rho\|_{L^2}^2
      +\|\nabla\mathbb F\|_{L^2}^2
    \bigr)
  \Bigr]\,ds.
  \label{ut-final-energy}
\end{align}
Choosing $\delta$ sufficiently small and applying
Gronwall's inequality, we deduce from 
\eqref{magnetic-correction-bound}, 
\eqref{w-initial-bound}, and \eqref{ut-final-energy} that
\[
  \|\sqrt{\rho}\,w\|_{L^\infty(0,T;L^2)}^2
  +\int_0^T\|\nabla w\|_{L^2}^2\,dt
  \leq C.
\]
Since $\partial_tu=w+h$ and $\rho$ is bounded below,
it follows from \eqref{magnetic-correction-bound} that
\[
  \|\sqrt{\rho}\,\partial_tu\|_{L^\infty(0,T;L^2)}^2
  +\int_0^T\|\nabla\partial_tu\|_{L^2}^2\,dt
  \leq C.
\]
Combining the above estimate with \eqref{u-first-final}, we obtain
\begin{align}
  &\sup_{0<t<T}
  \Bigl(
    \|\sqrt{\rho}\,\partial_tu(t)\|_{L^2}^2
    +\|\nabla u(t)\|_{L^2}^2
  \Bigr)
  +\int_0^T
  \Bigl(
    \|\sqrt{\rho}\,\partial_tu\|_{L^2}^2
    +\|\nabla\partial_tu\|_{L^2}^2
  \Bigr)\,dt
  \leq C.
  \label{ut-regularity-estimate}
\end{align}
Therefore,
\begin{align}
  \sqrt{\rho}\,\partial_tu
  \in L^\infty(0,T;L^2),\quad
  \partial_tu
  \in L^2(0,T;H^1),\quad
  \nabla u
  \in L^\infty(0,T;L^2).
  \label{ut-regularity}
\end{align}

Third, we prove that $u\in L^\infty(0,T;H^2)\cap L^2(0,T;W^{2,q})$. To this end, we rewrite $\eqref{eq3.1}_2$ as
\begin{align}
  \rho\partial_tu
  -\mu\Delta u
  -(\mu+\xi)\nabla\diver u=f,
  \label{elliptic-u-equation}
\end{align}
where
\begin{align*}
  f={}&
  -\rho v\cdot\nabla v
  -\nabla P(\rho)
  +\diver(\rho\mathbb F\mathbb F^{\mathsf T})
  +A\nabla|\nabla M|^2
  -2A\diver(\nabla M\odot\nabla M)
  -\mu_0(\nabla M)^{\mathsf T}H_{\rm ext}.
\end{align*}
We infer from Lemmas \ref{density}--\ref{LLG}, \eqref{ut-regularity}, and the Sobolev embeddings \(H^2\hookrightarrow L^\infty\) and
\(H^1\hookrightarrow L^q\) that
\begin{align}
  f\in L^\infty(0,T;L^2) \cap L^2(0,T;L^q),\quad 
  u_t \in L^\infty(0,T;L^2) \cap L^2(0,T;L^q).
  \label{examp1}
\end{align}
Now applying the Lam\'e estimates to \eqref{elliptic-u-equation}, we obtain
\begin{align*}
  \|u\|_{L^\infty(0,T;H^2)}+\|u\|_{L^2(0,T;W^{2,q})} \leq C.
\end{align*}
Thus, we conclude that \(u\in\mathcal{S}\).

Finally, we show that $u\in C([0,T];H^2)$.
Since $u\in L^2(0,T;H^2)$ and $u_t\in L^2(0,T;H^1)$,
we have $u\in C([0,T];H^1)$. Moreover, it follows from
\eqref{magnetic-correction-bound}, \eqref{time-differentiated-u}
and \eqref{ut-regularity} that
$\rho w\in C([0,T];L^2)$.
In view of Lemmas~\ref{density}--\ref{deformation} and
$v\in\mathcal S$, we deduce from \eqref{rhow-equation} that
\begin{align*}
\mu\Delta u+(\mu+\xi)\nabla\diver u\in C([0,T];L^2).
\end{align*}
This, together with $u\in C([0,T];H^1)$ and the Lam\'e estimate
(see Lemma~\ref{lem_lame}), implies that $u\in C([0,T];H^2)$.

\subsection{Local solvability of \texorpdfstring{\eqref{eq1}}{(1.1)}}\label{subsec_2.5}

\

We define the mapping
\begin{align*}
  u=\mathcal H(v),
\end{align*}
through the mappings
$\rho=\mathcal I(v)$, $\mathbb F=\mathcal T(v)$,
$M=\mathcal U(v)$, and
$(v,\mathcal I(v),\mathcal T(v),\mathcal U(v))\mapsto u$.
Thus, a solution to \eqref{eq1} corresponds to a fixed
point of $\mathcal H$. We prove the existence of
such a fixed point by applying the Schauder-Tychonoff
fixed-point theorem.

For some $T>0$ and $q$ satisfying \eqref{qq}, we define
\begin{align}
  \mathcal W
  =
  \Big\{
    v\in\mathcal S:
    \max\big\{
      \|v\|_{L^2(0,T;W^{2,q}\cap H^2)},
      \|v_t\|_{L^\infty(0,T;L^2)},
      \|v\|_{L^\infty(0,T;H^2)},
      \|v_t\|_{L^2(0,T;H^1)}
    \big\}
    \leq r_0
  \Big\},
  \label{M-fixed}
\end{align}
where $r_0= C_0\Big(\|u_0\|_{H^2}+\|u_0\|_{L^\infty}\|\nabla u_0\|_{L^2}+\|\rho_0-1\|_{H^1 \cap W^{1,q}}+\|\mathbb F_0-\mathbb I\|_{H^1 \cap W^{1,q}} + \|\nabla M_0\|_{H^2} + \|H_{\rm ext}\|_{L^\infty(0,T;H^2)}\Big)$ with some sufficiently large $C_0>0$.
Recall that the choice of $T_0$ in Lemma~\ref{LLG}
depends on $\|v\|_{L^\infty(0,T;H^2)}$.
Thus, the time $T$ could eventually be chosen uniformly for all $v\in\mathcal W$. It is clear that $\mathcal W$ is a compact and convex set in $L^2_{\rm loc}(Q_T)$. 
Hence, it suffices to show that $\mathcal H(\mathcal W)\subseteq\mathcal W$ and
$\mathcal H$ is continuous on $\mathcal W$ with
respect to the $L^2_{\rm loc}(Q_T)$ topology.


\medskip
\noindent
\textbf{Step 1: To prove
$\mathcal H(\mathcal W)\subseteq\mathcal W$
for some sufficiently small $T>0$.}

In what follows, $C_{r_0}$ denotes some constant that only depends on $r_0$ and is independent of the  choice of $v\in\mathcal W$.
For $v\in\mathcal W$, 
from Lemmas~\ref{density}--\ref{LLG}, we have, for
$0\leq t\leq T$,
\begin{align}
  \begin{cases}
    \displaystyle
    \alpha e^{-C\sqrt{t}r_0}
    \leq\rho(t,x)\leq
    \beta e^{C\sqrt{t}r_0},\\[2mm]
    \displaystyle
    \|\nabla\rho\|_{L^\infty(0,t;L^q\cap L^2)}
    \leq
    \bigl(
      \|\nabla\rho_0\|_{L^q\cap L^2}
      +C\sqrt{t}r_0
    \bigr)e^{C\sqrt{t}r_0},\\[2mm]
    \displaystyle
    \|\mathbb H\|_{L^\infty(0,t;W^{1,q}\cap H^1)}
    \leq
    \bigl(
      \|\mathbb H_0\|_{W^{1,q}\cap H^1}
      +C\sqrt{t}r_0
    \bigr)e^{C\sqrt{t}r_0},\\[2mm]
    \displaystyle
    \|\nabla M\|_{L^\infty(0,t;H^2)}^2
    \leq
    \|\nabla M_0\|_{H^2}^2+C_{r_0}t.
  \end{cases}
  \label{fixed-fields-bound}
\end{align}
First, taking $T$ sufficiently small such that $C\sqrt{T}r_0\leq\log 2$ and $C_{r_0}T\leq1$, we have \(\frac{\alpha}{2}\leq\rho\leq2\beta\)
and the bounds in \eqref{fixed-fields-bound} are independent of $r_0$.
Next, we estimate $\partial_t u$.
Recall that
$w=\partial_t u-h$, where $h=\rho^{-1}b$ (see \eqref{modified ut}).
By \eqref{magnetic-correction-bound},
\eqref{w-initial-bound}, and \eqref{fixed-fields-bound}, 
there exists a constant $K$, depending only on the initial
data and $\|H_{\rm ext}\|_{L^\infty(0,T;H^2)}$, such that
\begin{align}
  &\|\sqrt{\rho_0}\,w(0)\|_{L^2}^2
  +\|\sqrt{\rho}\,h\|_{L^\infty(0,T;L^2)}^2
  +\|h\|_{L^\infty(0,T;H^1)}^2
  \leq K,
  \label{fixed-h-bound}
\end{align}
where $K$ is independent of $r_0$ and the particular choice
of $v\in\mathcal W$.
It follows from \eqref{ut-final-energy},
\eqref{fixed-fields-bound}, and \eqref{fixed-h-bound} that
\begin{align}
  &\frac12\|\sqrt{\rho}\,w(t)\|_{L^2}^2
  +\frac{\mu}{2}\int_0^t\|\nabla w\|_{L^2}^2\,ds
  +(\mu+\xi)\int_0^t\|\diver w\|_{L^2}^2\,ds
  \notag\\
  &\quad\leq
  \frac12\|\sqrt{\rho_0}\,w(0)\|_{L^2}^2
  +C_\delta t(1+r_0^2)
    \|\sqrt{\rho}\,w\|_{L^\infty(0,t;L^2)}^2
  +\delta r_0^2
  +C_\delta t(1+r_0^2+r_0^4+r_0^6).
  \label{fixed-w-energy}
\end{align}
Taking $T\leq1$ sufficiently small so that
$C_\delta T(1+r_0^2)$ is small enough, 
we obtain from \eqref{fixed-w-energy} that
\begin{align*}
  &\|\sqrt{\rho}\,w\|_{L^\infty(0,T;L^2)}^2
  +\|w\|_{L^2(0,T;H^1)}^2 \leq
  CK+C\delta r_0^2
  +C_\delta T(1+r_0^2+r_0^4+r_0^6).
\end{align*}
It follows from the identity $\partial_t u=w+h$, the above inequality, and \eqref{fixed-h-bound} that
\begin{align}
  \|\sqrt{\rho}\,\partial_t u\|_{L^\infty(0,T;L^2)}^2
  +\|\partial_t u\|_{L^2(0,T;H^1)}^2
  &\leq
  2\|\sqrt{\rho}\,w\|_{L^\infty(0,T;L^2)}^2
  +2\|w\|_{L^2(0,T;H^1)}^2
  +2(1+T)K
  \notag\\
  &\leq
  CK+C\delta r_0^2
  +C_\delta T(1+r_0^2+r_0^4+r_0^6).
  \label{fixed-ut-energy}
\end{align}
Let $\eta>0$ be a small constant to be fixed below.
Choose $r_0\geq1$ sufficiently large such that
\begin{align*}
  CK\leq\frac{\eta^2r_0^2}{3}.
\end{align*}
Then take $\delta>0$ sufficiently small such that
$C\delta\leq\eta^2/3$. 
Besides, we choose sufficiently small $T$ such that
\begin{align*}
  C_\delta T(1+r_0^2+r_0^4+r_0^6)
  \leq\frac{\eta^2r_0^2}{3}.
\end{align*}
Hence, we derive
\begin{align}
  \|\sqrt{\rho}\,\partial_t u\|_{L^\infty(0,T;L^2)}^2
  +\|\partial_t u\|_{L^2(0,T;H^1)}^2
  \leq\eta^2r_0^2.
  \label{guodu1}
\end{align}

Now we turn to estimate $\|u\|_{L^\infty(0,T;H^2)}$. Rewrite
$\eqref{eq3.1}_2$ as
\begin{align*}
  -\mu\Delta u-(\mu+\xi)\nabla\diver u
  =-\rho \partial_t u-\rho v\cdot\nabla v-\nabla P(\rho)
   +\diver(\rho\mathbb F\mathbb F^{\mathsf T})+b.
\end{align*}
By \eqref{b-estimate} and \eqref{fixed-fields-bound}, we have
\begin{align}\label{bonud1}
    \|\nabla P(\rho)\|_{L^\infty(0,T;L^2\cap L^q)}
  +\|\diver(\rho\mathbb F\mathbb F^{\mathsf T})
    \|_{L^\infty(0,T;L^2\cap L^q)}
  +\|b\|_{L^\infty(0,T;H^1)}
  \leq C_*,
\end{align}
where $C_*$ can be estimated as in \eqref{fixed-ut-energy}.
Hence, it follows from the $L^2$ estimate of the Lam\'e operator and
\eqref{guodu1} that
\begin{align}
  \|\nabla^2u\|_{L^\infty(0,T;L^2)}
  &\leq
  C\|\sqrt{\rho}\,\partial_t u\|_{L^\infty(0,T;L^2)}
  +C\|v\|_{L^\infty(0,T;L^\infty)}
     \|\nabla v\|_{L^\infty(0,T;L^2)}
  +C_*
  \notag\\
  &\leq
  C\eta r_0
  +C\|v\|_{L^\infty(0,T;L^\infty)}
     \|\nabla v\|_{L^\infty(0,T;L^2)}
  +C_*.
  \label{uH2}
\end{align}
To control the term $\|v\|_{L^\infty(0,T;L^\infty)}\|\nabla v\|_{L^\infty(0,T;L^2)}$, we recall that $v(0)=u_0$. 
Take
$r_0\geq\max\{1,\|u_0\|_{H^2}\}$.
It follows from the definition of
$\mathcal W$ that
\[
  \|v(t)-u_0\|_{L^2}
  \leq\int_0^t\|v_t(s)\|_{L^2}\,ds
  \leq Ctr_0.
\]
By the Sobolev embedding $H^{\frac{7}{4}}\hookrightarrow L^\infty$, one has
\begin{align}
  \|v(t)-u_0\|_{L^\infty}
  &\leq C\|v(t)-u_0\|_{H^{\frac{7}{4}}}\leq
  C\|v(t)-u_0\|_{L^2}^{\frac{1}{8}}
   \|v(t)-u_0\|_{H^2}^{\frac{7}{8}}
  \leq Cr_0t^{\frac{1}{8}},
  \notag\\
  \|\nabla(v(t)-u_0)\|_{L^2}
  &\leq
  C\|v(t)-u_0\|_{L^2}^{\frac{1}{2}}
   \|v(t)-u_0\|_{H^2}^{\frac{1}{2}}
  \leq Cr_0t^{\frac{1}{2}}.
  \label{fixed-v-continuity}
\end{align}
Hence, for $T\leq1$, we have
\begin{align*}
  \|v\|_{L^\infty(0,T;L^\infty)}
   \|\nabla v\|_{L^\infty(0,T;L^2)}
   &\leq
  \bigl(\|u_0\|_{L^\infty}+Cr_0T^{1/8}\bigr)
  \bigl(\|\nabla u_0\|_{L^2}+Cr_0T^{1/2}\bigr)
  \\
  &\leq
  \|u_0\|_{L^\infty}\|\nabla u_0\|_{L^2}
  +C_{r_0}T^{1/8}.
\end{align*}
Substituting this estimate into \eqref{uH2}, we obtain
\[
  \|\nabla^2u\|_{L^\infty(0,T;L^2)}
  \leq C\eta r_0+C_*+C_{r_0}T^{1/8}.
\]
In addition, from the identity
\[
  u(t)=u_0+\int_0^t \partial_t u(s)\,ds
\]
and \eqref{guodu1}, we have
\[
  \|u\|_{L^\infty(0,T;L^2)}
  \leq\|u_0\|_{L^2}+C\eta Tr_0,
\]
which together with \eqref{uH2} yields
\[
  \|u\|_{L^\infty(0,T;H^2)}
  \leq (\|u\|_{L^\infty(0,T;L^2)}+\|\nabla^2 u\|_{L^\infty(0,T;L^2)}) \leq C\eta r_0+C_*+C_{r_0}T^{1/8}.
\]
Choosing $\eta$ sufficiently small, $r_0$ sufficiently large, and then $T$ sufficiently small such that
\begin{align*}
C\eta\leq\frac{1}{3}, \quad C_*\leq \frac{r_0}{3},\quad C_{r_0}T^{\frac{1}{8}}\leq \frac{r_0}{3},
\end{align*}
we obtain
\begin{equation}\label{fixed-u-H2}
\|u\|_{L^\infty(0,T;H^2)}\leq r_0.
\end{equation}

Finally, we estimate $\|u\|_{L^2(0,T;W^{2,q})}$.
By the $L^q$ estimate of the Lam\'e operator and \eqref{bonud1}, we derive
\begin{align*}
  \int_0^T\|u\|_{W^{2,q}}^2\,dt
  &\leq
  C\int_0^T
  \Bigl(
    \|u\|_{L^q}^2+\|\partial_t u\|_{L^q}^2
    +\|v\|_{L^\infty}^2\|\nabla v\|_{L^q}^2
    +1
  \Bigr)\,dt
  \notag\\
  &\leq
  CTr_0^2
  +C\|\partial_t u\|_{L^2(0,T;H^1)}^2
  +CTr_0^4+CT \leq
  C\eta^2r_0^2+CT(1+r_0^2+r_0^4),
\end{align*}
where we have used the fact that $H^1 \hookrightarrow L^q$,
\eqref{guodu1}, and \eqref{fixed-u-H2}.
It follows that
\begin{align*}
  \|u\|_{L^2(0,T;W^{2,q}\cap H^2)}^2
  &\leq
  C\Bigl(
    \|u\|_{L^2(0,T;W^{2,q})}^2
    +\|u\|_{L^2(0,T;H^2)}^2
  \Bigr)
\leq
  C\eta^2r_0^2+CT(1+r_0^2+r_0^4)
  \leq r_0^2
\end{align*}
provided \(C\eta^2 \leq \frac{1}{2}\) and $CT(1+r_0^2+r_0^4) \leq \frac{1}{2}r_0^2$.
Combining the above inequality, \eqref{guodu1}, and
\eqref{fixed-u-H2}, we prove that
$\mathcal H(\mathcal W)\subseteq\mathcal W$.

\medskip
\noindent
\textbf{Step 2: To prove the continuity of
$\mathcal H$ on $\mathcal W$ with respect to the
$L^2_{\rm loc}(Q_T)$ topology.}

Suppose that $\{v_j\}_{j=1}^\infty\subseteq\mathcal W$ converges to $v$ in $L^2_{\rm loc}(Q_T)$. 
Set
\begin{align*}
  V_j=v_j-v,\qquad
  r_j=\rho_j-\rho,\qquad
  G_j=\mathbb F_j-\mathbb F,\qquad
  N_j=M_j-M,\qquad
  U_j=u_j-u.
\end{align*}
Notice that all these differences vanish at $t=0$.
To prove the continuity with respect to the $L^2_{\rm loc}(Q_T)$ topology, we further introduce the following weight function:
\begin{align*}
  \omega(x)=e^{-\sqrt{1+|x|^2}},
\end{align*}
and define
\begin{align*}
  \|f\|_{L^2_\omega}^2
  :=\int_{\mathbb R^n}\omega|f|^2\,dx,
  \qquad
  \|f\|_{H^1_\omega}^2
  :=\int_{\mathbb R^n}
     \omega\bigl(|f|^2+|\nabla f|^2\bigr)\,dx.
\end{align*}
Since $|\nabla\omega|\leq\omega$, we have
\begin{align*}
  \|\nabla(\sqrt{\omega}f)\|_{L^2}
  \leq
  \|\nabla f\|_{L^2_\omega}
  +\frac12\|f\|_{L^2_\omega},
\end{align*}
which combined with the Sobolev embedding
$H^1 \hookrightarrow L^{\frac{2q}{q-2}}$ gives
\begin{align}
  \|\sqrt{\omega}f\|_{L^\frac{2q}{q-2}}
  \leq C\|\sqrt{\omega}f\|_{H^1}
  \leq C\|f\|_{H^1_\omega}.
  \label{fixed-weighted-sobolev}
\end{align}
 
We first provide the estimates for $\|r_j\|_{L^2_\omega}$ and $\|G_j\|_{L^2_\omega}$.
Testing the difference equations for \(r_j\) and \(G_j\) with \(\omega r_j\) and \(\omega G_j\), respectively, and using H\"older's and Young's inequalities, the fact that \(|\nabla \omega| \leq \omega\), and \eqref{fixed-weighted-sobolev}, we obtain 
\begin{align}
  \frac{d}{dt}(\|r_j\|_{L^2_\omega}^2+\|G_j(t)\|_{L^2_\omega}^2)
  \leq
  a_j(t)(\|r_j\|_{L^2_\omega}^2+\|G_j(t)\|_{L^2_\omega}^2)
  +C_{r_0}\|V_j\|_{H^1_\omega}^2,
  \label{fixed-density-energy}
\end{align}
where 
\(a_j(t)
  =C\bigl(
    1+\|v_j(t)\|_{L^\infty}
     +\|\nabla v_j(t)\|_{L^\infty}
  \bigr) \in L^1(0,T) 
\)
guaranteed by the definition of $\mathcal W$ and the Sobolev embedding
$W^{2,q}\hookrightarrow W^{1,\infty}$.
Then, we deduce from Gronwall's inequality that
\begin{align}
  \|r_j(t)\|_{L^2_\omega}^2+  \|G_j(t)\|_{L^2_\omega}^2
\leq
  C_{r_0}\int_0^t
    \|V_j(s)\|_{H^1_\omega}^2\,ds.
  \label{fixed-density-stability}
\end{align}

Next, we estimate $\|N_j\|_{L^2_\omega}$ and $\|\nabla N_j\|_{L^2_\omega}$.
By \eqref{fixed-fields-bound} and the Sobolev
embeddings $H^1 \hookrightarrow L^4$ and  $H^2 \hookrightarrow L^\infty$, we have
\begin{align*}
  \|\nabla M_j\|_{L^\infty}
  +\|\nabla M\|_{L^\infty}
  +\|\Delta M\|_{L^4}
  +\|H_{\rm ext}\|_{L^\infty}
  \leq C.
\end{align*}
Moreover, $|M_j|=|M|=1$.
Now subtracting the two LLG equations and using
\begin{align*}
  |\nabla M_j|^2M_j-|\nabla M|^2M
  &=
  |\nabla M_j|^2N_j
  +\bigl((\nabla M_j+\nabla M):\nabla N_j\bigr)M,\\
  M_j\times\Delta M_j-M\times\Delta M
  &=
  M_j\times\Delta N_j+N_j\times\Delta M,\\
  (M_j\cdot H_{\rm ext})M_j
  -(M\cdot H_{\rm ext})M
  &=
  (M_j\cdot H_{\rm ext})N_j
  +(N_j\cdot H_{\rm ext})M,
\end{align*}
we obtain
\begin{align}
  \partial_tN_j-2A\lambda\Delta N_j
  +2A\gamma M_j\times\Delta N_j
  =\mathcal R_j
  \label{fixed-M-difference}
\end{align}
with \(N_j(0)=0\), where
\begin{align*}
  \mathcal R_j
  =&
  -v_j\cdot\nabla N_j-V_j\cdot\nabla M+2A\lambda|\nabla M_j|^2N_j
  +2A\lambda
    \bigl((\nabla M_j+\nabla M):\nabla N_j\bigr)M\\
  &-2A\gamma N_j\times\Delta M-\lambda\mu_0
    \bigl[
      (M_j\cdot H_{\rm ext})N_j
      +(N_j\cdot H_{\rm ext})M
    \bigr]
  -\gamma\mu_0N_j\times H_{\rm ext}.
\end{align*}
Taking the inner product of
\eqref{fixed-M-difference} with $\omega N_j$
gives
\begin{align}
  &\frac12\frac{d}{dt}\|N_j\|_{L^2_\omega}^2
  +2A\lambda\|\nabla N_j\|_{L^2_\omega}^2
  \notag\\
  &\quad=
  -2A\lambda\int_{\mathbb R^n}
    (\nabla\omega\cdot\nabla N_j)\cdot N_j\,dx
  -2A\gamma\int_{\mathbb R^n}
    \omega(M_j\times\Delta N_j)\cdot N_j\,dx+
  \int_{\mathbb R^n}\omega\mathcal R_j\cdot N_j\,dx.
  \label{fixed-M-L2-identity}
\end{align}
Using $|M_j|=|M|=1$, the Sobolev embedding $H^1\hookrightarrow L^4$, H\"older's inequality, and \eqref{fixed-weighted-sobolev}, we obtain
\begin{align}\label{fixed-M-remainder}
\|\mathcal R_j\|_{L^2_\omega}^2
&\leq C_{r_0}\bigl(\|N_j\|_{H^1_\omega}^2+\|V_j\|_{L^2_\omega}^2
+\|\sqrt{\omega}N_j\|_{L^4}^2\|\Delta M\|_{L^4}^2\bigr)\leq C_{r_0}\bigl(\|N_j\|_{H^1_\omega}^2+\|V_j\|_{L^2_\omega}^2\bigr).
\end{align}
We next focus on the second term on the right-hand side of \eqref{fixed-M-L2-identity}.
By integration by parts
and the fact that $(M_j\times\partial_kN_j)\cdot\partial_kN_j=0$, it follows that
\begin{align}\label{guodu2}
  &\Big|\int_{\mathbb R^n}
    \omega(M_j\times\Delta N_j)\cdot N_j\,dx\Big|\notag\\
   &=\Big|-\sum_{k=1}^n\int_{\mathbb R^n}
    \omega(\partial_kM_j\times\partial_kN_j)
    \cdot N_j\,dx-
  \sum_{k=1}^n\int_{\mathbb R^n}
    (\partial_k\omega)
    (M_j\times\partial_kN_j)\cdot N_j\,dx\Big|\notag\\
  &\leq
  C\|\nabla N_j\|_{L^2_\omega}
   \|N_j\|_{L^2_\omega}.
\end{align}
Also, we have
\begin{align}\label{guodu3}
  \left|
    \int_{\mathbb R^n}
      (\nabla\omega\cdot\nabla N_j)\cdot N_j\,dx
  \right|
  \leq
  \|\nabla N_j\|_{L^2_\omega}
  \|N_j\|_{L^2_\omega}.
\end{align}
Combining \eqref{fixed-M-remainder}--\eqref{guodu3} and Young's
inequality,
we derive from \eqref{fixed-M-L2-identity} that
\begin{align}
  \frac12\frac{d}{dt}\|N_j\|_{L^2_\omega}^2
  +A\lambda\|\nabla N_j\|_{L^2_\omega}^2
  \leq
  C_{r_0}\bigl(
    \|N_j\|_{L^2_\omega}^2
    +\|V_j\|_{L^2_\omega}^2
  \bigr).
  \label{fixed-M-L2-energy}
\end{align}

Now we turn to estimate $\|\nabla N_j\|_{L^2_\omega}$. To this end, we need to test
\eqref{fixed-M-difference} with
$-\diver(\omega\nabla N_j)$.
Set
$
  \zeta_j=(\nabla\log\omega)\cdot\nabla N_j,
$
which satisfies $\|\zeta_j\|_{L^2_\omega}
  \leq\|\nabla N_j\|_{L^2_\omega}.$
Then one has
$
  -\diver(\omega\nabla N_j)
  =-\omega(\Delta N_j+\zeta_j).
$
Using
$(M_j\times\Delta N_j)\cdot\Delta N_j=0$,
we find
\begin{align*}
  &\frac12\frac{d}{dt}
    \|\nabla N_j\|_{L^2_\omega}^2
  +2A\lambda\|\Delta N_j\|_{L^2_\omega}^2
  \notag\\
  & \quad =
  -2A\lambda\int_{\mathbb R^n}
    \omega\Delta N_j\cdot\zeta_j\,dx
  +2A\gamma\int_{\mathbb R^n}
    \omega(M_j\times\Delta N_j)\cdot\zeta_j\,dx-
  \int_{\mathbb R^n}
    \omega\mathcal R_j\cdot(\Delta N_j+\zeta_j)\,dx\notag\\
    & \quad \leq 
  C\|\Delta N_j\|_{L^2_\omega}
   \|\nabla N_j\|_{L^2_\omega}+\|\mathcal R_j\|_{L^2_\omega}
  \bigl(
    \|\Delta N_j\|_{L^2_\omega}
    +\|\nabla N_j\|_{L^2_\omega}
  \bigr)\notag\\
  & \quad \leq 
  \varepsilon\|\Delta N_j\|_{L^2_\omega}^2
  + C_\varepsilon\|\nabla N_j\|_{L^2_\omega}^2 
  + \varepsilon\|\Delta N_j\|_{L^2_\omega}^2
  +C_{\varepsilon,r_0}
    \bigl(
      \|N_j\|_{H^1_\omega}^2
      +\|V_j\|_{L^2_\omega}^2
    \bigr)\notag\\
  & \quad \leq
  2\varepsilon\|\Delta N_j\|_{L^2_\omega}^2 + C_{\varepsilon,r_0}
    \bigl(
      \|N_j\|_{H^1_\omega}^2
      +\|V_j\|_{L^2_\omega}^2
    \bigr),
\end{align*}
which further by taking $\varepsilon$ sufficiently small yields
\begin{align}
  \frac12\frac{d}{dt}
    \|\nabla N_j\|_{L^2_\omega}^2
  +A\lambda\|\Delta N_j\|_{L^2_\omega}^2
  \leq
  C_{r_0}\bigl(
    \|N_j\|_{H^1_\omega}^2
    +\|V_j\|_{L^2_\omega}^2
  \bigr).
  \label{fixed-M-gradient-energy}
\end{align}
Adding \eqref{fixed-M-L2-energy} and
\eqref{fixed-M-gradient-energy} and applying
Gronwall's inequality with $N_j(0)=0$, we obtain
\begin{align}
  &\|N_j\|_{L^\infty(0,T;H^1_\omega)}^2
  +\int_0^T
    \bigl(
      \|\nabla N_j\|_{L^2_\omega}^2
      +\|\Delta N_j\|_{L^2_\omega}^2
    \bigr)\,dt\leq
  C_{r_0}\int_0^T\|V_j\|_{L^2_\omega}^2\,dt.
  \label{fixed-M-stability}
\end{align}

It remains to estimate the velocity difference $U_j$.
Define
\begin{align*}
  \mathbb S_j
  :=&
  -\bigl(P(\rho_j)-P(\rho)\bigr)\mathbb I
  +\rho_j\mathbb F_j\mathbb F_j^{\mathsf T}
  -\rho\mathbb F\mathbb F^{\mathsf T}\\
  &+
  A\bigl(|\nabla M_j|^2-|\nabla M|^2\bigr)\mathbb I-
  2A\bigl(
    \nabla M_j\odot\nabla M_j
    -\nabla M\odot\nabla M
  \bigr)\\
  =&-\bigl(P(\rho_j)-P(\rho)\bigr)\mathbb I
  +r_j\mathbb F_j\mathbb F_j^{\mathsf T}
  +\rho G_j\mathbb F_j^{\mathsf T}
  +\rho\mathbb F G_j^{\mathsf T}\\
  &+A\Big((\nabla M_j+\nabla M):\nabla N_j\Big)\mathbb I-2A\big(\nabla N_j\odot\nabla M_j
  +\nabla M\odot\nabla N_j\big).
\end{align*}
By \eqref{fixed-fields-bound}, it is straightforward to verify that
\begin{align}
  \|\mathbb S_j\|_{L^2_\omega}^2
  \leq C\bigl(
    \|r_j\|_{L^2_\omega}^2
    +\|G_j\|_{L^2_\omega}^2
    +\|\nabla N_j\|_{L^2_\omega}^2
  \bigr).
  \label{fixed-u-stress-bound}
\end{align}
Now from \eqref{eq3.1}, we have the following equation for $U_j$:
\begin{align}
  &\rho_j\partial_tU_j
  -\mu\Delta U_j
  -(\mu+\xi)\nabla\diver U_j
  \notag\\
  &\quad=
  -r_j\partial_t u-r_j(v\cdot\nabla v)
  -\rho_j(V_j\cdot\nabla v_j)
  -\rho_j(v\cdot\nabla V_j)+
  \diver\mathbb S_j
  -\mu_0(\nabla N_j)^{\mathsf T}H_{\rm ext},
  \label{fixed-u-difference}
\end{align}
with $U_j(0)=0$.
Taking the $L^2$ inner product of
\eqref{fixed-u-difference} with $\omega U_j$,
then using integration by parts, the identity
$\partial_t\rho_j=-\diver(\rho_jv_j)$, 
and the uniform bounds in Step~1, we obtain
\begin{align}
  \frac12\frac{d}{dt}
    \|\sqrt{\rho_j}\,U_j\|_{L^2_\omega}^2
  +c\|\nabla U_j\|_{L^2_\omega}^2
  \leq
  C_{r_0}\|\sqrt{\rho_j}\,U_j\|_{L^2_\omega}^2
  +\sum_{k=1}^6|D_k|,
  \label{fixed-u-energy-preliminary}
\end{align}
where $c>0$ is some constant.
By H\"older's and Young's inequalities,
\eqref{fixed-weighted-sobolev},
\eqref{fixed-u-stress-bound}, and the uniform bounds
in Step~1, we have, for any $\varepsilon>0$,
\begin{align*}
  D_1
  &=
    -\int_{\mathbb R^n}
      \omega r_j\partial_t u\cdot U_j\,dx
  \leq
  C\|\partial_t u\|_{H^1}
    \|r_j\|_{L^2_\omega}
    \|U_j\|_{H^1_\omega}\\
  &\leq
  \varepsilon\|\nabla U_j\|_{L^2_\omega}^2
  +C_\varepsilon\|\partial_t u\|_{H^1}^2
    \|r_j\|_{L^2_\omega}^2
  +C_\varepsilon
    \|\sqrt{\rho_j}\,U_j\|_{L^2_\omega}^2,\\
  D_2
  &=
    -\int_{\mathbb R^n}
      \omega r_j(v\cdot\nabla v)\cdot U_j\,dx
  \leq
  C\|v\|_{L^\infty}\|\nabla v\|_{L^4}
    \|r_j\|_{L^2_\omega}\|U_j\|_{H^1_\omega}\\
  &\leq
  \varepsilon\|\nabla U_j\|_{L^2_\omega}^2
  +C_{\varepsilon,r_0}
    \bigl(
      \|r_j\|_{L^2_\omega}^2
      +\|\sqrt{\rho_j}\,U_j\|_{L^2_\omega}^2
    \bigr),\\
  D_3
  &=
    -\int_{\mathbb R^n}
      \omega\rho_j(V_j\cdot\nabla v_j)\cdot U_j\,dx
  \leq
  C\|\nabla v_j\|_{L^4}
    \|\sqrt{\omega}V_j\|_{L^4}
    \|U_j\|_{L^2_\omega}\leq
  C_{r_0}\bigl(
    \|V_j\|_{H^1_\omega}^2
    +\|\sqrt{\rho_j}\,U_j\|_{L^2_\omega}^2
  \bigr),\\
  D_4
  &=
    -\int_{\mathbb R^n}
      \omega\rho_j(v\cdot\nabla V_j)\cdot U_j\,dx
  \leq
  C\|v\|_{L^\infty}
    \|\nabla V_j\|_{L^2_\omega}
    \|U_j\|_{L^2_\omega}\leq
  C_{r_0}\bigl(
    \|V_j\|_{H^1_\omega}^2
    +\|\sqrt{\rho_j}\,U_j\|_{L^2_\omega}^2
  \bigr),\\
  D_5
  &=
    -\int_{\mathbb R^n}
      \mathbb S_j:\nabla(\omega U_j)\,dx
  \leq
  C\|\mathbb S_j\|_{L^2_\omega}
    \|U_j\|_{H^1_\omega}\\
  &\leq
  \varepsilon\|\nabla U_j\|_{L^2_\omega}^2
  +C_\varepsilon\bigl(
    \|r_j\|_{L^2_\omega}^2
    +\|G_j\|_{L^2_\omega}^2
    +\|\nabla N_j\|_{L^2_\omega}^2
    +\|\sqrt{\rho_j}\,U_j\|_{L^2_\omega}^2
  \bigr),\\
  D_6
  &=
    -\mu_0\int_{\mathbb R^n}
      \omega
      \bigl((\nabla N_j)^{\mathsf T}H_{\rm ext}\bigr)
      \cdot U_j\,dx
  \leq
  C\|H_{\rm ext}\|_{L^\infty}
    \|\nabla N_j\|_{L^2_\omega}
    \|U_j\|_{L^2_\omega}\leq
  C\big(
    \|\nabla N_j\|_{L^2_\omega}^2
    +\|\sqrt{\rho_j}\,U_j\|_{L^2_\omega}^2
  \big).
\end{align*}
Substituting the above estimates $D_i~(i=1,\ldots,6)$ into
\eqref{fixed-u-energy-preliminary}
and choosing $\varepsilon$ sufficiently small,
we obtain
\begin{align}
  &\frac{d}{dt}
    \|\sqrt{\rho_j}\,U_j\|_{L^2_\omega}^2
  +c\|\nabla U_j\|_{L^2_\omega}^2
  \notag\\
  &\quad
  \leq
  C_{r_0}\|\sqrt{\rho_j}\,U_j\|_{L^2_\omega}^2
  +C_{r_0}\bigl(1+\|\partial_t u\|_{H^1}^2\bigr)
    \|r_j\|_{L^2_\omega}^2+
  C_{r_0}\bigl(
    \|G_j\|_{L^2_\omega}^2
    +\|\nabla N_j\|_{L^2_\omega}^2
    +\|V_j\|_{H^1_\omega}^2
  \bigr).
  \label{fixed-u-weighted-energy}
\end{align}
Since $U_j(0)=0$ and
$\|\partial_t u\|_{L^2(0,T;H^1)}\leq C_{r_0}$
by \eqref{guodu1}, we apply Gronwall's inequality,
together with \eqref{fixed-density-stability}
and
\eqref{fixed-M-stability} to obtain
\begin{align}
  &\sup_{0\leq t\leq T}
    \|\sqrt{\rho_j(t)}\,U_j(t)\|_{L^2_\omega}^2
  +\int_0^T\|\nabla U_j\|_{L^2_\omega}^2\,dt
  \notag\\
  &\quad\leq
  C_{r_0}\Bigl(
    \|r_j\|_{L^\infty(0,T;L^2_\omega)}^2
    +\|G_j\|_{L^\infty(0,T;L^2_\omega)}^2
    +\int_0^T
      \bigl(
        \|\nabla N_j\|_{L^2_\omega}^2
        +\|V_j\|_{H^1_\omega}^2
      \bigr)\,dt
  \Bigr)
  \notag\\
  &\quad\leq
  C_{r_0}\int_0^T\|V_j\|_{H^1_\omega}^2\,dt
  \longrightarrow 0
  \label{fixed-u-stability}
\end{align}
as \(j \rightarrow \infty\). For every $R>0$, the uniform lower bound of
$\rho_j$ and $\inf_{B_R}\omega>0$ imply
\[
  \|u_j-u\|_{L^\infty(0,T;L^2(B_R))}^2
  \leq
  C_R\sup_{0\leq t\leq T}
    \|\sqrt{\rho_j(t)}\,U_j(t)\|_{L^2_\omega}^2
  \longrightarrow0.
\]
Hence $\mathcal H(v_j)\to\mathcal H(v)$ in
$L^2_{\rm loc}(Q_T)$, which completes the proof of the continuity of
$\mathcal H$ on $\mathcal W$ with respect to $L^2_{\rm loc}(Q_T)$ topology.

\subsection{Uniqueness}
In this subsection, we prove the uniqueness of the local strong solution to \eqref{eq1}. Let 
$(\rho_i,u_i,\mathbb F_i,M_i)$ $(i=1,2)$ be two strong
solutions on $[0,T]$. Set
\begin{align*}
  r=\rho_1-\rho_2,\qquad
  v=u_1-u_2,\qquad
  \mathbb{G}=\mathbb F_1-\mathbb F_2,\qquad
  R=M_1-M_2.
\end{align*}
Then one has $(r,v,\mathbb{G},R)|_{t=0}=(0,0,0,0).$
Arguing as in the derivation of \eqref{fixed-density-energy}, \eqref{fixed-M-L2-energy}, and \eqref{fixed-M-gradient-energy} with $\omega=1$ and applying Young's inequality with some small \(\varepsilon >0\), we obtain 
\begin{align}
&\frac{1}{2}\frac{d}{dt}(\|r\|_{L^2}^2+\|\mathbb{G}\|_{L^2}^2+\|R\|_{H^1}^2)
+A\lambda (\|\nabla R\|_{L^2}^2+\|\Delta R\|_{L^2}^2) \nonumber\\
& \quad \leq \varepsilon \|\nabla v\|_{L^2}^2 +C_{\varepsilon} \|v\|_{L^2}^2 + C_{\varepsilon}(1+\|\nabla u_1\|_{L^\infty})(\|r\|_{L^2}^2+\|\mathbb{G}\|_{L^2}^2+\|R\|_{H^1}^2).
\label{uniqueness-r-G-R}
\end{align}

It remains to estimate $\|v\|_{L^2}$.
Similar to \eqref{fixed-u-difference},
one can derive the equation for $v$ from
$\eqref{eq1}_2$:
\begin{align}
  &\rho_1(\partial_tv+u_1\cdot\nabla v)
    -\mu\Delta v-(\mu+\xi)\nabla\diver v
  \notag\\
  &\quad=
  -r\partial_tu_2-ru_2\cdot\nabla u_2
  -\rho_1(v\cdot\nabla u_2)
  -\nabla\bigl(P(\rho_1)-P(\rho_2)\bigr)
  \notag\\
  &\qquad+
  \diver\bigl(
    r\mathbb F_1\mathbb F_1^{\mathsf T}
    +\rho_2 \mathbb{G} \mathbb F_1^{\mathsf T}
    +\rho_2\mathbb F_2 \mathbb{G} ^{\mathsf T}
  \bigr)+
  A\nabla\bigl[
    (\nabla M_1+\nabla M_2):\nabla R
  \bigr]
  \notag\\
  &\qquad-
  2A\diver\bigl(
    \nabla R\odot\nabla M_1
    +\nabla M_2\odot\nabla R
  \bigr)
  -\mu_0(\nabla R)^{\mathsf T}H_{\rm ext}.
  \label{uniqueness-u-equation}
\end{align}
Testing \eqref{uniqueness-u-equation} with $v$,
using integration by parts and the continuity equation
$\partial_t\rho_1+\diver(\rho_1u_1)=0$, we obtain
\begin{align}
  &\frac12\frac{d}{dt}
    \|\sqrt{\rho_1}\,v\|_{L^2}^2
  +\mu\|\nabla v\|_{L^2}^2
  +(\mu+\xi)\|\diver v\|_{L^2}^2
  \notag\\
  &\quad=
  -\int_{\mathbb R^n}
    r\partial_tu_2\cdot v\,dx
  -\int_{\mathbb R^n}
    r(u_2\cdot\nabla u_2)\cdot v\,dx
  -\int_{\mathbb R^n}
    \rho_1(v\cdot\nabla u_2)\cdot v\,dx
  \notag\\
  &\qquad+
  \int_{\mathbb R^n}
    \bigl(P(\rho_1)-P(\rho_2)\bigr)\diver v\,dx-
  \int_{\mathbb R^n}
    \bigl(
      r\mathbb F_1\mathbb F_1^{\mathsf T}
      +\rho_2 \mathbb{G} \mathbb F_1^{\mathsf T}
      +\rho_2\mathbb F_2 \mathbb{G} ^{\mathsf T}
    \bigr):\nabla v\,dx
  \notag\\
  &\qquad-
  A\int_{\mathbb R^n}
    \bigl[(\nabla M_1+\nabla M_2):\nabla R\bigr]
    \diver v\,dx+
  2A\int_{\mathbb R^n}
    \bigl(
      \nabla R\odot\nabla M_1
      +\nabla M_2\odot\nabla R
    \bigr):\nabla v\,dx
  \notag\\
  &\qquad-
  \mu_0\int_{\mathbb R^n}
    \bigl((\nabla R)^{\mathsf T}H_{\rm ext}\bigr)
    \cdot v\,dx
  :=\sum_{i=1}^8\Pi_i.
  \label{uniqueness-u-identity}
\end{align}
Using  H\"older's and Young's inequalities, the Sobolev embeddings $H^1\hookrightarrow L^4$
and $H^2\hookrightarrow L^\infty$, and
the uniform bounds established in the preceding lemmas, for any $\varepsilon>0$, we derive
\begin{align*}
  \Pi_1
  &=
  \int_{\mathbb R^n}
    r\partial_tu_2\cdot v\,dx
  \leq
  \|r\|_{L^2}\|\partial_tu_2\|_{L^4}\|v\|_{L^4}\\
  &\leq
  C\|\partial_tu_2\|_{H^1}
    \|r\|_{L^2}\|v\|_{H^1}\leq
  \varepsilon\|\nabla v\|_{L^2}^2
  +C_\varepsilon\|\partial_tu_2\|_{H^1}^2
    \|r\|_{L^2}^2
  +C_\varepsilon\|v\|_{L^2}^2,
  \\
  \Pi_2+\Pi_3
  &=
  \int_{\mathbb R^n}
    r(u_2\cdot\nabla u_2)\cdot v\,dx
  +\int_{\mathbb R^n}
    \rho_1(v\cdot\nabla u_2)\cdot v\,dx\\
  &\leq
  \|u_2\|_{L^\infty}\|\nabla u_2\|_{L^4}
    \|r\|_{L^2}\|v\|_{L^4}
  +\|\rho_1\|_{L^\infty}
    \|\nabla u_2\|_{L^\infty}\|v\|_{L^2}^2\\
  &\leq
  C\|u_2\|_{H^2}^2\|r\|_{L^2}\|v\|_{H^1}
  +C\|\nabla u_2\|_{L^\infty}\|v\|_{L^2}^2\leq
  \varepsilon\|\nabla v\|_{L^2}^2
  +C_\varepsilon\|r\|_{L^2}^2
  +C_\varepsilon
    \big(1+\|\nabla u_2\|_{L^\infty}\big)
    \|v\|_{L^2}^2,
  \\
  \Pi_4
  &=
  \int_{\mathbb R^n}
    \bigl(P(\rho_1)-P(\rho_2)\bigr)\diver v\,dx
  \leq
  C\|r\|_{L^2}\|\nabla v\|_{L^2}\leq
  \varepsilon\|\nabla v\|_{L^2}^2
  +C_\varepsilon\|r\|_{L^2}^2,
  \\
  \Pi_5
  &=
  \int_{\mathbb R^n}
    \bigl(
      r\mathbb F_1\mathbb F_1^{\mathsf T}
      +\rho_2 \mathbb{G}  \mathbb F_1^{\mathsf T}
      +\rho_2\mathbb F_2 \mathbb{G} ^{\mathsf T}
    \bigr):\nabla v\,dx\\
  &\leq
  \Bigl[
    \|\mathbb F_1\|_{L^\infty}^2\|r\|_{L^2}
    +\|\rho_2\|_{L^\infty}
      \bigl(
        \|\mathbb F_1\|_{L^\infty}
        +\|\mathbb F_2\|_{L^\infty}
      \bigr)\|\mathbb{G}\|_{L^2}
  \Bigr]\|\nabla v\|_{L^2}\\
  &\leq
  \varepsilon\|\nabla v\|_{L^2}^2
  +C_\varepsilon
    \bigl(\|r\|_{L^2}^2+\|\mathbb{G}\|_{L^2}^2\bigr),
  \\
  \Pi_6+\Pi_7
  &=
  A\int_{\mathbb R^n}
    \bigl[(\nabla M_1+\nabla M_2):\nabla R\bigr]
    \diver v\,dx+
  2A\int_{\mathbb R^n}
    \bigl(
      \nabla R\odot\nabla M_1
      +\nabla M_2\odot\nabla R
    \bigr):\nabla v\,dx\\
  &\leq
  C\bigl(
    \|\nabla M_1\|_{L^\infty}
    +\|\nabla M_2\|_{L^\infty}
  \bigr)\|\nabla R\|_{L^2}\|\nabla v\|_{L^2}\leq
  \varepsilon\|\nabla v\|_{L^2}^2
  +C_\varepsilon\|\nabla R\|_{L^2}^2,
  \\
  \Pi_8
  &=
  \mu_0 \int_{\mathbb R^n}
    \bigl((\nabla R)^{\mathsf T}H_{\rm ext}\bigr)
    \cdot v\,dx
  \leq
  C\|H_{\rm ext}\|_{L^\infty}
    \|\nabla R\|_{L^2}\|v\|_{L^2}\leq
  C\bigl(\|\nabla R\|_{L^2}^2+\|v\|_{L^2}^2\bigr).
\end{align*}
Substituting the estimates of $\Pi_i~(1\leq i\leq8)$ 
into \eqref{uniqueness-u-identity}, choosing
$0<\varepsilon\leq\frac{\mu}{10}$, and using the positive
lower bound of $\rho_1$, we obtain
\begin{align}
  &\frac12\frac{d}{dt}
    \|\sqrt{\rho_1}\,v\|_{L^2}^2
  +\frac{\mu}{2}\|\nabla v\|_{L^2}^2
  +(\mu+\xi)\|\diver v\|_{L^2}^2
  \notag\\
  &\quad\leq
  C\bigl(1+\|\nabla u_2\|_{L^\infty}\bigr)
    \|\sqrt{\rho_1}\,v\|_{L^2}^2
  +C\bigl(1+\|\partial_tu_2\|_{H^1}^2\bigr)
    \|r\|_{L^2}^2+
  C\|\mathbb{G}\|_{L^2}^2
  +C\|\nabla R\|_{L^2}^2.
  \label{uniqueness-u}
\end{align}
Summing up \eqref{uniqueness-r-G-R} and
\eqref{uniqueness-u} with $0<\varepsilon\leq\frac{\mu}{10}$,
we arrive at
\begin{align}
  &\frac{d}{dt}
  \bigl(
    \|\sqrt{\rho_1}\,v\|_{L^2}^2
    +\|r\|_{L^2}^2
    +\|\mathbb{G}\|_{L^2}^2
    +\|R\|_{L^2}^2
    +\|\nabla R\|_{L^2}^2
  \bigr)+
  c\bigl(
    \|\nabla v\|_{L^2}^2
    +\|\nabla R\|_{L^2}^2
    +\|\Delta R\|_{L^2}^2
  \Bigr)
  \notag\\
  &\quad\leq
  Cj(t)
  \big(
    \|\sqrt{\rho_1}\,v\|_{L^2}^2
    +\|r\|_{L^2}^2
    +\|\mathbb{G}\|_{L^2}^2
    +\|R\|_{L^2}^2
    +\|\nabla R\|_{L^2}^2
  \big),
  \label{uniqueness-total}
\end{align}
where \(j(t)=
    1+\|\nabla u_1\|_{L^\infty}
    +\|\nabla u_2\|_{L^\infty}
    +\|\partial_tu_2\|_{H^1}^2\).
Since $q>n$, it follows from the Sobolev embedding
$W^{2,q}\hookrightarrow W^{1,\infty}$, H\"older's inequality and the regularities of $u_1, u_2$ obtained in Section 2.4 that \(j(t) \in L^1(0,T)\).
Therefore, with the help of Gronwall's inequality, one deduces that
\begin{align*}
  \|\sqrt{\rho_1}\,v(t)\|_{L^2}^2
  +\|r(t)\|_{L^2}^2
  +\|\mathbb{G}(t)\|_{L^2}^2
  +\|R(t)\|_{L^2}^2
  +\|\nabla R(t)\|_{L^2}^2
  =0
\end{align*}
for all $t\in[0,T]$, which implies $r=v=\mathbb{G}=R=0$.
This establishes uniqueness and completes the proof of Theorem \ref{th11}.

\section{Blow-up Criterion}
In this section, we will prove Theorem \ref{Blowup} by using a contradiction argument.
We assume that \((\rho,u,\mathbb{F},M)\) is the strong solution to \eqref{eq1}--\eqref{2} with \eqref{det_init} on \([0, T^*)\), where $T^*<\infty$ is the maximum existence time. Suppose that the opposite of \eqref{blowup_cond} holds, i.e.,
\begin{equation}\label{K_def}
\mathcal{K} :=
\begin{cases}
\displaystyle\lim_{T\to T^*} \Big(\|(\rho-1, \mathbb{H})\|_{L^\infty(0,T; L^\infty(\mathbb{R}^2))} + \|\nabla M\|_{L^{s_1}(0,T; L^{r_1}(\mathbb{R}^2))}\Big) < \infty, & n=2,\\[8pt]
\displaystyle\lim_{T\to T^*} \Big(\|(\rho-1, \mathbb{H})\|_{L^\infty(0,T; L^\infty(\mathbb{R}^3))} + \|u\|_{L^{s_2}(0,T; L^{r_2}(\mathbb{R}^3))} + \|\nabla M\|_{L^{s_3}(0,T; L^{r_3}(\mathbb{R}^3))}\Big) < \infty, & n=3.
\end{cases}
\end{equation}
Our goal is to prove that under \eqref{K_def}, there exists a constant $C_1 < \infty$ depending only on $n$, $q$, $T^*$, $\mathcal{K}$, $H_{\mathrm{ext}}$, and the initial data such that
\begin{equation}\label{goal_bound}
\sup_{0\le t < T^*} \Big(\|\rho-1\|_{W^{1,q}\cap H^1}^2 + \|\mathbb{H}\|_{W^{1,q}\cap H^1}^2 + \|u\|_{H^2}^2 + \|\nabla M\|_{H^2}^2\Big) \le C_1.
\end{equation}
Once \eqref{goal_bound} is established, it follows from Theorem~\ref{th11} that one can extend the strong solution beyond $T^*$, which contradicts the maximality of $T^*$. 
Throughout this section, $C_1$ denotes a generic constant depending only on $n$, $q$, $T^*$, $\mathcal{K}$, $\|H_{\mathrm{ext}}\|_{L^\infty(0,T^*;H^2)}$, $\|\partial_t H_{\mathrm{ext}}\|_{L^2(0,T^*;L^2)}$, and the initial data.

\begin{Lemma}[Basic energy estimates]\label{lem_41}
Under the assumption \eqref{K_def}, for any $T \in [0,T^*)$, it holds that
\begin{align}\label{est_41}
&\sup_{0\le t\le T}\int_{\mathbb{R}^n}\big(|\rho-1|^2 + \rho|u|^2 + \rho|\mathbb{H}|^2 + |\nabla M|^2\big)\,dx \notag
\\
& \qquad + \int_0^T\int_{\mathbb{R}^n}\Big(|\nabla u|^2 + (\diver u)^2 + \big|\Delta M + |\nabla M|^2 M\big|^2\Big)\,dxdt \le C_1.
\end{align}
\end{Lemma}

\begin{proof}
  Define the potential energy function
  \[G(\rho) := \rho \int_1^\rho \frac{P(s)-P(1)}{s^2}\,ds.\]
  Since $P$ is strictly increasing and convex, and $0 < c_0 \le \rho \le C_0 < \infty$ by \eqref{K_def} and Lemma~\ref{le2.1}, we have \(G(\rho) \sim |\rho-1|^2\) (which means \(c_1|\rho-1|^2  \leq G(\rho) \leq c_2|\rho-1|^2\) for some positive constants \( c_1\) and \(c_2 \)) and \begin{equation*}
    \partial_t G(\rho) + \diver(G(\rho)u) + (P(\rho)-P(1))\diver u = 0.
  \end{equation*}

  Now, taking the $L^2$ inner product of $\eqref{eq1}_2$ with $u$, using 
  \(\nabla(M\cdot H_{\mathrm{ext}}) - (\nabla H_{\mathrm{ext}})^\top M = (\nabla M)^\top H_{\mathrm{ext}}\) and  \(\nabla(A|\nabla M|^2) - 2A\diver(\nabla M\odot\nabla M) = -2A(\nabla M)^\top\Delta M\), we obtain
\begin{align}\label{energy_u}
&\frac{d}{dt}\int_{\mathbb{R}^n}\Big(\frac{1}{2}\rho|u|^2 + G(\rho)\Big)\,dx + \mu\|\nabla u\|_{L^2}^2 + (\mu+\xi)\|\diver u\|_{L^2}^2 \nonumber\\
&\quad = -\int_{\mathbb{R}^n} (\rho\mathbb{F}\mathbb{F}^\top - \mathbb{I}) : \nabla u\,dx - 2A\int_{\mathbb{R}^n}(u\cdot\nabla M)\cdot\Delta M\,dx - \mu_0\int_{\mathbb{R}^n}(u\cdot\nabla M)\cdot H_{\mathrm{ext}}\,dx.
\end{align}
Next, rewriting $\eqref{eq1}_3$ for $\mathbb{H} = \mathbb{F}-\mathbb{I}$ as $\partial_t\mathbb{H} + u\cdot\nabla\mathbb{H} = \nabla u\,\mathbb{H} + \nabla u$ and testing with $\rho\mathbb{H}$ gives
\begin{equation}\label{energy_H}
\frac{1}{2}\frac{d}{dt}\int_{\mathbb{R}^n}\rho|\mathbb{H}|^2\,dx = \int_{\mathbb{R}^n}\rho(\nabla u\,\mathbb{H}):\mathbb{H}\,dx + \int_{\mathbb{R}^n}\rho\nabla u:\mathbb{H}\,dx.
\end{equation}
We focus on the first term on the right-hand side of \eqref{energy_u}. Since 
\begin{align*}
  \rho\mathbb{F}\mathbb{F}^\top - \mathbb{I} = \rho\mathbb{H}\mathbb{H}^\top + \rho\mathbb{H} + \rho\mathbb{H}^\top + (\rho-1)\mathbb{I},
\end{align*}
after adding \eqref{energy_u} and \eqref{energy_H}, the terms containing $\mathbb{H}\mathbb{H}^\top$ and $\mathbb{H}$ are canceled, and with the help of Young's inequality and the fact \(G(\rho) \sim |\rho-1|^2\),  the remaining terms can be bounded as follows:
\begin{align}\label{eq:guodu3}
  -\int_{\mathbb{R}^n}\rho\mathbb{H}^\top:\nabla u\,dx - \int_{\mathbb{R}^n}(\rho-1)\diver u\,dx \leq
  \frac{\mu}{4}\|\nabla u\|_{L^2}^2 + C_1\int_{\mathbb{R}^n}\big(\rho|\mathbb{H}|^2 + G(\rho)\big)\,dx.
\end{align}

For $\eqref{eq1}_4$, taking the $L^2$ inner product of $\eqref{eq1}_4$ with $-2A(\Delta M + |\nabla M|^2 M)$ 
and using Lemma \ref{Mmochang}, we deduce that
\begin{align}\label{energy_M}
&\frac{d}{dt}\int_{\mathbb{R}^n} A|\nabla M|^2\,dx + 4A^2\lambda\int_{\mathbb{R}^n}\big|\Delta M + |\nabla M|^2 M\big|^2\,dx \nonumber\\
&\quad = 2A\int_{\mathbb{R}^n}(u\cdot\nabla M)\cdot\Delta M\,dx - 2A\int_{\mathbb{R}^n}\big(\lambda\mu_0 H_{\mathrm{ext}} - \gamma\mu_0 M\times H_{\mathrm{ext}}\big)\cdot(\Delta M + |\nabla M|^2 M)\,dx.
\end{align}
Summing up \eqref{energy_u}--\eqref{energy_M} 
and using Young's and Gronwall's inequalities yields \eqref{est_41}.
\end{proof}

\begin{Lemma}\label{lem_42}
Under the condition \eqref{K_def}, for any $T\in[0,T^*)$, it holds that
\begin{equation}\label{est_42}
\sup_{0\le t\le T}\big(\|\rho^{-1}\|_{L^\infty} + \|u\|_{L^2} + \|\mathbb{H}\|_{L^2}\big) + \int_0^T\|\Delta M\|_{L^2}^2\,dt \le C_1.
\end{equation}
\end{Lemma}
\begin{proof}
  The bound on $\|\rho^{-1}\|_{L^\infty}$ follows directly from \eqref{rho_inv_bound} and \eqref{K_def}, which together with \eqref{est_41} bounds $\|u\|_{L^2}$ and $\|\mathbb{H}\|_{L^2}$. Moreover, using \eqref{K_def}, \eqref{est_41}, and Young's and Gagliardo-Nirenberg inequalities, we obtain
    \begin{align*}
        \int_0^T\|\De M\|_{L^2}^2\,dt
        \leq&\ \int_0^T\|\na M\|_{L^4}^4\,dt+\int_0^T\|\De M+|\na M|^2{M}\|_{L^2}^2\,dt\\
        \leq&\ C\int_0^T\|\na M\|_{L^r}^2\|\na M\|_{L^{\frac{2r}{r-2}}}^2\,dt+C_1\\
        \leq&\ C\int_0^T\|\na M\|_{L^r}^2\|\na M\|_{L^2}^{\frac{2(r-n)}{r}}\|\De M\|_{L^2}^{\frac{2n}{r}}\,dt+C_1\\
        \leq&\ \frac{1}{2}\int_0^T\|\De M\|_{L^2}^{2}\,dt+C_1
        \int_0^T\|\na M\|_{L^r}^{\frac{2r}{r-n}}\|\na M\|_{L^2}^{2}\,dt+C_1\\
        \leq&\ \frac{1}{2}\int_0^T\|\De M\|_{L^2}^{2}\,dt+C_1,
	\end{align*}
with \(r=r_1\) for \(n=2\) and \(r=r_3\) for \(n=3\). This completes the proof of Lemma~\ref{lem_42}.
\end{proof}

Define
\begin{equation}\label{Theta_def}
\Theta := \big(P(\rho) - P(1)\big)\mathbb{I} - \big(\rho\mathbb{F}\mathbb{F}^\top - \mathbb{I}\big)
= \big(P(\rho) - P(1)\big)\mathbb{I} - (\rho-1)\mathbb{F}\mathbb{F}^\top - \mathbb{H}\mathbb{F}^\top - \mathbb{H}^\top.
\end{equation}
By \eqref{K_def}, \eqref{est_41}, \eqref{est_42}, we have
\begin{equation}\label{Theta_bound}
\sup_{0\le t\le T} \|\Theta\|_{L^2 \cap L^\infty} \le C_1.
\end{equation}
Now we decompose the velocity field into two parts, i.e., $u = v + w$, where $v$ and $w$ solve the following Lam\'e systems, respectively,
\begin{equation}\label{v_def}
\begin{cases}
-\mu\Delta v - (\mu+\xi)\nabla\diver v = -\diver\Theta, & x\in\mathbb{R}^n,\ t>0,\\
v \to 0, \quad |x|\to\infty,
\end{cases}
\end{equation}
and
\begin{equation}\label{w_def}
\begin{cases}
-\mu\Delta w - (\mu+\xi)\nabla\diver w \\
\quad = -\rho\dot{u} + A\nabla|\nabla M|^2 - 2A\diver(\nabla M\odot\nabla M) - \mu_0(\nabla M)^\top H_{\mathrm{ext}}, & x\in\mathbb{R}^n,\ t>0,\\
w \to 0, \quad |x|\to\infty.
\end{cases}
\end{equation}
By Lemma~\ref{lem_lame} and \eqref{Theta_bound}, for any $p \in [2,\infty)$,
\begin{equation}\label{v_est}
\|\nabla v\|_{L^p} \le C_1\|\Theta\|_{L^p} \le C_1, \quad \|\nabla v\|_{BMO} \le C_1\|\Theta\|_{L^2\cap L^\infty} \le C_1, \quad \|\nabla^2 v\|_{L^p} \le C_1\big(\|\nabla\rho\|_{L^p} + \|\nabla\mathbb{H}\|_{L^p}\big),
\end{equation}
and
\begin{equation}\label{w_est}
\|\nabla^2 w\|_{L^p} \le C_1\Big(\|\sqrt{\rho}\dot{u}\|_{L^p} + \big{\|}|\nabla M||\nabla^2 M| \big{\|}_{L^p} + \|(\nabla M)^\top H_{\mathrm{ext}}\|_{L^p}\Big).
\end{equation}

\begin{Lemma}\label{lem_43}
Under the condition \eqref{K_def}, for any $T \in [0,T^*)$, it holds that
\begin{equation}\label{est_43}
\sup_{0\le t\le T}\big(\|\nabla u\|_{L^2} + \|\Delta M\|_{L^2} + \|\nabla M\|_{L^4}\big)
+ \int_0^T\int_{\mathbb{R}^n}\big(\rho|\dot{u}|^2 + |\nabla M|^2|\nabla^2 M|^2 + |\Delta\nabla M|^2\big)\,dxdt \le C_1.
\end{equation}
\end{Lemma}

\begin{proof}
  Taking the $L^2$ inner product of $\eqref{eq1}_2$ with $u_t$, and using integration by parts, we have
\begin{align}\label{lem43_id}
&\frac{1}{2}\frac{d}{dt}\big(\mu\|\nabla u\|_{L^2}^2 + (\mu+\xi)\|\diver u\|_{L^2}^2\big) + \int_{\mathbb{R}^n}\rho|\dot{u}|^2\,dx \nonumber\\
&\quad = \int_{\mathbb{R}^n}\rho\dot{u}\cdot(u\cdot\nabla u)\,dx - \int_{\mathbb{R}^n}\diver\Theta\cdot u_t\,dx + \int_{\mathbb{R}^n}\big(2A\nabla M\odot\nabla M - A|\nabla M|^2\mathbb{I}\big):\nabla u_t\,dx \nonumber\\
&\qquad - \mu_0\int_{\mathbb{R}^n}(\nabla M)^\top H_{\mathrm{ext}}\cdot u_t\,dx := \sum_{i=1}^4 \La_i.
\end{align}
For \(\La_1\), it follows from Cauchy's inequality that
\begin{equation}\label{lem43_R1}
\La_1 \leq \va\int_{\mathbb{R}^n}{\rho}|\dot{u}|^2\,dx +C_1(\va)\int_{\mathbb{R}^n}|u|^2|\na u|^2\,dx.
\end{equation}
For \(\La_2\), by the decomposition \(u = v + w\), we have
\begin{align}\label{lem43_R2_split}
 \La_2 = \frac{d}{dt}\int_{\mathbb{R}^n}\Theta:\nabla u\,dx - \int_{\mathbb{R}^n}\Theta_t:\nabla v\,dx - \int_{\mathbb{R}^n}\Theta_t:\nabla w\,dx. 
\end{align}
By \eqref{v_def} and integration by parts, one obtains
\begin{equation}\label{lem43_R2_2}
-\int_{\mathbb{R}^n}\Theta_t:\nabla v\,dx = \int_{\mathbb{R}^n}\diver\Theta_t\cdot v\,dx = -\frac{1}{2}\frac{d}{dt}\int_{\mathbb{R}^n}\big(\mu|\nabla v|^2 + (\mu+\xi)(\diver v)^2\big)\,dx.
\end{equation}
Moreover, differentiating $\Theta$ with respect to $t$ and using $\eqref{eq1}_1$ and $\eqref{eq1}_3$, we have
\begin{align}\label{Theta_t_id}
\Theta_t &= -\big(u\cdot\nabla\Theta + (\diver u)\Theta\big) + \big(P(\rho)-P(1)-\rho P'(\rho)+1\big)(\diver u)\mathbb{I} - \nabla u(\rho\mathbb{F}\mathbb{F}^\top) - (\rho\mathbb{F}\mathbb{F}^\top)(\nabla u)^\top \nonumber\\
&= -\diver(\Theta\otimes u) + \big(P(\rho)-P(1)-\rho P'(\rho)+1\big)(\diver u)\mathbb{I} - \nabla u(\rho\mathbb{F}\mathbb{F}^\top) - (\rho\mathbb{F}\mathbb{F}^\top)(\nabla u)^\top.
\end{align}
From the above inequality, by integration by parts, H\"older's and Cauchy's inequalities, and \eqref{v_est}--\eqref{w_est} (with $p=2$) together with $\|(\nabla M)^\top H_{\mathrm{ext}}\|_{L^2}\le \|\nabla M\|_{L^2}\|H_{\mathrm{ext}}\|_{L^\infty}\le C_1$, we derive
\begin{align}\label{lem43_R2_w}
-\int_{\mathbb{R}^n}\Theta_t:\nabla w\,dx
&\le C_1\big(\|u\|_{L^2}\|\nabla^2 w\|_{L^2} + \|\nabla u\|_{L^2}\|\nabla w\|_{L^2}\big) \nonumber\\
&\le \varepsilon\|\nabla^2 w\|_{L^2}^2 + C_1(\varepsilon)\big(1 + \|\nabla u\|_{L^2}^2 + \|\nabla v\|_{L^2}^2\big) \nonumber\\
&\le \varepsilon\Big(\|\sqrt{\rho}\dot{u}\|_{L^2}^2 + \||\nabla M||\nabla^2 M|\|_{L^2}^2\Big) + C_1(\varepsilon)\big(1 + \|\nabla u\|_{L^2}^2\big).
\end{align}
Substituting \eqref{lem43_R2_2} and \eqref{lem43_R2_w} into \eqref{lem43_R2_split}, we derive
\begin{align}\label{lem43_R2}
\La_2 &\le \frac{d}{dt}\int_{\mathbb{R}^n}\Big[\Theta:\nabla u - \frac{\mu}{2}|\nabla v|^2 - \frac{\mu+\xi}{2}(\diver v)^2\Big]\,dx \nonumber\\
&\quad + \varepsilon\Big(\|\sqrt{\rho}\dot{u}\|_{L^2}^2 + \||\nabla M||\nabla^2 M|\|_{L^2}^2\Big) + C_1(\varepsilon)\big(1 + \|\nabla u\|_{L^2}^2\big).
\end{align}
For $\La_3$, taking the gradient of $\eqref{eq1}_4$ gives
\begin{align}\label{grad_M_eq}
\nabla M_t - 2A\lambda\nabla\Delta M &= -\nabla(u\cdot\nabla M) + \nabla\big(2A\lambda|\nabla M|^2 M\big) + \nabla\big(\lambda\mu_0 H_{\mathrm{ext}} - \lambda\mu_0(M\cdot H_{\mathrm{ext}})M\big) \nonumber\\
&\quad - \nabla\big(2A\gamma M\times\Delta M + \gamma\mu_0 M\times H_{\mathrm{ext}}\big).
\end{align}
It follows from integration by parts, H\"older's and Cauchy's inequalities, and the Sobolev embeddings $H^2(\mathbb{R}^n)\hookrightarrow L^\infty(\mathbb{R}^n) \cap W^{1,4}(\mathbb{R}^n)$ for $H_{\mathrm{ext}}$ that
\begin{align}\label{lem43_R3}
\La_3 &= \frac{d}{dt}\int_{\mathbb{R}^n}\big(2A\nabla M\odot\nabla M - A|\nabla M|^2\mathbb{I}\big):\nabla u\,dx - \int_{\mathbb{R}^n}\big(2A\nabla M\odot\nabla M - A|\nabla M|^2\mathbb{I}\big)_t:\nabla u\,dx \nonumber\\
&\le \frac{d}{dt}\int_{\mathbb{R}^n}\big(2A\nabla M\odot\nabla M - A|\nabla M|^2\mathbb{I}\big):\nabla u\,dx + C_1\int_{\mathbb{R}^n}|\nabla M_t||\nabla M||\nabla u|\,dx \nonumber\\
&\le \frac{d}{dt}\int_{\mathbb{R}^n}\big(2A\nabla M\odot\nabla M - A|\nabla M|^2\mathbb{I}\big):\nabla u\,dx + C_1\int_{\mathbb{R}^n}\Big(|\nabla\Delta M| + |\nabla u||\nabla M| + |u||\nabla^2 M| \nonumber\\
&\quad  + |\nabla M|^3 + |\nabla M||\nabla^2 M| + |\nabla H_{\mathrm{ext}}| + |\nabla M||H_{\mathrm{ext}}|\Big)|\nabla M||\nabla u|\,dx \nonumber\\
&\le \frac{d}{dt}\int_{\mathbb{R}^n}\big(2A\nabla M\odot\nabla M - A|\nabla M|^2\mathbb{I}\big):\nabla u\,dx + \varepsilon\int_{\mathbb{R}^n}\Big(|\nabla\Delta M|^2 + |\nabla M|^2|\nabla^2 M|^2\Big)\,dx \nonumber\\
&\quad + C_1(\varepsilon)\int_{\mathbb{R}^n}\Big(|\nabla u|^2 + |\nabla u|^2|\nabla M|^2 + |u|^2|\nabla^2 M|^2 + |\nabla M|^6 + |\nabla M|^4\Big)\,dx + C_1(\varepsilon).
\end{align}
For $\La_4$, using $u_t = \dot{u} - u\cdot\nabla u$, \eqref{est_41} and \eqref{est_42}, we have
\begin{align}\label{lem43_R4}
|\La_4| &\le \mu_0\int_{\mathbb{R}^n}|\nabla M||H_{\mathrm{ext}}|\big(|\dot{u}| + |u||\nabla u|\big)\,dx \nonumber\\
&\le \varepsilon\int_{\mathbb{R}^n}\rho|\dot{u}|^2\,dx + C_1(\varepsilon)\Big(1 + \int_{\mathbb{R}^n}|u|^2|\nabla u|^2\,dx\Big).
\end{align}
Plugging \eqref{lem43_R1}, \eqref{lem43_R2}, \eqref{lem43_R3}, and \eqref{lem43_R4} into \eqref{lem43_id} yields
\begin{align}\label{lem43_u_est}
&\frac{1}{2}\frac{d}{dt}\int_{\mathbb{R}^n}\Big[\mu|\nabla u|^2 + (\mu+\xi)(\diver u)^2 - 2\Theta:\nabla u + \mu|\nabla v|^2 + (\mu+\xi)(\diver v)^2 \nonumber\\
&\qquad\qquad - 2\big(2A\nabla M\odot\nabla M - A|\nabla M|^2\mathbb{I}\big):\nabla u\Big]\,dx + \int_{\mathbb{R}^n}\rho|\dot{u}|^2\,dx \nonumber\\
&\quad \le C_1(\varepsilon) + C_1(\varepsilon)\int_{\mathbb{R}^n}\Big(|\nabla u|^2 + |u|^2|\nabla u|^2 + |\nabla u|^2|\nabla M|^2 + |u|^2|\nabla^2 M|^2 + |\nabla M|^6 + |\nabla M|^4\Big)\,dx \nonumber\\
&\qquad + 3\varepsilon\int_{\mathbb{R}^n}\Big(\rho|\dot{u}|^2 + |\nabla\Delta M|^2 + |\nabla M|^2|\nabla^2 M|^2\Big)\,dx.
\end{align}

Next, multiplying \eqref{grad_M_eq} by $4|\nabla M|^2\nabla M$, integrating it over $\mathbb{R}^n$ by parts, and repeating the argument in \eqref{lem43_R3} leads to
\begin{align}\label{lem43_M4}
&\frac{d}{dt}\int_{\mathbb{R}^n}|\nabla M|^4\,dx + 2A\lambda\int_{\mathbb{R}^n}\Big(4|\nabla M|^2|\nabla^2 M|^2 + 2\big|\nabla|\nabla M|^2\big|^2\Big)\,dx \nonumber\\
&\quad \le C_1\int_{\mathbb{R}^n}|\nabla M|^3\Big(|\nabla u||\nabla M| + |u||\nabla^2 M| + |\nabla M|^3 + |\nabla M||\nabla^2 M| + |\nabla\Delta M| \nonumber\\
& \quad \quad +|\nabla H_{\mathrm{ext}}| + |\nabla M||H_{\mathrm{ext}}|\Big)\,dx \nonumber\\
&\quad \le \eta\int_{\mathbb{R}^n}|\nabla\Delta M|^2\,dx + C_1(\eta)\int_{\mathbb{R}^n}\Big(|\nabla u|^2|\nabla M|^2 + |u|^2|\nabla^2 M|^2 + |\nabla M|^6 + |\nabla M|^2|\nabla^2 M|^2\nonumber\\
&\quad \quad \quad\quad\quad\quad\quad\quad\quad\quad\quad\quad\quad\quad+|\nabla M|^4\Big)\,dx + C_1(\eta),
\end{align}
where we used $\int |\nabla H_{\mathrm{ext}}||\nabla M|^3\,dx \le \|\nabla H_{\mathrm{ext}}\|_{L^4}\|\nabla M\|_{L^4}^3 \le C_1(1 + \|\nabla M\|_{L^4}^4)$.
Similarly, taking the $L^2$ inner product of $\eqref{grad_M_eq}$ with $-\nabla\Delta M$  gives
\begin{align}\label{lem43_DeltaM}
&\frac{1}{2}\frac{d}{dt}\int_{\mathbb{R}^n}|\Delta M|^2\,dx + 2A\lambda\int_{\mathbb{R}^n}|\nabla\Delta M|^2\,dx \nonumber\\
&\quad = -\int_{\mathbb{R}^n}\Big(-\nabla(u\cdot\nabla M) + \nabla\big(2A\lambda|\nabla M|^2 M\big) + \nabla\big(\lambda\mu_0 H_{\mathrm{ext}} - \lambda\mu_0(M\cdot H_{\mathrm{ext}})M\big) \nonumber\\
&\qquad\qquad\quad - 2A\gamma\nabla M\times\Delta M - \gamma\mu_0\nabla(M\times H_{\mathrm{ext}})\Big):\nabla\Delta M\,dx \nonumber\\
&\quad \le \varepsilon\int_{\mathbb{R}^n}|\nabla\Delta M|^2\,dx + C_1(\varepsilon)\int_{\mathbb{R}^n}\Big(|\nabla u|^2|\nabla M|^2 + |u|^2|\nabla^2 M|^2 + |\nabla M|^6 + |\nabla M|^2|\nabla^2 M|^2\Big)\,dx\notag\\
&\quad\quad + C_1(\varepsilon),
\end{align}
where we have used the simple fact $(M\times\nabla\Delta M):\nabla\Delta M=0$. Adding \eqref{lem43_u_est}, \eqref{lem43_DeltaM}, and \eqref{lem43_M4} multiplied by a suitably large constant $K>0$, then choosing $\varepsilon$ and $\eta$ sufficiently small, we arrive at
\begin{align}\label{lem43_combined}
&\frac{d}{dt}\int_{\mathbb{R}^n}\Big(\frac{\mu}{2}|\nabla u|^2 + \frac{\mu+\xi}{2}(\diver u)^2 - \Theta:\nabla u + \frac{\mu}{2}|\nabla v|^2 + \frac{\mu+\xi}{2}(\diver v)^2 \nonumber\\
&\qquad\qquad - \big(2A\nabla M\odot\nabla M - A|\nabla M|^2\mathbb{I}\big):\nabla u + K|\nabla M|^4 + \frac{1}{2}|\Delta M|^2\Big)\,dx \nonumber\\
&\quad + c_0\int_{\mathbb{R}^n}\Big(\rho|\dot{u}|^2 + |\nabla M|^2|\nabla^2 M|^2 + \big|\nabla|\nabla M|^2\big|^2 + |\nabla\Delta M|^2\Big)\,dx \nonumber\\
&\le C_1 + C_1\int_{\mathbb{R}^n}\Big(|\nabla u|^2 + |u|^2|\nabla u|^2 + |\nabla u|^2|\nabla M|^2 + |u|^2|\nabla^2 M|^2 + |\nabla M|^6 \nonumber\\
& \quad \quad\quad\quad\quad\quad+ |\nabla M|^2|\nabla^2 M|^2 + |\nabla M|^4\Big)\,dx,
\end{align}
where $c_0 > 0$ depends only on $A,\lambda,\mu,\xi$. We notice that for $K>0$ sufficiently large, it follows from Young's inequality that
\begin{align}\label{lem43_coercive}
&\int_{\mathbb{R}^n}\Big(\frac{\mu}{2}|\nabla u|^2 + \frac{\mu+\xi}{2}(\diver u)^2 - \Theta:\nabla u + \frac{\mu}{2}|\nabla v|^2 + \frac{\mu+\xi}{2}(\diver v)^2 \nonumber\\
&\qquad\quad - \big(2A\nabla M\odot\nabla M - A|\nabla M|^2\mathbb{I}\big):\nabla u + K|\nabla M|^4 + \frac{1}{2}|\Delta M|^2\Big)\,dx \nonumber\\
&\quad \ge c_1\Big(\|\nabla u\|_{L^2}^2 + \|\nabla M\|_{L^4}^4 + \|\Delta M\|_{L^2}^2\Big) - C_1\|\Theta\|_{L^2}^2,
\end{align}
for some $c_1 > 0$.

\medskip
\noindent\textbf{Case 1: $n=3$.} Integrating \eqref{lem43_combined} over $[0,t]$ and applying \eqref{est_41}, \eqref{est_42}, \eqref{Theta_bound}, \eqref{v_est}--\eqref{w_est}, the Sobolev embedding $H^1(\mathbb{R}^3)\hookrightarrow L^6(\mathbb{R}^3)$, and H\"{o}lder's, Young's, and the Gagliardo-Nirenberg inequalities, we deduce
\begin{align}\label{lem43_3D}
&c_1\Big(\|\nabla u\|_{L^2}^2 + \|\nabla M\|_{L^4}^4 + \|\Delta M\|_{L^2}^2\Big)
+ c_0\int_0^t\int_{\mathbb{R}^3}\Big(\rho|\dot{u}|^2 + |\nabla M|^2|\nabla^2 M|^2 + \big|\nabla|\nabla M|^2\big|^2 + |\nabla\Delta M|^2\Big)\,dxd\tau \nonumber\\
& \le C_1 + C_1\int_0^t\int_{\mathbb{R}^3}\Big(|u|^2|\nabla u|^2 + |\nabla u|^2|\nabla M|^2 + |u|^2|\nabla^2 M|^2 + |\nabla M|^6 + |\nabla M|^2|\nabla^2 M|^2 + |\nabla M|^4\Big)\,dxd\tau \nonumber\\
&\le C_1 + C_1\int_0^t\|u\|_{L^{r_2}}^2\Big(\|\nabla u\|_{L^2}^{\frac{2(r_2-3)}{r_2}}\|\nabla u\|_{L^6}^{\frac{6}{r_2}} + \|\nabla^2 M\|_{L^2}^{\frac{2(r_2-3)}{r_2}}\|\nabla^2 M\|_{L^6}^{\frac{6}{r_2}}\Big)\,d\tau \nonumber\\
&\quad + C_1\int_0^t\|\nabla M\|_{L^{r_3}}^2\Big(\|\nabla u\|_{L^2}^{\frac{2(r_3-3)}{r_3}}\|\nabla u\|_{L^6}^{\frac{6}{r_3}} + \|\nabla^2 M\|_{L^2}^{\frac{2(r_3-3)}{r_3}}\|\nabla^2 M\|_{L^6}^{\frac{6}{r_3}} + \big\||\nabla M|^2\big\|_{L^2}^{\frac{2(r_3-3)}{r_3}}\big\||\nabla M|^2\big\|_{L^6}^{\frac{6}{r_3}}\Big)\,d\tau \nonumber\\
& \le C_1 + \frac{c_0}{2C_1^2}\int_0^t\Big(\|\nabla v\|_{L^6}^2 + \|\nabla^2 w\|_{L^2}^2 + \|\nabla\Delta M\|_{L^2}^2 + \big\|\nabla|\nabla M|^2\big\|_{L^2}^2\Big)\,d\tau \nonumber\\
&\quad + C_1\int_0^t\Big(1 + \|u\|_{L^{r_2}}^{\frac{2r_2}{r_2-3}} + \|\nabla M\|_{L^{r_3}}^{\frac{2r_3}{r_3-3}}\Big)\Big(\|\nabla u\|_{L^2}^2 + \|\nabla M\|_{L^4}^4 + \|\Delta M\|_{L^2}^2\Big)\,d\tau \nonumber\\
& \le C_1 + \frac{c_0}{2}\int_0^t\Big(\|\sqrt{\rho}\dot{u}\|_{L^2}^2 + \||\nabla M||\nabla^2 M|\|_{L^2}^2 + \|\nabla\Delta M\|_{L^2}^2 + \big\|\nabla|\nabla M|^2\big\|_{L^2}^2\Big)\,d\tau \nonumber\\
&\quad + C_1\int_0^t\Big(1 + \|u\|_{L^{r_2}}^{\frac{2r_2}{r_2-3}} + \|\nabla M\|_{L^{r_3}}^{\frac{2r_3}{r_3-3}}\Big)\Big(\|\nabla u\|_{L^2}^2 + \|\nabla M\|_{L^4}^4 + \|\Delta M\|_{L^2}^2\Big)\,d\tau,
\end{align}
which, together with \eqref{K_def}, \eqref{serrin}, and Gronwall's inequality, implies \eqref{est_43} for $n=3$.

\medskip
\noindent\textbf{Case 2: $n=2$.} Here we will repeatedly employ the 2D Ladyzhenskaya inequality 
\[\|f\|_{L^4(\mathbb{R}^2)}^2 \le C\|f\|_{L^2(\mathbb{R}^2)}\|\nabla f\|_{L^2(\mathbb{R}^2)}.
\] 
By \eqref{est_41} and \eqref{est_42}, we already have
\begin{align}\label{lem43_2D_L4}
\int_0^T\|u\|_{L^4}^4\,dt &\le C\sup_{0\le t\le T}\|u\|_{L^2}^2\int_0^T\|\nabla u\|_{L^2}^2\,dt \le C_1,\notag \\
\int_0^T\|\nabla M\|_{L^4}^4\,dt &\le C\sup_{0\le t\le T}\|\nabla M\|_{L^2}^2\int_0^T\|\Delta M\|_{L^2}^2\,dt \le C_1.
\end{align}
For the nonlinear terms on the right-hand side of \eqref{lem43_combined}, we first use $\nabla u = \nabla v + \nabla w$ together with \eqref{v_est} (with $p=2,4$) and \eqref{w_est} (with $p=2$) to estimate, for any $\varepsilon>0$,
\begin{align}\label{lem43_2D_u}
&\int_{\mathbb{R}^2}\big(|u|^2 + |\nabla M|^2\big)|\nabla u|^2\,dx \nonumber\\
&\quad \le 2\int_{\mathbb{R}^2}\big(|u|^2 + |\nabla M|^2\big)|\nabla v|^2\,dx + 2\int_{\mathbb{R}^2}\big(|u|^2 + |\nabla M|^2\big)|\nabla w|^2\,dx \nonumber\\
&\quad \le C\|\nabla v\|_{L^4}^2\big(\|u\|_{L^4}^2 + \|\nabla M\|_{L^4}^2\big) + C\big(\|u\|_{L^4}^2 + \|\nabla M\|_{L^4}^2\big)\|\nabla w\|_{L^2}\|\nabla^2 w\|_{L^2} \nonumber\\
&\quad \le \delta\|\nabla^2 w\|_{L^2}^2 + C_1(\delta)\big(1 + \|u\|_{L^4}^4 + \|\nabla M\|_{L^4}^4\big)\big(1 + \|\nabla u\|_{L^2}^2\big) \nonumber\\
&\quad \le \varepsilon\Big(\|\sqrt{\rho}\dot{u}\|_{L^2}^2 + \||\nabla M||\nabla^2 M|\|_{L^2}^2\Big) + C_1(\varepsilon)\big(1 + \|u\|_{L^4}^4 + \|\nabla M\|_{L^4}^4\big)\big(1 + \|\nabla u\|_{L^2}^2\big),
\end{align}
where we used $\|\nabla w\|_{L^2} \le \|\nabla u\|_{L^2} + \|\nabla v\|_{L^2} \le \|\nabla u\|_{L^2} + C_1$ and chose $\delta>0$ sufficiently small (depending on $\varepsilon$) so that the coefficient of $\|\sqrt{\rho}\dot{u}\|_{L^2}^2 + \||\nabla M||\nabla^2 M|\|_{L^2}^2$ after applying \eqref{w_est} is at most $\varepsilon$. Similarly, applying the Ladyzhenskaya and Young's inequalities to the remaining terms gives
\begin{align}\label{lem43_2D_M}
&\int_{\mathbb{R}^2}\Big(|u|^2|\nabla^2 M|^2 + |\nabla M|^2|\nabla^2 M|^2 + |\nabla M|^6\Big)\,dx \nonumber\\
&\quad \le C\big(\|u\|_{L^4}^2 + \|\nabla M\|_{L^4}^2\big)\|\Delta M\|_{L^2}\|\nabla\Delta M\|_{L^2} + C\|\nabla M\|_{L^4}^2\||\nabla M|^2\|_{L^2}\big\|\nabla|\nabla M|^2\big\|_{L^2} \nonumber\\
&\quad \le \varepsilon\Big(\|\nabla\Delta M\|_{L^2}^2 + \big\|\nabla|\nabla M|^2\big\|_{L^2}^2\Big) + C_1(\varepsilon)\big(\|u\|_{L^4}^4 + \|\nabla M\|_{L^4}^4\big)\big(\|\Delta M\|_{L^2}^2 + \|\nabla M\|_{L^4}^4\big).
\end{align}
Substituting \eqref{lem43_2D_u} and \eqref{lem43_2D_M} into \eqref{lem43_combined}, choosing $\varepsilon>0$ sufficiently small such that $C_1\varepsilon \le \frac{c_0}{4},$ 
integrating over $[0,t]$, and applying \eqref{Theta_bound}, \eqref{lem43_coercive}, \eqref{lem43_2D_L4}, and Gronwall's inequality yields \eqref{est_43} for $n=2$. Combining both cases completes the proof of Lemma~\ref{lem_43}.
\end{proof}

\begin{Corollary}\label{cor_41}
Under the condition \eqref{K_def}, it holds that for any $T \in [0,T^*)$,
\begin{equation}\label{est_cor41}
\sup_{0\le t\le T}\|M_t\|_{L^2} + \int_0^T\big(\|\dot{u}\|_{L^2}^2 + \|\nabla u\|_{L^6}^2\big)\,dt \le C_1.
\end{equation}
\end{Corollary}

\begin{proof}
  From $\eqref{eq1}_4$, using the Sobolev embedding $H^1(\mathbb{R}^n)\hookrightarrow L^4(\mathbb{R}^n) (n=2,3)$, H\"older's and Young's inequalities, \eqref{est_41}, \eqref{est_42}, and \eqref{est_43}, we have
\begin{align*}
\|M_t\|_{L^2}
&= \big\|-u\cdot\nabla M + 2A\lambda\Delta M + 2A\lambda|\nabla M|^2 M + \lambda\mu_0\big(H_{\mathrm{ext}} - (M\cdot H_{\mathrm{ext}})M\big) \\
&\qquad - 2A\gamma M\times\Delta M - \gamma\mu_0 M\times H_{\mathrm{ext}}\big\|_{L^2} \\
&\le C_1\big(\|u\|_{L^4}\|\nabla M\|_{L^4} + \|\nabla M\|_{L^4}^2 + \|\Delta M\|_{L^2} + \|H_{\mathrm{ext}}\|_{L^2}\big) \\
&\le C_1\big(1 + \|u\|_{H^1}^2 + \|\nabla M\|_{H^1}^2\big) \le C_1.
\end{align*}
Next, by \eqref{est_42},
\[
\|\dot{u}\|_{L^2} \le \|\rho^{-1}\|_{L^\infty}^{\frac{1}{2}}\|\sqrt{\rho}\dot{u}\|_{L^2} \le C_1\|\sqrt{\rho}\dot{u}\|_{L^2}.
\]
Moreover, using $u = v + w$, \eqref{v_est} (with $p=2,6$), the Sobolev embedding $H^1(\mathbb{R}^n)\hookrightarrow L^6(\mathbb{R}^n)$ ($n=2,3$), \eqref{w_est} (with $p=2$), and \eqref{est_43}, we deduce
\begin{align}\label{cor41_u6}
\|\nabla u\|_{L^6}
&\le \|\nabla v\|_{L^6} + \|\nabla w\|_{L^6} \nonumber\\
&\le C_1\big(1 + \|\nabla w\|_{L^2} + \|\nabla^2 w\|_{L^2}\big) \nonumber\\
&\le C_1\Big(1 + \|\nabla u\|_{L^2} + \|\nabla v\|_{L^2} + \|\sqrt{\rho}\dot{u}\|_{L^2} + \||\nabla M||\nabla^2 M|\|_{L^2} + \|(\nabla M)^\top H_{\mathrm{ext}}\|_{L^2}\Big) \nonumber\\
&\le C_1\Big(1 + \|\sqrt{\rho}\dot{u}\|_{L^2} + \||\nabla M||\nabla^2 M|\|_{L^2}\Big).
\end{align}
Squaring the above inequality, integrating it over $[0,T]$ and applying \eqref{est_43} yields \eqref{est_cor41}.
\end{proof}

\begin{Lemma}\label{lem_44}
Under the conditions \eqref{Hext_reg} and \eqref{K_def}, for any $T \in [0,T^*)$, it holds that
\begin{equation}\label{est_44}
\sup_{0\le t\le T}\int_{\mathbb{R}^n}\big(\rho|\dot{u}|^2 + |\nabla M_t|^2\big)\,dx + \int_0^T\big(\|\nabla\dot{u}\|_{L^2}^2 + \|\Delta M_t\|_{L^2}^2\big)\,dt \le C_1.
\end{equation}
\end{Lemma}
\begin{proof}
  Applying the operator $\partial_t + \diver(\cdot\,u)$ to $\eqref{eq1}_2$ and using $\eqref{eq1}_1$ together with the relation $\dot{f} = f_t + \diver(fu) - f\diver u$, we obtain
  \begin{align*}
&\rho\dot{u}_t + \rho u\cdot\nabla\dot{u} + \nabla P_t + \diver(\nabla P\otimes u) \\
&\quad = \mu\Delta\dot{u} + (\mu+\xi)\nabla\diver\dot{u} - \mu\Delta(u\cdot\nabla u) + \mu\diver(\Delta u\otimes u) \\
&\qquad - (\mu+\xi)\nabla\diver(u\cdot\nabla u) + (\mu+\xi)\diver(\nabla\diver u\otimes u) \\
&\qquad + \diver(\rho\mathbb{F}\mathbb{F}^\top)_t + \diver\big(\diver(\rho\mathbb{F}\mathbb{F}^\top)\otimes u\big) - \diver\mathbb{M}_t - \diver(\diver\mathbb{M}\otimes u) \\
&\qquad - \mu_0\partial_t\big((\nabla M)^\top H_{\mathrm{ext}}\big) - \mu_0\diver\big((\nabla M)^\top H_{\mathrm{ext}}\otimes u\big),
\end{align*}
where $\mathbb{M} := 2A\nabla M\odot\nabla M - A|\nabla M|^2\mathbb{I}$.
Taking the $L^2$ inner product of the above equation with $\dot{u}$ and integrating it by parts yields
\begin{align}\label{lem44_id}
&\frac{1}{2}\frac{d}{dt}\int_{\mathbb{R}^n}\rho|\dot{u}|^2\,dx + \mu\|\nabla\dot{u}\|_{L^2}^2 + (\mu+\xi)\|\diver\dot{u}\|_{L^2}^2 \nonumber\\
&\quad = -\int_{\mathbb{R}^n}\big[\nabla P_t + \diver(\nabla P\otimes u)\big]\cdot\dot{u}\,dx \nonumber\\
&\qquad + \int_{\mathbb{R}^n}\Big(\mu\big[-\Delta(u\cdot\nabla u) + \diver(\Delta u\otimes u)\big] + (\mu+\xi)\big[-\nabla\diver(u\cdot\nabla u) + \diver(\nabla\diver u\otimes u)\big]\Big)\cdot\dot{u}\,dx \nonumber\\
&\qquad + \int_{\mathbb{R}^n}\Big[\diver(\rho\mathbb{F}\mathbb{F}^\top)_t + \diver\big(\diver(\rho\mathbb{F}\mathbb{F}^\top)\otimes u\big)\Big]\cdot\dot{u}\,dx \nonumber\\
&\qquad - \int_{\mathbb{R}^n}\Big[\diver\mathbb{M}_t + \diver(\diver\mathbb{M}\otimes u) + \mu_0\partial_t\big((\nabla M)^\top H_{\mathrm{ext}}\big) + \mu_0\diver\big((\nabla M)^\top H_{\mathrm{ext}}\otimes u\big)\Big]\cdot\dot{u}\,dx \nonumber\\
&\quad := K_1 + K_2 + K_3 + K_4.
\end{align}
For $K_1$, using integration by parts, the identity $\partial_t P(\rho) = -u\cdot\nabla P(\rho) - \rho P'(\rho)\diver u$, \eqref{K_def}, and \eqref{est_43}, we have
\begin{align}\label{lem44_K1}
K_1 &= \int_{\mathbb{R}^n}\big[P_t\diver\dot{u} + (u\cdot\nabla\dot{u})\cdot\nabla P\big]\,dx \nonumber\\
&= \int_{\mathbb{R}^n}\big[-\big(u\cdot\nabla P + \rho P'(\rho)\diver u\big)\diver\dot{u} + (u\cdot\nabla\dot{u})\cdot\nabla P\big]\,dx \nonumber\\
&= \int_{\mathbb{R}^n}\Big[\big(P(\rho) - \rho P'(\rho)\big)\diver u\diver\dot{u} - P(\rho)(\nabla u)^\top:\nabla\dot{u}\Big]\,dx \nonumber\\
&\le C_1\|\nabla u\|_{L^2}\|\nabla\dot{u}\|_{L^2} \le \varepsilon\|\nabla\dot{u}\|_{L^2}^2 + C_1(\varepsilon).
\end{align}
For $K_2$, by integration by parts and the following two identities
\[
u\cdot\nabla(\nabla u):\nabla\dot{u} + \nabla u:\big(u\cdot\nabla(\nabla\dot{u})\big) = u\cdot\nabla(\nabla u:\nabla\dot{u})
\]
and
\[(u\cdot\nabla\diver u)\,\diver\dot{u} + (\diver u)(u\cdot\nabla\diver\dot{u}) = u\cdot\nabla(\diver u\,\diver\dot{u}),
\] 
we obtain
\begin{align}\label{lem44_K2}
K_2
&= \int_{\mathbb{R}^n}\Big(\mu\big[\nabla(u\cdot\nabla u):\nabla\dot{u} + \nabla u:\nabla(u\cdot\nabla\dot{u})\big] \nonumber\\
&\qquad\quad + (\mu+\xi)\big[\diver(u\cdot\nabla u)\,\diver\dot{u} + (\diver u)\,\diver(u\cdot\nabla\dot{u})\big]\Big)\,dx \nonumber\\
&= \int_{\mathbb{R}^n}\Big(\mu\big[(\nabla u\,\nabla u - (\diver u)\nabla u):\nabla\dot{u} + \nabla u:(\nabla\dot{u}\,\nabla u)\big] \nonumber\\
&\qquad\quad + (\mu+\xi)\big[(\nabla u:(\nabla u)^\top - (\diver u)^2)\,\diver\dot{u} + (\diver u)(\nabla u:(\nabla\dot{u})^\top)\big]\Big)\,dx \nonumber\\
&\le C_1\int_{\mathbb{R}^n}|\nabla u|^2|\nabla\dot{u}|\,dx \le \varepsilon\|\nabla\dot{u}\|_{L^2}^2 + C_1(\varepsilon)\|\nabla u\|_{L^4}^4 \nonumber\\
&\le \varepsilon\|\nabla\dot{u}\|_{L^2}^2 + C_1(\varepsilon)\Big(1 + \|\sqrt{\rho}\dot{u}\|_{L^2}^4 + \|\nabla\Delta M\|_{L^2}^2\Big),
\end{align}
where in the last step we have used \eqref{cor41_u6}, \eqref{est_43}, $H^1(\mathbb{R}^n)\hookrightarrow L^6(\mathbb{R}^n)$ ($n=2,3$), and the $L^p$-interpolation inequality:
\begin{align*}
\|\nabla u\|_{L^4}^4 &\le \|\nabla u\|_{L^2}\|\nabla u\|_{L^6}^3 \le C_1\Big(1 + \|\sqrt{\rho}\dot{u}\|_{L^2}^3 + \||\nabla M||\nabla^2 M|\|_{L^2}^3\Big) \\
&\le C_1\Big(1 + \|\sqrt{\rho}\dot{u}\|_{L^2}^4 + \|\nabla M\|_{L^6}^3\|\nabla^2 M\|_{L^2}^{\frac{3}{2}}\|\nabla^2 M\|_{L^6}^{\frac{3}{2}}\Big) \\
&\le C_1\Big(1 + \|\sqrt{\rho}\dot{u}\|_{L^2}^4 + \|\nabla\Delta M\|_{L^2}^2\Big).
\end{align*}
For $K_3$, using the identity
\[\partial_t(\rho\mathbb{F}\mathbb{F}^\top) = -\diver(\rho\mathbb{F}\mathbb{F}^\top\otimes u) + \nabla u(\rho\mathbb{F}\mathbb{F}^\top) + (\rho\mathbb{F}\mathbb{F}^\top)(\nabla u)^\top,
\]
we can estimate that as in \(K_1\)
\begin{align}\label{lem44_K3}
K_3 &= -\int_{\mathbb{R}^n}\big[(\rho\mathbb{F}\mathbb{F}^\top)_t:\nabla\dot{u} + (u\cdot\nabla\dot{u})\cdot\diver(\rho\mathbb{F}\mathbb{F}^\top)\big]\,dx \nonumber\\
&\le C_1\int_{\mathbb{R}^n}\rho|\mathbb{F}|^2|\nabla u||\nabla\dot{u}|\,dx \le C_1\|\nabla u\|_{L^2}\|\nabla\dot{u}\|_{L^2} \le \varepsilon\|\nabla\dot{u}\|_{L^2}^2 + C_1(\varepsilon).
\end{align}
For $K_4$, by integration by parts, the Sobolev embedding $H^1(\mathbb{R}^n)\hookrightarrow L^4(\mathbb{R}^n)\cap L^6(\mathbb{R}^n)$ and $H^2(\mathbb{R}^n)\hookrightarrow L^\infty(\mathbb{R}^n)$ ($n=2,3$), \eqref{Hext_reg}, \eqref{est_41}, and \eqref{est_43}, we obtain
\begin{align}\label{lem44_K4}
K_4 &= \int_{\mathbb{R}^n}\Big(\mathbb{M}_t + \diver\mathbb{M}\otimes u + \mu_0(\nabla M)^\top H_{\mathrm{ext}}\otimes u\Big):\nabla\dot{u}\,dx \nonumber\\
&\quad - \mu_0\int_{\mathbb{R}^n}\big((\nabla M_t)^\top H_{\mathrm{ext}} + (\nabla M)^\top\partial_t H_{\mathrm{ext}}\big)\cdot\dot{u}\,dx \nonumber\\
&\le C_1\|\nabla\dot{u}\|_{L^2}\Big(\|\nabla M\|_{L^\infty}\|\nabla M_t\|_{L^2} + \|u\|_{L^6}\|\nabla M\|_{L^6}\|\nabla^2 M\|_{L^6} + \|u\|_{L^4}\|\nabla M\|_{L^4}\|H_{\mathrm{ext}}\|_{L^\infty}\Big) \nonumber\\
&\quad + C_1\Big(\|\nabla M_t\|_{L^2}\|H_{\mathrm{ext}}\|_{L^\infty}\|\dot{u}\|_{L^2} + \|\nabla M\|_{L^4}\|\partial_t H_{\mathrm{ext}}\|_{L^2}\|\dot{u}\|_{L^4}\Big) \nonumber\\
&\le \varepsilon\|\nabla\dot{u}\|_{L^2}^2 + C_1(\varepsilon)\Big(1 + \|\nabla\Delta M\|_{L^2}^2 + \|\nabla\Delta M\|_{L^2}^2\|\nabla M_t\|_{L^2}^2 + \|\nabla M_t\|_{L^2}^2 + \|\partial_t H_{\mathrm{ext}}\|_{L^2}^2 + \|\dot{u}\|_{L^2}^2\Big).
\end{align}
Substituting \eqref{lem44_K1}--\eqref{lem44_K4} into \eqref{lem44_id} and choosing $\varepsilon>0$ sufficiently small yields
\begin{align}\label{lem44_u}
&\frac{d}{dt}\int_{\mathbb{R}^n}\rho|\dot{u}|^2\,dx + \mu\|\nabla\dot{u}\|_{L^2}^2 \nonumber\\
&\quad \le C_1\Big(1 + \|\sqrt{\rho}\dot{u}\|_{L^2}^4 + \|\nabla\Delta M\|_{L^2}^2 + \|\nabla\Delta M\|_{L^2}^2\|\nabla M_t\|_{L^2}^2 + \|\nabla M_t\|_{L^2}^2 + \|\partial_t H_{\mathrm{ext}}\|_{L^2}^2 + \|\dot{u}\|_{L^2}^2\Big).
\end{align}

Next, differentiating $\eqref{eq1}_4$ with respect to $t$, taking the $L^2$ inner product of the resulting equation with $-\Delta M_t$, and using $(M\times\Delta M_t)\cdot\Delta M_t = 0$, we obtain
\begin{align}\label{lem44_M}
&\frac{1}{2}\frac{d}{dt}\int_{\mathbb{R}^n}|\nabla M_t|^2\,dx + 2A\lambda\int_{\mathbb{R}^n}|\Delta M_t|^2\,dx \nonumber\\
&\quad = -\int_{\mathbb{R}^n}\Big(-(u\cdot\nabla M)_t + \big(2A\lambda|\nabla M|^2 M\big)_t - 2A\gamma M_t\times\Delta M \nonumber\\
&\qquad\qquad\quad + \big(\lambda\mu_0 H_{\mathrm{ext}} - \lambda\mu_0(M\cdot H_{\mathrm{ext}})M - \gamma\mu_0 M\times H_{\mathrm{ext}}\big)_t\Big)\cdot\Delta M_t\,dx \nonumber\\
&\quad \le C_1\int_{\mathbb{R}^n}\Big(|\dot{u}||\nabla M| + |u||\nabla u||\nabla M| + |u||\nabla M_t| + |\nabla M||\nabla M_t| + |\nabla M|^2|M_t| \nonumber\\
&\qquad\qquad\qquad + |M_t||\Delta M| + |\partial_t H_{\mathrm{ext}}| + |M_t||H_{\mathrm{ext}}|\Big)|\Delta M_t|\,dx \nonumber\\
&\quad \le C_1\|\Delta M_t\|_{L^2}\Big(\|\dot{u}\|_{L^4}\|\nabla M\|_{L^4} + \|u\|_{L^6}\|\nabla u\|_{L^6}\|\nabla M\|_{L^6} + \big(\|u\|_{L^4} + \|\nabla M\|_{L^4}\big)\|\nabla M_t\|_{L^4} \nonumber\\
&\qquad\qquad\qquad\qquad + \big(\|\nabla M\|_{L^4}^2 + \|\Delta M\|_{L^2}\big)\|M_t\|_{L^\infty} + \|\partial_t H_{\mathrm{ext}}\|_{L^2} + \|M_t\|_{L^2}\|H_{\mathrm{ext}}\|_{L^\infty}\Big) \nonumber\\
&\quad \le C_1\|\Delta M_t\|_{L^2}\Big(1 + \|\dot{u}\|_{L^2}^{\frac{4-n}{4}}\|\nabla\dot{u}\|_{L^2}^{\frac{n}{4}} + \|\nabla u\|_{L^6} + \|\nabla M_t\|_{L^2}^{\frac{4-n}{4}}\|\Delta M_t\|_{L^2}^{\frac{n}{4}} \nonumber\\
&\qquad\qquad\qquad\qquad + \|M_t\|_{L^2}^{\frac{4-n}{4}}\|\Delta M_t\|_{L^2}^{\frac{n}{4}} + \|\partial_t H_{\mathrm{ext}}\|_{L^2}\Big) \nonumber\\
&\quad \le A\lambda\|\Delta M_t\|_{L^2}^2 + \frac{\mu}{2}\|\nabla\dot{u}\|_{L^2}^2 + C_1\Big(1 + \|\dot{u}\|_{L^2}^2 + \|\nabla u\|_{L^6}^2 + \|\nabla M_t\|_{L^2}^2 + \|\partial_t H_{\mathrm{ext}}\|_{L^2}^2\Big),
\end{align}
where we used $u_t = \dot{u} - u\cdot\nabla u$, \eqref{est_41}, \eqref{est_43}, \eqref{est_cor41}, and the Gagliardo-Nirenberg and Young's inequalities.
Adding \eqref{lem44_u} and \eqref{lem44_M}, and applying Gronwall's inequality together with \eqref{est_43} and \eqref{est_cor41}, yields \eqref{est_44}. This completes the proof of Lemma~\ref{lem_44}.
\end{proof}

\begin{Corollary}\label{cor_42}
Under the condition \eqref{K_def}, for any $T \in [0,T^*)$, it holds that
\begin{equation}\label{est_cor42}
\sup_{0\le t\le T}\big(\|\nabla\Delta M\|_{L^2} + \|\nabla u\|_{L^6} + \|\nabla^2 w\|_{L^2}\big) + \int_0^T\big(\|\nabla w\|_{L^\infty}^2 + \|\nabla^2 w\|_{L^q}^2\big)\,dt \le C_1,
\end{equation}
where $q$ satisfies \eqref{qq}.
\end{Corollary}
\begin{proof}
First, by \eqref{cor41_u6}, \eqref{est_43}, \eqref{est_44}, and the Gagliardo-Nirenberg inequality, we have
\begin{align}\label{cor42_u6}
\|\nabla u\|_{L^6} &\le C_1\Big(1 + \|\sqrt{\rho}\dot{u}\|_{L^2} + \||\nabla M||\nabla^2 M|\|_{L^2}\Big)\notag\\
&\le C_1\big(1 + \|\nabla M\|_{L^4}\|\nabla^2 M\|_{L^4}\big) \notag\\
&\le  C_1\big(1 + \|\nabla M\|_{L^4} \|\Delta M\|_{L^2}^{\frac{4-n}{4}}\|\nabla\Delta M\|_{L^2}^{\frac{n}{4}}\big) \notag\\
&\le C_1\big(1 + \|\nabla\Delta M\|_{L^2}^{\frac{n}{4}}\big).
\end{align}
Now taking the $L^2$ inner product of \eqref{grad_M_eq} with $\nabla\Delta M$ (noting that $(M\times\nabla\Delta M):\nabla\Delta M = 0$) and applying H\"older's inequality, \eqref{est_41}, \eqref{est_43}, \eqref{est_44}, and \eqref{cor42_u6}, we derive
\begin{align*}
2A\lambda\|\nabla\Delta M\|_{L^2}^2
&= \int_{\mathbb{R}^n}\Big(\nabla M_t + \nabla(u\cdot\nabla M) - \nabla\big(2A\lambda|\nabla M|^2 M\big) + 2A\gamma\nabla M\times\Delta M \\
&\qquad\qquad - \nabla\big(\lambda\mu_0 H_{\mathrm{ext}} - \lambda\mu_0(M\cdot H_{\mathrm{ext}})M - \gamma\mu_0 M\times H_{\mathrm{ext}}\big)\Big):\nabla\Delta M\,dx \\
&\le C_1\|\nabla\Delta M\|_{L^2}\Big(\|\nabla M_t\|_{L^2} + \|\nabla u\|_{L^6}\|\nabla M\|_{L^3} + \|u\|_{L^4}\|\nabla^2 M\|_{L^4} \\
&\qquad\qquad\qquad\qquad + \|\nabla M\|_{L^6}^3 + \|\nabla M\|_{L^4}\|\nabla^2 M\|_{L^4} + \|H_{\mathrm{ext}}\|_{H^2}(1+\|\nabla M\|_{L^2})\Big) \\
&\le C_1\|\nabla\Delta M\|_{L^2}\big(1 + \|\nabla\Delta M\|_{L^2}^{\frac{n}{4}}\big).
\end{align*}
Since $\frac{n}{4} < 1$ for $n=2,3$, by Young's inequality, one has $\sup_{0\le t\le T}\|\nabla\Delta M\|_{L^2} \le C_1$, which together with \eqref{cor42_u6} implies $\sup_{0\le t\le T}\|\nabla u\|_{L^6} \le C_1$.

Second, by \eqref{w_est} (with $p=2$), \eqref{est_43}, \eqref{est_44}, and the Sobolev embedding $H^2(\mathbb{R}^n)\hookrightarrow L^\infty(\mathbb{R}^n) (n=2,3)$,
\[
\sup_{0\le t\le T}\|\nabla^2 w\|_{L^2} \le C_1\sup_{0\le t\le T}\big(\|\sqrt{\rho}\dot{u}\|_{L^2} + \|\nabla M\|_{L^\infty}\|\Delta M\|_{L^2} + \|\nabla M\|_{L^2}\|H_{\mathrm{ext}}\|_{L^\infty}\big) \le C_1.
\]

Finally, as \(q>n\), it follows from the Gagliardo-Nirenberg inequality that
\[
\|\nabla w\|_{L^\infty} \le C(\|\nabla w\|_{L^2} + \|\nabla^2 w\|_{L^q}).
\] 
Applying \eqref{v_est} (with $p=2$), \eqref{w_est} (with $p=q$), the Sobolev embedding $H^1(\mathbb{R}^n)\hookrightarrow L^q(\mathbb{R}^n)$ (\(n=2,3\)), \eqref{est_43}, \eqref{est_44}, \eqref{est_cor41}, and the fact that $\sup_{0\le t\le T}\|\nabla\Delta M\|_{L^2} \le C_1$, we obtain
\begin{align*}
&\int_0^T\big(\|\nabla w\|_{L^\infty}^2 + \|\nabla^2 w\|_{L^q}^2\big)\,dt\\
&\quad \le C_1\int_0^T\Big(\|\nabla u\|_{L^2}^2 + \|\nabla v\|_{L^2}^2 + \|\sqrt{\rho}\dot{u}\|_{L^q}^2 + \||\nabla M||\nabla^2 M|\|_{L^q}^2 + \|(\nabla M)^\top H_{\mathrm{ext}}\|_{L^q}^2\Big)\,dt \\
&\quad \le C_1\int_0^T\Big(1 + \|\dot{u}\|_{L^2}^2 + \|\nabla\dot{u}\|_{L^2}^2 + \|\nabla M\|_{L^\infty}^2\|\nabla^2 M\|_{H^1}^2 + \|\nabla M\|_{H^1}^2\|H_{\mathrm{ext}}\|_{H^2}^2\Big)\,dt \le C_1.
\end{align*}
The proof of Corollary \ref{cor_42} is completed.
\end{proof}

\begin{Lemma}\label{lem_45}
Under the condition \eqref{K_def}, for any $T \in [0,T^*)$ and $q$ satisfying \eqref{qq}, it holds that
\begin{equation}\label{est_45}
\sup_{0\le t\le T}\big(\|\nabla\rho\|_{L^2\cap L^q} + \|\nabla\mathbb{H}\|_{L^2\cap L^q} + \|\nabla^2 u\|_{L^2}\big) + \int_0^T\big(\|\nabla u\|_{L^\infty}^2 + \|\nabla^2 u\|_{L^q}^2\big)\,dt \le C_1.
\end{equation}
\end{Lemma}

\begin{proof}
  For $p \in \{2,q\}$, applying the gradient operator to $\eqref{eq1}_1$, multiplying the resulting equation by $p|\nabla\rho|^{p-2}\nabla\rho$, and integrating it over $\mathbb{R}^n$, we derive, after integration by parts,
\begin{align}\label{lem45_rho}
\frac{d}{dt}\|\nabla\rho\|_{L^p}^p
&= -\int_{\mathbb{R}^n}\big(\nabla u\,\nabla\rho + u\cdot\nabla(\nabla\rho) + \nabla\rho\,\diver u + \rho\nabla\diver u\big)\cdot\big(p|\nabla\rho|^{p-2}\nabla\rho\big)\,dx \nonumber\\
&\le C_1\int_{\mathbb{R}^n}\big(|\nabla u||\nabla\rho|^p + \rho|\nabla\diver u||\nabla\rho|^{p-1}\big)\,dx \nonumber\\
&\le C_1\big(\|\nabla u\|_{L^\infty}\|\nabla\rho\|_{L^p}^p + \|\nabla^2 u\|_{L^p}\|\nabla\rho\|_{L^p}^{p-1}\big) \nonumber\\
&\le C_1\big(\|\nabla v\|_{L^\infty} + \|\nabla w\|_{L^\infty}\big)\|\nabla\rho\|_{L^p}^p + C_1\big(\|\nabla^2 v\|_{L^p} + \|\nabla^2 w\|_{L^p}\big)\|\nabla\rho\|_{L^p}^{p-1} \nonumber\\
&\le C_1\big(1 + \|\nabla v\|_{L^\infty} + \|\nabla w\|_{L^\infty} + \|\nabla^2 w\|_{L^p}\big)\big(e + \|\nabla\rho\|_{L^p}^p + \|\nabla\mathbb{H}\|_{L^p}^p\big),
\end{align}
where we have used \eqref{v_est} and Young's inequality.
Similarly, it follows from \(\eqref{eq1}_3\) that
\begin{equation}\label{lem45_H}
\frac{d}{dt}\|\nabla\mathbb{H}\|_{L^p}^p
\le C_1\big(1 + \|\nabla v\|_{L^\infty} + \|\nabla w\|_{L^\infty} + \|\nabla^2 w\|_{L^p}\big)\big(e + \|\nabla\rho\|_{L^p}^p + \|\nabla\mathbb{H}\|_{L^p}^p\big).
\end{equation}
Adding \eqref{lem45_rho} and \eqref{lem45_H} and dividing both sides by $e + \|\nabla\rho\|_{L^p}^p + \|\nabla\mathbb{H}\|_{L^p}^p$, we obtain
\begin{equation}\label{log_gronwall}
\frac{d}{dt}\ln\big(e + \|\nabla\rho\|_{L^p}^p + \|\nabla\mathbb{H}\|_{L^p}^p\big) \le C_1\big(1 + \|\nabla v\|_{L^\infty} + \|\nabla w\|_{L^\infty} + \|\nabla^2 w\|_{L^p}\big).
\end{equation}
By virtue of Lemma~\ref{lem_log} and \eqref{v_est} (with $p=q$), one has
\begin{align}\label{eq:nabla_v_log}
  \|\nabla v\|_{L^\infty} \le C_1\big(1 + \|\nabla v\|_{BMO}\ln(e + \|\nabla v\|_{W^{1,q}})\big) \le C_1\big(1 + \ln(e + \|\nabla\rho\|_{L^q}^q + \|\nabla\mathbb{H}\|_{L^q}^q)\big).
\end{align}
Taking $p=q$ in \eqref{log_gronwall} and putting the above bound into \eqref{log_gronwall} leads to
\[
\frac{d}{dt}\ln\big(e + \|\nabla\rho\|_{L^q}^q + \|\nabla\mathbb{H}\|_{L^q}^q\big) \le C_1\big(1 + \|\nabla w\|_{L^\infty} + \|\nabla^2 w\|_{L^q} + \ln(e + \|\nabla\rho\|_{L^q}^q + \|\nabla\mathbb{H}\|_{L^q}^q)\big),
\]
which, combined with \eqref{est_cor42} and Gronwall's inequality, yields 
\begin{align*}
\sup_{0\le t\le T}(\|\nabla\rho\|_{L^q} + \|\nabla\mathbb{H}\|_{L^q}) \le C_1.
\end{align*} 
From \eqref{v_est} and Lemma~\ref{lem_log}, the above estimate implies 
\begin{align*}
\sup_{0\le t\le T}(\|\nabla v\|_{L^\infty} + \|\nabla^2 v\|_{L^q}) \le C_1,
\end{align*}
and hence along with \eqref{est_cor42}, gives
\[
\int_0^T\big(\|\nabla u\|_{L^\infty}^2 + \|\nabla^2 u\|_{L^q}^2\big)\,dt \le 2\int_0^T\big(\|\nabla v\|_{L^\infty}^2 + \|\nabla w\|_{L^\infty}^2 + \|\nabla^2 v\|_{L^q}^2 + \|\nabla^2 w\|_{L^q}^2\big)\,dt \le C_1.
\]
Finally, taking $p=2$ in \eqref{log_gronwall}, by \eqref{est_cor42} and Gronwall's inequality, one derives 
\begin{align*}
\sup_{0\le t\le T}(\|\nabla\rho\|_{L^2} + \|\nabla\mathbb{H}\|_{L^2}) \le C_1,
\end{align*}
which together with \eqref{v_est} (for $p=2$) and \eqref{est_cor42}  yields 
\begin{align*}
\sup_{0\le t\le T}\|\nabla^2 u\|_{L^2} \le \sup_{0\le t\le T}(\|\nabla^2 v\|_{L^2} + \|\nabla^2 w\|_{L^2}) \le C_1.
\end{align*}
The proof of Lemma~\ref{lem_45} is completed.
\end{proof}

Now we are ready to prove Theorem \ref{Blowup}.

\begin{proof}[Proof of Theorem~\ref{Blowup}]
Collecting \eqref{est_41}, \eqref{est_42}, \eqref{est_43}, \eqref{est_44}, \eqref{est_cor42}, and \eqref{est_45}, we arrive at \eqref{goal_bound}. By Theorem~\ref{th11}, the local strong solution $(\rho,u,\mathbb{F},M)$ can be extended beyond $T^*$, which contradicts the assumption that $T^* < \infty$ is the maximal existence time. Therefore, the proof of Theorem~\ref{Blowup} is finished.
\end{proof}

\section{Global solutions with small perturbations}\label{Globalprove}
In this section, we are devoted to proving Theorem \ref{Globalexi}.
Throughout this section, let $n=2,3$ and $q$ be some constant satisfying \eqref{qq}. Assume that $(\rho,u,\F,M)$ is the strong solution of \eqref{eq1}--\eqref{2} on $[0,T]$, $0<T<T^*$, with initial data and external field $H_{\rm ext}$ as in Theorem~\ref{Globalexi}.

We introduce the perturbation variables $(a, u, \HH) := (\rho-1,\, u,\, \F-\I)$ and the magnetic stress tensor $\M := \nabla M\odot\nabla M - \frac{1}{2}|\nabla M|^2\I$. Using $\eqref{1}_2$ and 
\[\nabla(A|\nabla M|^2) - 2A\Div(\nabla M\odot\nabla M) = -2A\Div\M = -2A(\nabla M)^\top\Delta M,\]
system \eqref{eq1} can be rewritten as follows:
\begin{equation}\label{eq:pert}
\begin{cases}
\partial_t a + u\cdot\nabla a + \Div u = -a\Div u,\\
\partial_t u - \mu\Delta u - (\mu+\xi)\nabla\Div u + c_0\nabla a - \Div \HH = f_{\mathrm{mech}} - \frac{2A}{1+a}\Div\M-\frac{\mu_0}{1+a}(\nabla M)^\top H_{\rm ext},\\
\partial_t \HH + u\cdot\nabla \HH - \nabla u = \nabla u\,\HH,\\
\partial_t M + u\cdot\nabla M - 2A\lambda\Delta M = 2\lambda A|\nabla M|^2 M - 2\gamma A M\times\Delta M\\
\qquad \qquad \qquad \qquad \qquad \quad+\lambda\mu_0\big(H_{\rm ext}-(M\cdot H_{\rm ext})M\big)-\gamma\mu_0M\times H_{\rm ext},
\end{cases}
\end{equation} 
where \(c_0 = P'(1)\) and for $1\leq i \leq n$,
\begin{align*}
(f_{\mathrm{mech}})_i
&=-u\cdot\nabla u_i-\frac{a}{1+a}\bigl(\mu\Delta u_i+(\mu+\xi)\partial_i\Div u\bigr)-\left(\frac{P'(1+a)}{1+a}-c_0\right)\partial_i a
+\HH_{jk}\partial_j\HH_{ik}.
\end{align*}
Denote by $T^*$ its maximal existence time. For $0<T<T^*$, set
\begin{align}
D(T):={}&\|(a,\HH)\|_{L^\infty(0,T;W^{1,q}(\R^n)\cap H^1(\R^n))}
+\|u\|_{L^\infty(0,T;H^1(\R^n))}+\|\nabla M\|_{L^\infty(0,T;H^2(\R^n))}\nonumber\\
&+\|\nabla u\|_{L^2(0,T;L^2(\R^n))}+\|\nabla^2M\|_{L^2(0,T;H^2(\R^n))}+\|(\nabla a,\nabla\HH,\nabla^2u)\|_{L^2(0,T;L^2(\R^n)\cap L^q(\R^n))}.
\label{eq:DT}
\end{align}
In what follows, we assume a priori that
\begin{equation}\label{eq:apr}
D(T)\le\kappa\le1
\end{equation}
for some small \(\kappa\in(0,1]\). 
It follows from \eqref{eq:apr} and the Sobolev embeddings \(W^{1,q}(\R^n)\hookrightarrow L^\infty(\R^n)\) and \(H^2(\R^n)\hookrightarrow L^\infty(\R^n) (n=2,3)\) that 
\begin{gather}
\|(a,\HH,\nabla M)\|_{L^\infty(0,T;L^\infty(\R^n))}\le CD(T),\label{eq:small1}\\
\frac12\le \rho=1+a\le\frac32,\label{eq:small}\\
\left|\frac{a}{1+a}\right|+
\left|\frac{P'(1+a)}{1+a}-c_0\right|
\le C|a|,\label{eq:small3}
\end{gather}
provided that \(\kappa\) is sufficiently small.
Denote
\begin{align*}
E:=\varpi+\|H_{\rm ext}\|_{L^2(0,T;H^2(\R^n))}+D(T)^2.
\end{align*}
We shall prove the a priori estimate $D(T)\le C_0 E$, from which \eqref{eq:global_bound} and $T^*=\infty$ follow via a continuity argument and Theorem~\ref{Blowup}.

First, we derive the basic energy estimate for \((a,u,\HH,\nabla M)\) as follows.
\begin{Lemma}[Basic energy estimate]\label{lem:basicL2}
  Under the assumptions \eqref{eq:apr}, for $0\le t\le T$, it holds that
\begin{align}\label{eq:basicL2}
&\|(a,u,\HH,\nabla M)(t)\|_{L^2(\R^n)}^2
+\int_0^t\Big(\|\nabla u\|_{L^2(\R^n)}^2
+\|\Delta M+|\nabla M|^2M\|_{L^2(\R^n)}^2\Big)\,d\tau
\le CE^2,
\end{align}
where $C$ is independent of $t$ and $T$.
\end{Lemma}

\begin{proof}
Recall that 
\(
G(\rho)=\rho\int_1^\rho\frac{P(s)-P(1)}{s^2}\,ds.
\)
By the similar calculations in Lemma \ref{lem_41}, taking the \(L^2\) inner product of $\eqref{eq1}_2$ with \(u\), we obtain
\begin{align}
&\frac d{dt}\int_{\R^n}\left(\frac12\rho|u|^2+G(\rho)\right)dx
+\mu\|\nabla u\|_{L^2(\R^n)}^2+(\mu+\xi)\|\Div u\|_{L^2(\R^n)}^2\nonumber\\
&\quad=\int_{\R^n}\Div(\rho\F\F^\top)\cdot u\,dx
-2A\int_{\R^n}(u\cdot\nabla M)\cdot\Delta M\,dx
-\mu_0\int_{\R^n}(u\cdot\nabla M)\cdot H_{\rm ext}\,dx\nonumber\\
&\quad:=I_1+I_2+I_3 .\label{eq:kin}
\end{align}
For $I_1$, by Lemma~\ref{le2.1} and $D_t\HH=\nabla u\,\F$, we have
\begin{align}
I_1&=\int_{\R^n}\Div(\rho\HH\F^\top)\cdot u\,dx+\int_{\R^n}\Div(\rho\F^\top)\cdot u\,dx\nonumber\\
&=-\int_{\R^n}\rho(\nabla u\,\F):\HH\,dx
=-\frac12\int_{\R^n}\rho D_t|\HH|^2\,dx
=-\frac12\frac d{dt}\int_{\R^n}\rho|\HH|^2\,dx .\label{eq:elastic}
\end{align}
As in \eqref{energy_M}, one has
\begin{align}
I_2&=-A\frac d{dt}\|\nabla M\|_{L^2(\R^n)}^2-4A^2\lambda\|\Delta M+|\nabla M|^2M\|_{L^2(\R^n)}^2\nonumber\\
&\quad-2A\mu_0\int_{\R^n}(\lambda H_{\rm ext}-\gamma M\times H_{\rm ext})\cdot(\Delta M+|\nabla M|^2M)\,dx .\label{eq:magwork}
\end{align}
To estimate $I_3$ and the integral term in \eqref{eq:magwork} uniformly for $T$, we have the following two cases.

\medskip
\noindent\textbf{Case 1: $n=3$.} 
Using $\dot H^1(\R^3)\hookrightarrow L^6(\R^3)$ and $H^1(\R^3)\hookrightarrow L^3(\R^3)$, we obtain
\begin{align*}
&\|u\cdot\nabla M\|_{L^2(0,T;L^2(\R^3))}+\||\nabla M|^2\|_{L^2(0,T;L^2(\R^3))}\\
&\quad\le\big(\|u\|_{L^2(0,T;L^6(\R^3))}+\|\nabla M\|_{L^2(0,T;L^6(\R^3))}\big)\|\nabla M\|_{L^\infty(0,T;L^3(\R^3))}\\
&\quad\le C\big(\|\nabla u\|_{L^2(0,T;L^2(\R^3))}+\|\nabla^2M\|_{L^2(0,T;L^2(\R^3))}\big)\|\nabla M\|_{L^\infty(0,T;H^1(\R^3))}\le CD(T)^2 .
\end{align*}

\medskip
\noindent\textbf{Case 2: $n=2$.} 
Using the Ladyzhenskaya inequality, we derive
\begin{align*}
&\|u\cdot\nabla M\|_{L^2(0,T;L^2(\R^2))}+\||\nabla M|^2\|_{L^2(0,T;L^2(\R^2))}\\
&\quad\le\big(\|u\|_{L^4(0,T;L^4(\R^2))}+\|\nabla M\|_{L^4(0,T;L^4(\R^2))}\big)\|\nabla M\|_{L^4(0,T;L^4(\R^2))}\\
&\quad \le C \Big(\sup_{t\le T}\|u\|_{L^2(\R^2)}^2{\|\nabla u\|_{L^2(0,T;L^2(\R^2))}^2}+\sup_{t\le T}\|\nabla M\|_{L^2(\R^2)}^2{\|\Delta M\|_{L^2(0,T;L^2(\R^2))}^2}\Big)^{\frac{1}{4}}\\
&\qquad \times C \Big(\sup_{t\le T}\|\nabla M\|_{L^2(\R^2)}^2{\|\Delta M\|_{L^2(0,T;L^2(\R^2))}^2}\Big)^{\frac{1}{4}}\le C D(T)^2.
\end{align*}
In particular, we have
\begin{equation}\label{eq:adv}
\|u\cdot\nabla M\|_{L^2(0,T;L^2(\R^n))}+\||\nabla M|^2\|_{L^2(0,T;L^2(\R^n))}\le CD(T)^2.
\end{equation}
For $0\le t\le T$, by H\"older's and Young's inequalities, one has
\begin{align*}
\int_0^t|I_3|\,d\tau
&\le C\|u\cdot\nabla M\|_{L^2(0,t;L^2(\R^n))}\|H_{\rm ext}\|_{L^2(0,t;L^2(\R^n))} \le C D(T)^4+C\|H_{\rm ext}\|_{L^2(0,T;L^2(\R^n))}^2,
\end{align*}
and
\begin{align*}
&2A\mu_0\left|\int_{\R^n}(\lambda H_{\rm ext}-\gamma M\times H_{\rm ext})\cdot(\Delta M+|\nabla M|^2M)\,dx\right|\\
&\quad\le 2A\mu_0(\lambda+\gamma)\|H_{\rm ext}\|_{L^2(\R^n)}\|\Delta M+|\nabla M|^2M\|_{L^2(\R^n)}\\
&\quad\le 2A^2\lambda\|\Delta M+|\nabla M|^2M\|_{L^2(\R^n)}^2+C\|H_{\rm ext}\|_{L^2(\R^n)}^2.
\end{align*}
Now integrating \eqref{eq:kin} over $[0,t]$ and using the above two inequalities, \eqref{eq:elastic}, \eqref{eq:magwork}, and the fact that $G(1+a)\geq C^{-1}a^2$ and $\rho \geq \frac{1}{2}$, we arrive at \eqref{eq:basicL2}. This completes the proof of Lemma~\ref{lem:basicL2}.
\end{proof}

Next, we derive the estimates for \((\nabla M,\Div\M,(1+a)^{-1}(\nabla M)^\top H_{\rm ext})\) as follows.
\begin{Lemma}\label{lem_52}
  Under the assumptions \eqref{eq:apr}, it holds that
\begin{gather}
\|\nabla M\|_{L^\infty(0,T;H^2(\R^n))}+\|\nabla^2M\|_{L^2(0,T;H^2(\R^n))}\le CE,\label{eq:magH2}\\
\|(1+a)^{-1}\Div\M\|_{L^2(0,T;L^2(\R^n)\cap L^q(\R^n))}\le C D(T)^2,\label{eq:mag_stress}\\
\|(1+a)^{-1}(\nabla M)^\top H_{\rm ext}\|_{L^2(0,T;L^2(\R^n)\cap L^q(\R^n))}
\le C D(T)\|H_{\rm ext}\|_{L^2(0,T;H^2(\R^n))},\label{eq:fieldforce}
\end{gather}
where $C$ is independent of $T$.
\end{Lemma}

\begin{proof}
For $|\alpha|\le2$, applying $\partial^\alpha$ to $\eqref{eq:pert}_4$ and taking the $L^2$ inner product of the resulting equation with $-\partial^\alpha\Delta M$, we obtain
\begin{align}
&\frac12\frac{d}{dt}\|\partial^\alpha\nabla M\|_{L^2(\R^n)}^2+2A\lambda\|\partial^\alpha\Delta M\|_{L^2(\R^n)}^2\nonumber\\
&=\langle\partial^\alpha(u\cdot\nabla M),\partial^\alpha\Delta M\rangle
-2A\lambda\langle\partial^\alpha(|\nabla M|^2M),\partial^\alpha\Delta M\rangle\nonumber\\
&\quad+2A\gamma\sum_{0<\beta\le\alpha}\binom{\alpha}{\beta}
\langle\partial^\beta M\times\partial^{\alpha-\beta}\Delta M,\partial^\alpha\Delta M\rangle\nonumber\\
&\quad-\mu_0\langle\partial^\alpha\{\lambda H_{\rm ext}-\lambda(M\cdot H_{\rm ext})M-\gamma M\times H_{\rm ext}\},\partial^\alpha\Delta M\rangle
:= \sum_{j=1}^4J_j^\alpha,\label{eq:mag_alpha}
\end{align}
where $\langle\cdot,\cdot\rangle$ denotes the $L^2$ inner product and we have used the fact that $\langle M\times\partial^\alpha\Delta M,\partial^\alpha\Delta M\rangle=0$.
For $\alpha = 0$, we have \(J_3^0 = 0\). It follows from \eqref{eq:adv} and H\"older's inequality that
\begin{align}\label{eq:J0}
\int_0^t(|J_1^0|+|J_2^0|)\,d\tau\le CD(T)^2\|\Delta M\|_{L^2(0,t;L^2(\R^n))}.
\end{align}
For $1\le|\alpha|\le2$, by $|M|=1$, \eqref{eq:small}, and the Sobolev embeddings $H^1(\R^n)\hookrightarrow L^4(\R^n)$ and $H^2(\R^n)\hookrightarrow L^\infty(\R^n) (n=2,3)$, we deduce
\begin{align*}
|J_1^\alpha|&\le C\big(\|\nabla u\|_{H^1(\R^n)}\|\nabla M\|_{H^2(\R^n)}
+\|u\|_{L^4(\R^n)}\|\nabla^2M\|_{W^{1,4}(\R^n)}\big)\|\partial^\alpha\Delta M\|_{L^2(\R^n)},\\
|J_2^\alpha|&\le C\big(\|\nabla M\|_{L^\infty(\R^n)}\|\nabla^2M\|_{H^1(\R^n)}
+\|\nabla^2M\|_{L^4(\R^n)}^2+\|\nabla M\|_{L^6(\R^n)}^3\big)\|\partial^\alpha\Delta M\|_{L^2(\R^n)},\\
|J_3^\alpha|&\le C\big(\|\nabla M\|_{L^\infty(\R^n)}\|\Delta M\|_{H^1(\R^n)}
+\|\nabla^2M\|_{L^4(\R^n)}\|\Delta M\|_{L^4(\R^n)}
\big)\|\partial^\alpha\Delta M\|_{L^2(\R^n)}.
\end{align*}
Using 
\begin{align*}
\|\nabla M\|_{L^\infty(\R^n)}&\le CD(T)\le C,\\
\|\nabla M\|_{L^6(\R^n)}^3&\le\|\nabla M\|_{L^\infty(\R^n)}\||\nabla M|^2\|_{L^2(\R^n)},\\
\|\nabla^2M\|_{L^4(\R^n)}&\le C\|\nabla M\|_{H^2(\R^n)},
\end{align*} we obtain
\begin{align*}
&\sum_{1\le|\alpha|\le2}\sum_{j=1}^3|J_j^\alpha|
\le CD(T)\big(\|\nabla u\|_{H^1(\R^n)}+\|\nabla^2M\|_{H^2(\R^n)}+\||\nabla M|^2\|_{L^2(\R^n)}\big)\|\Delta M\|_{H^2(\R^n)}.
\end{align*}
Thus, it follows from \eqref{eq:DT}, \eqref{eq:apr}, \eqref{eq:adv} and Young's inequality that for $0\le t\le T$,
\begin{align}
\sum_{|\alpha|\le2}\sum_{j=1}^3\int_0^t|J_j^\alpha|\,d\tau
&\le CD(T)^2\|\Delta M\|_{L^2(0,t;H^2(\R^n))}
\le A\lambda\int_0^t\|\Delta M\|_{H^2(\R^n)}^2\,d\tau+CD(T)^4.\label{eq:Jest}
\end{align}
For $J_4^\alpha$, by $|M|=1$ and \eqref{eq:small}, one has
\begin{align}
\sum_{|\alpha|\le2}|J_4^\alpha|
&\le C\big((1+\|\nabla M\|_{L^\infty(\R^n)}^2)\|H_{\rm ext}\|_{H^2(\R^n)}
+\|\nabla^2M\|_{L^2(\R^n)}\|H_{\rm ext}\|_{L^\infty(\R^n)}\big)\|\Delta M\|_{H^2(\R^n)}\nonumber\\
&\le \frac{A\lambda}{2}\|\Delta M\|_{H^2(\R^n)}^2+C\|H_{\rm ext}\|_{H^2(\R^n)}^2.\label{eq:Jfield}
\end{align}
Summing \eqref{eq:mag_alpha} over $|\alpha|\le2$, integrating it over $[0,t]$, and using \eqref{eq:J0}--\eqref{eq:Jfield}, we arrive at
\begin{align*}
\|\nabla M\|_{H^2(\R^n)}^2+A\lambda\int_0^t\|\Delta M\|_{H^2(\R^n)}^2\,d\tau
\le C\big(\varpi^2+D(T)^4+\|H_{\rm ext}\|_{L^2(0,T;H^2(\R^n))}^2\big)\le CE^2,
\end{align*}
which proves \eqref{eq:magH2}.
Finally, using the identity $\Div\M = (\nabla M)^\top\Delta M$, \eqref{eq:small}, and the Sobolev embeddings $H^1(\R^n)\hookrightarrow L^r(\R^n)$ for $r=2,q$, we have
\begin{align*}
\|(1+a)^{-1}\Div\M\|_{L^r(\R^n)}
&\le C\|\nabla M\|_{L^\infty(\R^n)}\|\Delta M\|_{H^1(\R^n)},\\
\|(1+a)^{-1}(\nabla M)^\top H_{\rm ext}\|_{L^r(\R^n)}
&\le C\|\nabla M\|_{L^\infty(\R^n)}\|H_{\rm ext}\|_{H^1(\R^n)}.
\end{align*}
Squaring the above two inequalities, integrating the above two inequalities over $[0,T]$, and using \eqref{eq:DT}, \eqref{eq:small1}, and \eqref{eq:small} gives \eqref{eq:mag_stress} and \eqref{eq:fieldforce}. This completes the proof of the lemma.
\end{proof}

\subsection{Dissipation of the mechanical parts}\label{sec:freq}
In this subsection, we are devoted to deriving the $L^2(0,T;L^r(\R^n))$ ($r=2,q$) dissipation estimates for $(\nabla a,\nabla\HH,\nabla^2 u)$ via frequency decomposition and the uniform $H^1(\R^n)$ estimate for $u$.
We first introduce the low-frequency and high-frequency decomposition of a function $z\in L^2(\R^n)$ as follows.

Let $\chi\in C_c^\infty(\R^n)$ be some smooth cutoff function satisfying 
\begin{equation*}
  \chi(\eta)=
  \begin{cases}
  1,\quad |\eta|\leq 1,\\
  0,\quad |\eta|\geq 2.
\end{cases}
\end{equation*}
For $R\ge1$, set
\begin{align*}
\widehat{P_\ell z}(\eta)=\chi(\frac{\eta}{R})\hat z(\eta),\quad P_h=\mathrm{Id}-P_\ell,\quad z^\ell=P_\ell z,\quad z^h=P_hz, \quad \Q:=\nabla \Delta^{-1}\Div,
\end{align*}
where \(\hat z\) denotes the Fourier transform of \(z\), \(\mathrm{Id}\) denotes the identity operator, and \(\Q\) is the Leray projector. Then \(z=z^\ell+z^h\) is the low-frequency and high-frequency decomposition of \(z\).

For $2\le r<\infty$, Bernstein's inequalities \cite{BCD2011} give the following low-frequency estimates for $z$:
\begin{align}
&\|z^\ell\|_{L^r(\R^n)}\le C  R^{n(\frac{1}{2}-\frac{1}{r})}\|z^\ell\|_{L^2(\R^n)},\label{Bern1}\\
&\|\nabla z^\ell\|_{L^r(\R^n)}\le C R\|z^\ell\|_{L^r(\R^n)}.\label{Bern2}
\end{align}
In particular, \eqref{Bern1} also holds for
\(r=\infty\). 
Moreover, for $1<r<\infty$, the Mihlin-H\"ormander multiplier theorem \cite{Grafakos2014} gives the following high-frequency estimates for $z$:
\begin{align}
\|z^h\|_{L^r(\R^n)}+R^{-1}\|\nabla z^h\|_{L^r(\R^n)}&\le C R^{-2}\|\nabla^2 z^h\|_{L^r(\R^n)},\label{eq:high1}\\
\|\nabla\Delta^{-1}P_h z\|_{L^r(\R^n)}&\le C R^{-1}\|z\|_{L^r(\R^n)},\label{eq:high2}\\
\|\nabla^2\Delta^{-1}P_h z\|_{L^r(\R^n)}&\le C \|z\|_{L^r(\R^n)}.\label{eq:mult}
\end{align}
In the above, the constants \(C\) are independent of $R$ and $z$.

Now, we focus on $\eqref{eq:pert}_1$--$\eqref{eq:pert}_3$. 
Following \cite{Zhu2022}, we consider the elastic force and the pressure gradient together.
Set
\begin{align*}
g=\Div(au),\quad S=\nabla u\,\HH-u\cdot\nabla\HH,\quad \G=\Div\HH-c_0\nabla a, \quad f=f_{\mathrm{mech}}-2A(1+a)^{-1}\Div\M .
\end{align*}
Then $\eqref{eq:pert}_1$--$\eqref{eq:pert}_3$ become
\begin{equation}\label{eq:mechanical}
\begin{cases}
\partial_t a=-\Div u-g,\\
\partial_t\HH=\nabla u+S,\\
\partial_t u-\mu\Delta u-(\mu+\xi)\nabla\Div u=\G+f-\frac{\mu_0}{1+a}(\nabla M)^\top H_{\rm ext}.
\end{cases}
\end{equation}
What's more, we introduce the third-order tensor \(Q\) defined by
\begin{align*}
Q_{ijk}:=\partial_k\HH^{ij}-\partial_j\HH^{ik}.
\end{align*}
It follows from Lemma \ref{reH} that
\begin{align*}
Q_{ijk}=\mathbb{H}^{lj}\pa_l\mathbb{H}^{ik}-\mathbb{H}^{lk}\pa_l\mathbb{H}^{ij}.
\end{align*}
By the Sobolev embeddings $H^1(\R^n)\hookrightarrow L^r(\R^n)$ $(r=2,q)$, and $W^{1,q}(\R^n)\hookrightarrow L^\infty(\R^n)$, \eqref{Bern1}, and \eqref{eq:high1}, one has
\begin{align*}
\|u\|_{L^\infty(0,T;L^r(\R^n))}+\|\nabla u\|_{L^2(0,T;L^r(\R^n))}
&\le C \big(\|u\|_{L^\infty(0,T;H^1(\R^n))}+\|\nabla u\|_{L^2(0,T;H^1(\R^n))}\big)\le C D(T),\\
\|\nabla u\|_{L^2(0,T;L^\infty(\R^n))}&\le C (\|\nabla u\|_{L^2(0,T;L^q(\R^n))}+\|\nabla^2u\|_{L^2(0,T;L^q(\R^n))})\le C D(T),\\
\|u^\ell\|_{L^\infty(0,T;L^\infty(\R^n))}&\le CR^{\frac{n}{2}}\|u\|_{L^\infty(0,T;L^2(\R^n))} \le C R^{\frac{n}{2}} D(T),\\
\|u^h\|_{L^2(0,T;L^\infty(\R^n))}&\le C (R^{-2}+R^{-1})\|\nabla^2u^h\|_{L^2(0,T;L^q(\R^n))} \le C (R^{-2}+R^{-1}) D(T).
\end{align*}
Next, we estimate the nonlinear terms in \eqref{eq:mechanical}. 
For $b=a,\HH$, we obtain
\begin{align}\label{eq:prod}
\|u\cdot\nabla b\|_{L^2(0,T;L^r(\R^n))}
&\le \|u^\ell\cdot\nabla b\|_{L^2(0,T;L^r(\R^n))}+\|u^h\cdot\nabla b\|_{L^2(0,T;L^r(\R^n))}\nonumber\\
&\le\|u^\ell\|_{L^\infty(0,T;L^\infty(\R^n))}\|\nabla b\|_{L^2(0,T;L^r(\R^n))}+\|u^h\|_{L^2(0,T;L^\infty(\R^n))}\|\nabla b\|_{L^\infty(0,T;L^r(\R^n))}\nonumber\\
&\le C_R D(T)^2 .
\end{align}
Furthermore, 
\begin{align*}
\|(g,S)\|_{L^2(0,T;L^r(\R^n))}&\le\|(u\cdot\nabla a,u\cdot\nabla\HH)\|_{L^2(0,T;L^r(\R^n))}\\
&\quad+C\|(a,\HH)\|_{L^\infty(0,T;L^\infty(\R^n))}\|\nabla u\|_{L^2(0,T;L^r(\R^n))}\le C_RD(T)^2,\\
\|f_{\rm mech}\|_{L^r(\R^n)}&\le C\|u\|_{L^r(\R^n)}\|\nabla u\|_{L^\infty(\R^n)}+C\|a\|_{L^\infty(\R^n)}\|\nabla^2u\|_{L^r(\R^n)}\\
&\quad+C\|(a,\HH)\|_{L^\infty(\R^n)}\|(\nabla a,\nabla\HH)\|_{L^r(\R^n)},\\
\|\Div(a\HH)\|_{L^r(\R^n)}+\|Q\|_{L^r(\R^n)}
&\le C\|\HH\|_{L^\infty(\R^n)}\|\nabla a\|_{L^r(\R^n)}+C\|(a,\HH)\|_{L^\infty(\R^n)}\|\nabla\HH\|_{L^r(\R^n)} .
\end{align*}
By \eqref{eq:mag_stress} and \eqref{eq:prod},
\begin{align}
\|f\|_{L^2(0,T;L^r(\R^n))}
&\le \|f_{\rm mech}\|_{L^2(0,T;L^r(\R^n))}+2A\|(1+a)^{-1}\Div\M\|_{L^2(0,T;L^r(\R^n))}\notag\\
&\le C\|u\|_{L^\infty(0,T;L^r(\R^n))}\|\nabla u\|_{L^2(0,T;L^\infty(\R^n))}+C\|a\|_{L^\infty(0,T;L^\infty(\R^n))}\|\nabla^2u\|_{L^2(0,T;L^r(\R^n))}\notag\\
&\quad+C\|(a,\HH)\|_{L^\infty(0,T;L^\infty(\R^n))}\|(\nabla a,\nabla\HH)\|_{L^2(0,T;L^r(\R^n))}+C D(T)^2\le C D(T)^2.\label{eq:f_esti}
\end{align}
Now we conclude that for $r=2,q$,
\begin{align}
\|(f,g,S,\Div(a\HH),Q)\|_{L^2(0,T;L^r(\R^n))}
&\le C_R D(T)^2,\label{eq:sources}\\
\|\nabla(a\Div u,\nabla u\,\HH)\|_{L^2(0,T;L^r(\R^n))}
&\le C\|(\nabla a,\nabla\HH)\|_{L^\infty(0,T;L^r(\R^n))}\|\nabla u\|_{L^2(0,T;L^\infty(\R^n))}\nonumber\\
&\quad+C\|(a,\HH)\|_{L^\infty(0,T;L^\infty(\R^n))}\|\nabla^2u\|_{L^2(0,T;L^r(\R^n))}\le C D(T)^2.\label{eq:products}
\end{align}
In particular, it follows from \eqref{eq:fieldforce}, \eqref{eq:f_esti}, and the fact $D(T)\le1$ that for $r=2,q$,
\begin{align}
\|f-{\mu_0(1+a)^{-1}}(\nabla M)^\top H_{\rm ext}\|_{L^2(0,T;L^r(\R^n))}
&\le C D(T)^2+C D(T)\|H_{\rm ext}\|_{L^2(0,T;H^2(\R^n))}\le C E.\label{eq:force}
\end{align}

We also need the following commutator estimates. Set $\C b=[P_\ell,u\cdot\nabla]b$. Since $P_h=\mathrm{Id}-P_\ell$, the corresponding commutator with $P_h$ is $-\C b$. For $b=a,\HH$ and $r=2,q$, it follows from Lemma~\ref{lem:comm} and the definition of $D(T)$ that
\begin{align}
P_hD_tb&=D_tb^h-\C b\label{eq:P_hcomm}
\end{align}
and
\begin{align}
\|\nabla\C b\|_{L^2(0,T;L^r(\R^n))}&\le C \|\nabla u\|_{L^2(0,T;L^\infty(\R^n))}\|\nabla b\|_{L^\infty(0,T;L^r(\R^n))}\le C D(T)^2,\label{eq:commtime}
\end{align}
where \(C\) is independent of \(R\).

Now, we are going to derive the estimates for $\nabla a^\ell$ and $\nabla\HH^\ell$ at low frequencies.
\begin{Lemma}[Low-frequency gradient estimates]\label{lem:lowfreq}
Under the assumptions \eqref{eq:apr},
for any $R\geq 1$, there exists a constant $C_R>0$ independent of $T$ such that
\begin{equation}\label{eq:lowest}
\|(\nabla a^\ell,\nabla\HH^\ell,\nabla^2u^\ell)\|_{L^2(0,T;L^2(\R^n)\cap L^q(\R^n))}
\le C_R E.
\end{equation}
\end{Lemma}
\begin{proof}
  By the definition of \(\G\) and \eqref{eq:mechanical}, we have
\begin{align*}
\partial_t\G&=\Div(\nabla u+S)+c_0\nabla(\Div u+g)=\Delta u+c_0\nabla\Div u+\Div S+c_0\nabla g .
\end{align*}
Applying the low-frequency operator $P_\ell$ to $\eqref{eq:mechanical}_3$, taking the $L^2$ inner product of the resulting equation with $\G^\ell$, and using integration by parts, we obtain 
\begin{align}
\|\G^\ell\|_{L^2(0,T;L^2(\R^n))}^2
&=\big[\langle u^\ell,\G^\ell\rangle\big]_0^T-\int_0^T\langle u^\ell,\partial_t\G^\ell\rangle\,dt-\int_0^T\langle \mu\Delta u^\ell+(\mu+\xi)\nabla\Div u^\ell,\G^\ell\rangle\,dt\nonumber\\
&\quad-\int_0^T\Big\langle P_\ell\Big(f-\frac{\mu_0}{1+a}(\nabla M)^\top H_{\rm ext}\Big),\G^\ell\Big\rangle\,dt
:=\sum_{i=1}^4 \mathcal{A}_i .\label{eq:lowK}
\end{align}
By \eqref{eq:basicL2}, \eqref{eq:sources}, \eqref{eq:force} and Bernstein's inequality, we derive
\begin{align*}
|\mathcal{A}_1|&\le CR\|u\|_{L^\infty(0,T;L^2(\R^n))}\|(a,\HH)\|_{L^\infty(0,T;L^2(\R^n))}\le CR E^2,\\
\mathcal{A}_2&=\int_0^T\left(\|\nabla u^\ell\|_{L^2(\R^n)}^2+c_0\|\Div u^\ell\|_{L^2(\R^n)}^2+
\langle \nabla u^\ell,S^\ell\rangle+c_0\langle \Div u^\ell,g^\ell\rangle\right)dt\\
&\le C\|\nabla u\|_{L^2(0,T;L^2(\R^n))}^2+C\|\nabla u\|_{L^2(0,T;L^2(\R^n))}\|(S,g)\|_{L^2(0,T;L^2(\R^n))}\le C E^2+C_R E D(T)^2,\\
|\mathcal{A}_3|&\le C\|\nabla^2u^\ell\|_{L^2(0,T;L^2(\R^n))}\|\G^\ell\|_{L^2(0,T;L^2(\R^n))}
\le C R^2 E^2+\tfrac14\|\G^\ell\|_{L^2(0,T;L^2(\R^n))}^2,\\
|\mathcal{A}_4|&\le C\left(D(T)^2+D(T)\|H_{\rm ext}\|_{L^2(0,T;H^2(\R^n))}\right)\|\G^\ell\|_{L^2(0,T;L^2(\R^n))}\le C E^2+\tfrac14\|\G^\ell\|_{L^2(0,T;L^2(\R^n))}^2 .
\end{align*}
Plugging all the above estimates of \(\mathcal{A}_i (1\leq i\leq 4)\) into \eqref{eq:lowK},  we deduce that
\begin{align}
\tfrac12\|\G^\ell\|_{L^2(0,T;L^2(\R^n))}^2
&\le C_R(E^2+ED(T)^2)\le C_RE^2 .\label{eq:lowG}
\end{align}

Next, applying \(P_\ell\) to  \eqref{eq:QG} and \eqref{eq:row}, we have
\begin{align*}
(1+c_0)\nabla a^\ell&=-\Q\G^\ell-\Q P_\ell\Div(a\HH),\\
\partial_m\HH^\ell_{ij}
&=\partial_m\partial_j\Delta^{-1}(\G^\ell_i+c_0\partial_i a^\ell)
+\partial_m\partial_k\Delta^{-1}P_\ell Q_{ijk},
\end{align*}
where \(\Q:=\nabla \Delta^{-1}\Div\) denotes the projection onto gradient fields.
Thus, by \eqref{eq:sources}, \eqref{eq:lowG}, and the boundedness of the Riesz transform on \(L^2(\R^n)\), we obtain
\begin{align*}
\|\nabla a^\ell\|_{L^2(0,T;L^2(\R^n))}
&\le C\big(\|\G^\ell\|_{L^2(0,T;L^2(\R^n))}+\|\Div(a\HH)\|_{L^2(0,T;L^2(\R^n))}\big)\le C_RE,\\
\|\nabla\HH^\ell\|_{L^2(0,T;L^2(\R^n))}
&\le C\big(\|\G^\ell\|_{L^2(0,T;L^2(\R^n))}+\|\nabla a^\ell\|_{L^2(0,T;L^2(\R^n))}+\|Q\|_{L^2(0,T;L^2(\R^n))}\big)\le C_RE,\\
\|\nabla^2u^\ell\|_{L^2(0,T;L^2(\R^n))}&\le CR\|\nabla u\|_{L^2(0,T;L^2(\R^n))}\le CR E .
\end{align*}
Besides, for $z=\nabla a,\nabla\HH,\nabla^2u$, it follows from Bernstein's inequality that
\begin{align*}
\|z^\ell\|_{L^2(0,T;L^q(\R^n))}\le C R^{n(\frac{1}{2}-\frac{1}{q})}\|z^\ell\|_{L^2(0,T;L^2(\R^n))}\le C_R E.
\end{align*}
This completes the proof of Lemma~\ref{lem:lowfreq}.
\end{proof}

Next, we turn to the high-frequency estimates for $\nabla a^h$, $\nabla\HH^h$, and $\nabla^2u^h$. 
We first check the regularity needed to apply Lemmas~\ref{lem:heat} and~\ref{lem:damped}.
By \eqref{regu}, for $0<T<T^*$ and $r=2,q$, it holds that
\begin{align*}
u&\in L^2(0,T;W^{1,\infty}(\R^n)\cap W^{2,r}(\R^n)),\\
(a^h,\HH^h)&\in C([0,T];W^{1,r}(\R^n)),\quad
(\partial_t a^h,\partial_t\HH^h)\in L^\infty(0,T;L^r(\R^n)).
\end{align*}
In particular, by \eqref{eq:high2} and \eqref{eq:mult}, for $b=a,\HH$,
\begin{align*}
\|\nabla\Delta^{-1}b^h(t)\|_{W^{2,r}(\R^n)}
\le C_r\big((1+R^{-1})\|b^h(t)\|_{L^r(\R^n)}+\|\nabla b^h(t)\|_{L^r(\R^n)}\big).
\end{align*}
We now couple the density equation with the longitudinal part of the momentum equation to estimate $\nabla a^h$.
\begin{Lemma}[High-frequency estimates for \(a\) and \(\mathcal Qu\)]\label{lem:high_a}
Under the assumptions \eqref{eq:apr}, there exists $R_1\ge1$ independent of $T$ such that, for every $R\ge R_1$, we have
\begin{equation}\label{eq:high-a}
\|(\nabla a^h,\nabla\Div u^h,\partial_t\Q u^h)\|_{L^2(0,T;L^2(\R^n)\cap L^q(\R^n))}\le C_R E.
\end{equation}
\end{Lemma}
\begin{proof}
  Set 
\begin{equation*}
 \nu_0=2\mu+\xi, \quad k=\frac{1+c_0}{\nu_0},  \quad B=\nabla(-\Delta)^{-1},  
\end{equation*}
and
\begin{equation*}
  w=\Q u^h+k B a^h. 
\end{equation*}
 Since $\nabla\Div u=\Delta\Q u$, we have
\begin{align*}
\Q\bigl(\mu\Delta u+(\mu+\xi)\nabla\Div u\bigr)
=(2\mu+\xi)\Delta\Q u=\nu_0\Delta\Q u.
\end{align*}
Applying $\Q P_h$ to $\eqref{eq:mechanical}_3$ and using \eqref{eq:QG}, we obtain
\begin{align}\label{eq:Qu^h}
(\partial_t-\nu_0\Delta)\Q u^h+(1+c_0)\nabla a^h&
=\Q P_h\Big(f-\Div(a\HH)-\frac{\mu_0}{1+a}(\nabla M)^\top H_{\rm ext}\Big).
\end{align}
Since $\Div Ba^h=-a^h$, $\Delta Ba^h=-\nabla a^h$ and $\Q w=w$, by a direct computation, we have
\begin{align*}
\Div u^h&=\Div w+ka^h,\qquad \partial_t a^h=-\Div w-ka^h-P_h g,\\
\partial_t w-\nu_0\Delta w
&=\Q P_h\Big(f-\Div(a\HH)-\frac{\mu_0}{1+a}(\nabla M)^\top H_{\rm ext}\Big)+(\nu_0 k-1-c_0)\nabla a^h+kB\partial_t a^h,\\
kB\partial_t a^h&=-kB\Div w-k^2 Ba^h-kBP_h g=kw-k^2Ba^h-kBP_h g,\\
P_hg&=u\cdot\nabla a^h-\C a+P_h(a\Div u).
\end{align*}
It follows that
\begin{align}\label{eq:w} 
  \begin{cases}
   (\partial_t-\nu_0\Delta)w
=\Q P_h\Big(f-\Div(a\HH)-\frac{\mu_0}{1+a}(\nabla M)^\top H_{\rm ext}\Big)-kBP_hg+kw-k^2Ba^h,\\
(D_t+k)a^h=-\Div w-P_h(a\Div u)+\C a .
  \end{cases}
\end{align}
By Plancherel's theorem and $R\ge1$,
\begin{align}
\|BP_h a_0\|_{H^2(\R^n)}^2
&\le C\int_{|\eta|\ge R}\frac{(1+|\eta|^2)^2}{|\eta|^2}|\hat a_0(\eta)|^2\,d\eta
\le C\|a_0\|_{H^1(\R^n)}^2,\label{eq:BP_h}\\
\|w(0)\|_{H^2(\R^n)}
&\le C\big(\|u_0\|_{H^2(\R^n)}+\|a_0\|_{H^1(\R^n)}\big)\le C\varpi .\label{eq:w0}
\end{align}
Fix \(r \in \{2,q\}\). 
It follows from \eqref{eq:high1}--\eqref{eq:mult} and the boundedness of the Riesz transform on \(L^r(\R^n)\) that
\begin{align*}
\|BP_hg\|_{L^2(0,T;L^r(\R^n))}&\le CR^{-1}\|g\|_{L^2(0,T;L^r(\R^n))},\\
\|w\|_{L^2(0,T;L^r(\R^n))}&\le CR^{-2}\|(\partial_t w,\nabla^2 w)\|_{L^2(0,T;L^r(\R^n))},\\
\|Ba^h\|_{L^2(0,T;L^r(\R^n))}&\le CR^{-2}\|\nabla^2 Ba^h\|_{L^2(0,T;L^r(\R^n))}\le CR^{-2}\|\nabla a^h\|_{L^2(0,T;L^r(\R^n))} .
\end{align*}
Applying Lemma~\ref{lem:heat} to $\eqref{eq:w}_1$ and using the boundedness of $\Q P_h$ on \(L^r(\R^n)\) together with \eqref{eq:sources}, \eqref{eq:force}, \eqref{eq:w0}, and the above three estimates, we obtain
\begin{align}
&\|(\partial_t w,\nabla^2 w)\|_{L^2(0,T;L^r(\R^n))}\nonumber\\
&\quad\le C\big(\|w(0)\|_{H^2(\R^n)}+\|(f,\Div(a\HH))\|_{L^2(0,T;L^r(\R^n))}
+\|BP_hg\|_{L^2(0,T;L^r(\R^n))}\big)\nonumber\\
&\qquad+CD(T)\|H_{\rm ext}\|_{L^2(0,T;H^2(\R^n))}
 +C\big(\|w\|_{L^2(0,T;L^r(\R^n))}+\|Ba^h\|_{L^2(0,T;L^r(\R^n))}\big)\nonumber\\
&\quad\le C_R E+C_*R^{-2}\Big(\|(\partial_t w,\nabla^2 w)\|_{L^2(0,T;L^r(\R^n))}+\|\nabla a^h\|_{L^2(0,T;L^r(\R^n))}\Big).\label{eq:west}
\end{align}

In \eqref{eq:west}, we notice that the unknown $\|\nabla a^h\|_{L^2(0,T;L^r(\R^n))}$ still appears on the right-hand side. To handle this, we now bound $\|\nabla a^h\|_{L^2(0,T;L^r(\R^n))}$ in terms of $\|(\partial_t w,\nabla^2 w)\|_{L^2(0,T;L^r(\R^n))}$ by using $\eqref{eq:w}_2$ and Lemma~\ref{lem:damped}.
For $\eqref{eq:w}_2$, by \eqref{eq:products} and \eqref{eq:commtime}, one has
\begin{align*}
\|\nabla(-\Div w-P_h(a\Div u)+\C a)\|_{L^2(0,T;L^r(\R^n))}
&\le C\|\nabla^2w\|_{L^2(0,T;L^r(\R^n))}+C D(T)^2,\\
\|\nabla u\|_{L^2(0,T;L^\infty(\R^n))}\|\nabla a^h\|_{L^\infty(0,T;L^r(\R^n))}&\le CD(T)^2 .
\end{align*}
Thanks to the above two estimates, it follows from Lemma~\ref{lem:damped} (with $\beta=k$) that
\begin{align}
\|\nabla a^h\|_{L^2(0,T;L^r(\R^n))}
&\le (2k)^{-1/2}\|\nabla a_0^h\|_{L^r(\R^n)}+k^{-1}\|\nabla(-\Div w-P_h(a\Div u)+\C a)\|_{L^2(0,T;L^r(\R^n))}\nonumber\\
&\quad +Ck^{-1}\|\nabla u\|_{L^2(0,T;L^\infty(\R^n))}\|\nabla a^h\|_{L^\infty(0,T;L^r(\R^n))}\nonumber\\
&\le (2k)^{-1/2}\|\nabla a_0^h\|_{L^r(\R^n)}+Ck^{-1}\big(\|\nabla^2w\|_{L^2(0,T;L^r(\R^n))}+CD(T)^2\big)\nonumber\\
&\le C\varpi+C_{**}\|(\partial_t w,\nabla^2 w)\|_{L^2(0,T;L^r(\R^n))}+CD(T)^2.\label{eq:wa}
\end{align}
Substituting \eqref{eq:wa} into \eqref{eq:west} gives
\begin{align*}
\big(1-C_*(1+C_{**})R^{-2}\big)\|(\partial_t w,\nabla^2 w)\|_{L^2(0,T;L^r(\R^n))}&\le C_R E .
\end{align*}
Since $C_*,C_{**}$ are independent of $R$, we may choose $R_1\geq 1$ such that $C_*(1+C_{**})R_1^{-2}\le1/2$.
Then, for $r=2,q$ and $R\ge R_1$, by \eqref{eq:wa} and the identity $\Div u^h=\Div w+ka^h$, we obtain
\begin{align}
&\|(\partial_t w,\nabla^2 w,\nabla a^h,\nabla\Div u^h)\|_{L^2(0,T;L^r(\R^n))}\nonumber\\
&\quad\le C\big(\|(\partial_t w,\nabla^2 w)\|_{L^2(0,T;L^r(\R^n))}+\|\nabla a^h\|_{L^2(0,T;L^r(\R^n))}\big)\le C_R E.\label{eq:long}
\end{align}
Finally, since $\Delta\Q u^h=\nabla\Div u^h$, recalling \eqref{eq:Qu^h}, we derive
\begin{align*}
\|\partial_t\Q u^h\|_{L^2(0,T;L^r(\R^n))}
&\le \nu_0\|\nabla\Div u^h\|_{L^2(0,T;L^r(\R^n))}+(1+c_0)\|\nabla a^h\|_{L^2(0,T;L^r(\R^n))}\\
&\quad+C\|(f,\Div(a\HH))\|_{L^2(0,T;L^r(\R^n))}+CD(T)\|H_{\rm ext}\|_{L^2(0,T;H^2(\R^n))}\le C_R E.
\end{align*}
The proof of Lemma~\ref{lem:high_a} is complete.
\end{proof}

Lemma~\ref{lem:high_a} has already brought $\nabla a^h$ and $\nabla\Div u^h$ under control.
What remains at high frequencies is $\nabla\HH^h$ and the full velocity (including its divergence-free part). We will handle them in the following lemma.
\begin{Lemma}[High-frequency estimates for \(\mathbb H\) and \(u\)]\label{lem:high_E}
Under the assumptions \eqref{eq:apr}, there exists $R_2\ge R_1$, independent of $T$, such that for every $R\ge R_2$, we have
\begin{equation}\label{eq:highH}
\|(\nabla\HH^h,\nabla^2u^h,\partial_tu^h)\|_{L^2(0,T;L^2(\R^n)\cap L^q(\R^n))}\le C_R E.
\end{equation}
Moreover, for all $R\ge R_2$,
\begin{equation}\label{eq:diss}
\|(\nabla a,\nabla\HH,\nabla^2u)\|_{L^2(0,T;L^2(\R^n)\cap L^q(\R^n))}+\|\partial_t u^h\|_{L^2(0,T;L^2(\R^n)\cap L^q(\R^n))}
\le C_R E.
\end{equation}
\end{Lemma}
\begin{proof}
Set 
\begin{equation*}
  Z=u^h+\mu^{-1}\Delta^{-1}\Div\HH^h.
\end{equation*}
Applying $\Delta^{-1}P_h\partial_m$ to \eqref{eq:row} and summing over $m$ gives  
\begin{align*}
\HH^h_{ij}&=\partial_j\Delta^{-1}(\Div\HH^h)_i+\Delta^{-1}\partial_kP_hQ_{ijk}.
\end{align*}
Using the definition of $Z$, \eqref{eq:mechanical} and \eqref{eq:P_hcomm}, we obtain
\begin{align*}
\partial_ju_i^h&=\partial_jZ_i-\mu^{-1}\HH^h_{ij}+\mu^{-1}\Delta^{-1}\partial_kP_hQ_{ijk},\\
D_t\HH^h_{ij}&=\partial_j u_i^h+P_h(\HH_{kj}\partial_k u_i)+\C(\HH_{ij}),\\
\partial_t(\Delta^{-1}\Div\HH^h)&=\Delta^{-1}\Div(\nabla u^h+P_hS)
=u^h+\Delta^{-1}\Div P_h S .
\end{align*}
Then, it follows that
\begin{align*}
(\partial_t-\mu\Delta)Z
&=(\partial_t-\mu\Delta)u^h-\Div\HH^h+\mu^{-1}(u^h+\Delta^{-1}\Div P_hS)\\
&=(\mu+\xi)\nabla\Div u^h-c_0\nabla a^h+
P_h\Big(f-\frac{\mu_0}{1+a}(\nabla M)^\top H_{\rm ext}\Big)+\mu^{-1}(u^h+\Delta^{-1}\Div P_hS).
\end{align*}
Substituting $u^h=Z-\mu^{-1}\Delta^{-1}\Div\HH^h$ gives
\begin{align}\label{eq:Z}
  \begin{cases}
(\partial_t-\mu\Delta)Z_i
=(\mu+\xi)\partial_i\Div u^h-c_0\partial_i a^h+P_h f_i
+\mu^{-1}\Delta^{-1}\partial_k P_h S_{ik}\\
\qquad \qquad \qquad -P_h\left(\frac{\mu_0}{1+a}\partial_iM\cdot H_{\rm ext}\right)
+\mu^{-1}Z_i-\mu^{-2}\Delta^{-1}\partial_k\HH^h_{ik},\\
(D_t+\mu^{-1})\HH^h_{ij}
=\partial_j Z_i+\mu^{-1}\Delta^{-1}\partial_k P_h Q_{ijk}
+P_h(\HH_{kj}\partial_k u_i)+\C(\HH_{ij}),
 \end{cases}
\end{align}
whose structure is similar to that of \eqref{eq:w}. Fix \(r\in\{2,q\}\).
Arguing as in \eqref{eq:BP_h}--\eqref{eq:w0} for \(Z(0)\) and  applying \eqref{eq:high1}--\eqref{eq:mult} and the boundedness of the Riesz transform on \(L^r(\R^n)\), we obtain
\begin{align*}
\|Z(0)\|_{H^2(\R^n)}
&\le C\big(\|u_0\|_{H^2(\R^n)}+\|\HH_0\|_{H^1(\R^n)}\big)\le C\varpi,\\
\|\Delta^{-1}\Div P_hS\|_{L^2(0,T;L^r(\R^n))}&\le C R^{-1}\|S\|_{L^2(0,T;L^r(\R^n))},\\
\|Z\|_{L^2(0,T;L^r(\R^n))}+\|\Delta^{-1}\Div\HH^h\|_{L^2(0,T;L^r(\R^n))}
&\le C R^{-2}\big(\|(\partial_t Z,\nabla^2 Z)\|_{L^2(0,T;L^r(\R^n))}+\|\nabla\HH^h\|_{L^2(0,T;L^r(\R^n))}\big).
\end{align*}
Then, it follows from Lemma~\ref{lem:heat}, \eqref{eq:sources}, \eqref{eq:force} and Lemma~\ref{lem:high_a} that
\begin{align}
&\|(\partial_t Z,\nabla^2 Z)\|_{L^2(0,T;L^r(\R^n))}\nonumber\\
&\quad\le C\big(\|Z(0)\|_{H^2(\R^n)}
+\|(\nabla\Div u^h,\nabla a^h,f)\|_{L^2(0,T;L^r(\R^n))}+R^{-1}\|S\|_{L^2(0,T;L^r(\R^n))}\big)\nonumber\\
&\qquad+C D(T)\|H_{\rm ext}\|_{L^2(0,T;H^2(\R^n))}+C_{\#}R^{-2}\big(\|(\partial_t Z,\nabla^2 Z)\|_{L^2(0,T;L^r(\R^n))}+\|\nabla\HH^h\|_{L^2(0,T;L^r(\R^n))}\big)\nonumber\\
&\quad\le C_R E+C_{\#}R^{-2}\big(\|(\partial_t Z,\nabla^2 Z)\|_{L^2(0,T;L^r(\R^n))}+\|\nabla\HH^h\|_{L^2(0,T;L^r(\R^n))}\big).\label{eq:Vest}
\end{align}
For $\eqref{eq:Z}_2$, by \eqref{eq:mult}, \eqref{eq:sources}, \eqref{eq:products} and \eqref{eq:commtime}, we have
\begin{align*}
\|\nabla\Delta^{-1}\partial_kP_hQ_{ijk}\|_{L^2(0,T;L^r(\R^n))}
&\le C \|Q\|_{L^2(0,T;L^r(\R^n))}\le C_RD(T)^2,\\
\|\nabla P_h(\nabla u\,\HH)\|_{L^2(0,T;L^r(\R^n))}+\|\nabla\C\HH\|_{L^2(0,T;L^r(\R^n))}
&\le C D(T)^2,\\
\|\nabla u\|_{L^2(0,T;L^\infty(\R^n))}\|\nabla\HH^h\|_{L^\infty(0,T;L^r(\R^n))}
&\le C D(T)^2.
\end{align*}
Thanks to the above three estimates, applying Lemma~\ref{lem:damped} with $\beta=\mu^{-1}$ yields
\begin{align}
\|\nabla\HH^h\|_{L^2(0,T;L^r(\R^n))}
&\le (\frac{\mu}{2})^{1/2}\|\nabla\HH_0^h\|_{L^r(\R^n)}+C\mu\|\nabla^2 Z\|_{L^2(0,T;L^r(\R^n))}+C_R D(T)^2\nonumber\\
&\le C\varpi+C_{\#\#}\|(\partial_t Z,\nabla^2 Z)\|_{L^2(0,T;L^r(\R^n))}+C_R D(T)^2.\label{eq:zh}
\end{align}
Substituting \eqref{eq:zh} into \eqref{eq:Vest}, one obtains
\begin{align*}
\big(1-C_{\#}(1+C_{\#\#})R^{-2}\big)\|(\partial_t Z,\nabla^2 Z)\|_{L^2(0,T;L^r(\R^n))}\le C_R E.
\end{align*}
Since $C_{\#},C_{\#\#}$ are independent of $R$, we can choose $R_2\ge R_1$ such that $C_{\#}(1+C_{\#\#})R_2^{-2}\le1/2$. Then, for $r=2,q$ and $R\ge R_2$, we obtain
\begin{align*}
\|(\partial_t Z,\nabla^2 Z)\|_{L^2(0,T;L^r(\R^n))}+\|\nabla\HH^h\|_{L^2(0,T;L^r(\R^n))}\le C_R E.
\end{align*}
Now we can derive the estimates for $\nabla^2u^h$ and $\partial_t u^h$ by the definition of $Z$, the above estimate, and $\eqref{eq:mechanical}_3$. It follows that
\begin{align*}
\|\nabla^2u^h\|_{L^2(0,T;L^r(\R^n))} &\le \|\nabla^2 Z\|_{L^2(0,T;L^r(\R^n))}+C\|\nabla\HH^h\|_{L^2(0,T;L^r(\R^n))}\le C_R E,\\
\|\partial_t u^h\|_{L^2(0,T;L^r(\R^n))} &\le C\|(\nabla^2u^h,\nabla a^h,\nabla\HH^h,f)\|_{L^2(0,T;L^r(\R^n))}+ C D(T)\|H_{\rm ext}\|_{L^2(0,T;H^2(\R^n))}\le C_R E,
\end{align*}
which prove \eqref{eq:highH}.
Finally, combining \eqref{eq:lowest}, \eqref{eq:high-a} and \eqref{eq:highH} yields \eqref{eq:diss}. 
\end{proof}

Hereafter, we fix $R=R_2$.
We combine the two frequency estimates to bound the velocity and its gradient.
\begin{Lemma}\label{lem:u_H1}
Under the assumptions \eqref{eq:apr}, there exists a constant $C>0$ independent of $T$ such that
\begin{equation}\label{eq:velocity}
\|u\|_{L^\infty(0,T;H^1(\R^n))}+\|\nabla u\|_{L^2(0,T;L^\infty(\R^n))}\le CE.
\end{equation}
\end{Lemma}

\begin{proof}
  Taking the $L^2(\R^n)$ inner product of $\eqref{eq:mechanical}_3$ with $-\Delta u$ and using integration by parts, by \eqref{regu}, we have
\begin{align*}
&\frac12\frac d{dt}\|\nabla u\|_{L^2(\R^n)}^2+\mu\|\Delta u\|_{L^2(\R^n)}^2+(\mu+\xi)\|\nabla\Div u\|_{L^2(\R^n)}^2\\
&=-\int_{\R^n}(\Div\HH-c_0\nabla a+f)\cdot\Delta u\,dx
+\mu_0\int_{\R^n}\frac{(\nabla M)^\top H_{\rm ext}}{1+a}\cdot\Delta u\,dx\\
&\le \frac\mu2\|\Delta u\|_{L^2(\R^n)}^2+C\Big(\|\nabla\HH\|_{L^2(\R^n)}^2+\|\nabla a\|_{L^2(\R^n)}^2+\|f\|_{L^2(\R^n)}^2\Big)+C\|\nabla M\|_{L^\infty(\R^n)}^2\|H_{\rm ext}\|_{L^2(\R^n)}^2.
\end{align*}
Integrating the above inequality over $[0,t]$ and using \eqref{eq:small}, \eqref{eq:sources}, and \eqref{eq:diss}, we obtain
\begin{align*}
\|\nabla u(t)\|_{L^2(\R^n)}^2+\mu\int_0^t\|\Delta u\|_{L^2(\R^n)}^2\,d\tau
&\le\|\nabla u_0\|_{L^2(\R^n)}^2+C\|(\nabla a,\nabla\HH,f)\|_{L^2(0,T;L^2(\R^n))}^2\\
&\quad+CD(T)^2\|H_{\rm ext}\|_{L^2(0,T;L^2(\R^n))}^2\le CE^2.
\end{align*}
Hence, by the Sobolev embeddings $H^1(\R^n)\hookrightarrow L^q(\R^n)$ and $W^{1,q}(\R^n)\hookrightarrow L^\infty(\R^n)$, together with \eqref{eq:basicL2} and \eqref{eq:diss}, we deduce
\begin{align*}
\|u\|_{L^\infty(0,T;H^1(\R^n))}&\le \|u\|_{L^\infty(0,T;L^2(\R^n))}+\|\nabla u\|_{L^\infty(0,T;L^2(\R^n))}\le CE,\\
\|\nabla u\|_{L^2(0,T;L^\infty(\R^n))}
&\le C \big(\|\nabla u\|_{L^2(0,T;L^q(\R^n))}+\|\nabla^2u\|_{L^2(0,T;L^q(\R^n))}\big)\\
&\le C \big(\|\nabla u\|_{L^2(0,T;L^2(\R^n))}+\|\nabla^2u\|_{L^2(0,T;L^2(\R^n))}+\|\nabla^2u\|_{L^2(0,T;L^q(\R^n))}\big)\le CE .
\end{align*}
The proof of Lemma~\ref{lem:u_H1} is complete.
\end{proof}

Recalling \eqref{eq:DT}, we note that it remains to control the $L^{\infty}(0,T;L^2(\R^n)\cap L^q(\R^n))$ norm of $\nabla a$ and $\nabla\HH$ to close the a priori estimates. This is done in the following lemma.
\begin{Lemma}
\label{lem:W1q_grad}
Under the assumptions \eqref{eq:apr}, for $0\le t\le T$, it holds that
\begin{equation}\label{eq:uniformgrad}
\|(\nabla a,\nabla\HH)(t)\|_{L^2(\R^n)\cap L^q(\R^n)}\le CE,
\end{equation}
where $C$ is independent of $t$ and $T$.
\end{Lemma}
\begin{proof}
First, we rewrite $\eqref{eq:mechanical}_1$ as
\begin{align*}
  D_t a = -(1+a)\Div u.
\end{align*}
Since \(1+a>0\), we can set \(\varphi =\nabla\log(1+a)\). Then, from the above equation, we have
\begin{align*}
  D_t\varphi &=-(\nabla u)^\top\varphi -\nabla\Div u.
\end{align*}
Fix \(r \in \{2,q\} \). Multiplying the above equation by $|\varphi|^{r-2}\varphi$ and using integration by parts, we obtain
\begin{align}
\frac1r\frac d{dt}\|\varphi\|_{L^r(\R^n)}^r
&=\frac1r\int_{\R^n}(\Div u)|\varphi|^r\,dx
-\int_{\R^n}\big((\nabla u)^\top\varphi+\nabla\Div u\big)\cdot\varphi|\varphi|^{r-2}\,dx\nonumber\\
&\le C \|\nabla u\|_{L^\infty(\R^n)}\|\varphi\|_{L^r(\R^n)}^r
+C\|\nabla^2u\|_{L^r(\R^n)}\|\varphi\|_{L^r(\R^n)}^{r-1}.\label{eq:sigma}
\end{align}
Similarly, we can derive the estimates for $\nabla\HH$:
\begin{align}
\frac1r\frac d{dt}\|\nabla\HH\|_{L^r(\R^n)}^r
&\le C\|\nabla u\|_{L^\infty(\R^n)}\|\nabla\HH\|_{L^r(\R^n)}^r
+C(1+\|\HH\|_{L^\infty(\R^n)})\|\nabla^2u\|_{L^r(\R^n)}\|\nabla\HH\|_{L^r(\R^n)}^{r-1}.\label{eq:gradH}
\end{align}
For $z\in\{\varphi,\nabla\HH\}$, by $\nabla a=(1+a)\varphi$, \eqref{eq:small} and \eqref{eq:diss}, we have
\begin{align*}
\|z\|_{L^2(0,T;L^r(\R^n))}&\le 2\|(\nabla a,\nabla\HH)\|_{L^2(0,T;L^r(\R^n))}\le CE,\\
\|z\|_{L^\infty(0,T;L^r(\R^n))}&\le 2D(T)\le 2\kappa .
\end{align*}
Integrating \eqref{eq:sigma} and \eqref{eq:gradH} over $[0,t]$ and applying \eqref{eq:small}, \eqref{eq:diss} and \eqref{eq:velocity}, we obtain
\begin{align*}
\|z(t)\|_{L^r(\R^n)}^r
&\le \|z(0)\|_{L^r(\R^n)}^r+C\int_0^T\|\nabla u\|_{L^\infty(\R^n)}\|z\|_{L^r(\R^n)}^r\,d\tau+C(1+C\kappa)\int_0^T\|\nabla^2u\|_{L^r(\R^n)}\|z\|_{L^r(\R^n)}^{r-1}\,d\tau\\
&\le C\varpi^r+C \|z\|_{L^\infty(0,T;L^r(\R^n))}^{r-2}\Big(\|\nabla u\|_{L^2(0,T;L^\infty(\R^n))}\|z\|_{L^2(0,T;L^r(\R^n))}\|z\|_{L^\infty(0,T;L^r(\R^n))}\\
&\qquad\qquad\qquad\qquad\qquad\qquad\quad+\|\nabla^2u\|_{L^2(0,T;L^r(\R^n))}\|z\|_{L^2(0,T;L^r(\R^n))}\Big)\\
&\le C\varpi^r+CE^2\|z\|_{L^\infty(0,T;L^r(\R^n))}^{r-2}.
\end{align*}
With the help of Young's inequality, we arrive at
\begin{align*}
\|z\|_{L^\infty(0,T;L^r(\R^n))}\le CE,
\end{align*}
which together with $\|\nabla a\|_{L^r(\R^n)}\le\frac32\|\varphi \|_{L^r(\R^n)}$ yields
\eqref{eq:uniformgrad}.
This completes the proof of Lemma~\ref{lem:W1q_grad}.
\end{proof}

\begin{Corollary}\label{lem:global}
Let $n=2,3$ and $q$ be some constant satisfying \eqref{qq}. Assume that $(\rho,u,\F,M)$ is the strong solution of \eqref{eq1}--\eqref{2} on $[0,T]$, $0<T<T^*$, with initial data and external field $H_{\rm ext}$ as in Theorem~\ref{Globalexi}.
Then, there exist $\kappa_0>0$ and $C_0>0$, depending only on the parameters in Theorem~\ref{Globalexi}, such that for any $0<T<T^*$, it holds that
\begin{equation}\label{eq:boot}
D(T)\le C_0\Big(\varpi+\|H_{\rm ext}\|_{L^2(0,T;H^2(\R^n))}\Big)+C_0D(T)^2,
\end{equation}
provided that \(D(T)\le\kappa_0.\)
\end{Corollary}
\begin{proof}
By \eqref{eq:basicL2} and the case $r=2$ of \eqref{eq:uniformgrad}, we have
\begin{align*}
\|(a,\HH)\|_{L^\infty(0,T;L^q(\R^n))}&\le C \|(a,\HH)\|_{L^\infty(0,T;H^1(\R^n))}\\
&\le C \big(\|(a,\HH)\|_{L^\infty(0,T;L^2(\R^n))}+\|(\nabla a,\nabla\HH)\|_{L^\infty(0,T;L^2(\R^n))}\big)\le CE .
\end{align*}
By \eqref{eq:uniformgrad} with $r=q$, we thus obtain
\begin{align*}
&\|(a,\HH)\|_{L^\infty(0,T;W^{1,q}(\R^n)\cap H^1(\R^n))}\le C \|(a,\HH)\|_{L^\infty(0,T;H^1(\R^n))}+\|(\nabla a,\nabla\HH)\|_{L^\infty(0,T;L^q(\R^n))}\le CE .
\end{align*}
It follows from \eqref{eq:basicL2}, \eqref{eq:magH2}, \eqref{eq:diss} and \eqref{eq:velocity} that
\begin{align*}
\|u\|_{L^\infty(0,T;H^1(\R^n))}+\|\nabla u\|_{L^2(0,T;L^2(\R^n))}&\le CE,\\
\|\nabla M\|_{L^\infty(0,T;H^2(\R^n))}+\|\nabla^2M\|_{L^2(0,T;H^2(\R^n))}
&\le CE,\\
\|(\nabla a,\nabla\HH,\nabla^2u)\|_{L^2(0,T;L^2(\R^n)\cap L^q(\R^n))}&\le CE .
\end{align*}
Now we choose $\kappa_0>0$ small enough for \eqref{eq:small} and the estimates of Lemmas~\ref{lem:basicL2}--\ref{lem:W1q_grad} to hold. Summing these bounds and using \eqref{eq:DT}, we obtain
\begin{align*}
D(T)\le C_0 E=C_0\Big(\varpi+\|H_{\rm ext}\|_{L^2(0,T;H^2(\R^n))}\Big)+C_0D(T)^2 .
\end{align*}
This completes the proof of Corollary~\ref{lem:global}.
\end{proof}

Finally, we are ready to prove Theorem~\ref{Globalexi}.
\begin{proof}[Proof of Theorem~\ref{Globalexi}]
By the Sobolev embedding for $q>n$ and \eqref{eq:small_ic}, 
\begin{equation*}
  \|\rho_0-1\|_{L^\infty(\R^n)}\le C\varpi\le\frac{1}{2}
\end{equation*}
for sufficiently small $\varepsilon_0>0$.
Given the initial data $(\rho_0,u_0,\F_0,M_0)$ and \(H_{\rm ext}\) satisfying the assumptions of Theorem \ref{Globalexi}, by Theorem~\ref{th11}, there exists a unique strong solution $(\rho,u,\F,M)$ to \eqref{eq1}--\eqref{2} on $[0,\tilde{T})$ for some $\tilde{T}>0$.
Denote its maximal existence time by $T^*$.
By \eqref{regu}, one has $D(t)\in C([0,T^*))$. We set
\begin{align*}
D(0)&=\|(a_0,\HH_0)\|_{W^{1,q}(\R^n)\cap H^1(\R^n)}
+\|u_0\|_{H^1(\R^n)}+\|\nabla M_0\|_{H^2(\R^n)}\le C_{\rm in}\varpi,
\end{align*}
and choose $\kappa$ and $\varepsilon_0$ such that
\begin{align*}
0<\kappa\le\min\{\kappa_0,\frac{1}{2C_0}\},\qquad
\max\{C_{\rm in},2C_0\}\varepsilon_0\le\frac{\kappa}{2}.
\end{align*}
Now we define 
\begin{align*}
\hat{T}=\sup\{T\in(0,T^*):D(t)<\kappa\ \text{for all }0\le t\le T\}.
\end{align*}
Since $D(0)\le \frac{1}{2}\kappa$ and $D(t)$ is continuous, we have $\hat{T}>0$.
For $0<T<\hat{T}$, it follows from Corollary~\ref{lem:global} that 
\begin{align}
D(T)&\le C_0\Big(\varpi+\|H_{\rm ext}\|_{L^2(0,T;H^2(\R^n))}\Big)+C_0\kappa D(T)\nonumber\\
&\le C_0\Big(\varpi+\|H_{\rm ext}\|_{L^2(0,\infty;H^2(\R^n))}\Big)+\frac12 D(T),\nonumber\\
D(T)&\le 2C_0\Big(\varpi+\|H_{\rm ext}\|_{L^2(0,\infty;H^2(\R^n))}\Big)
\le 2C_0\varepsilon_0\le \frac{\kappa}{2}.\label{eq:improved}
\end{align}
If $\hat{T}<T^*$, the continuity gives $D(\hat{T})\le \frac{1}{2}\kappa$. Also, there exists some $\varepsilon>0$ such that \(\hat{T}+\varepsilon<T^*\) and
\begin{align*}
\sup_{0\le t\le\hat{T}+\varepsilon}D(t)\le \frac{3\kappa}{4}<\kappa,
\end{align*}
which contradicts the definition of $\hat{T}$. Thus $\hat{T}=T^*$.

Now we employ the Blow-up criteria as in Theorem \ref{Blowup} to prove that \(T^*=\infty\).  Suppose that  $T^*<\infty$. By \eqref{eq:improved} and $q>n$, for \(0<T<T^* \), it follows that
\begin{align*}
\|(a,\HH)\|_{L^\infty(0,T;L^\infty(\R^n))}\le C D(T)\le C\varepsilon_0.
\end{align*}

\medskip
\noindent\textbf{Case 1: $n=2$.} Take \((s_1,r_1)=(4,4)\). Then \(\frac{2}{s_1}+\frac{2}{r_1}=1\). It follows from the Ladyzhenskaya inequality and \eqref{eq:DT} that 
\begin{align*}
\|\nabla M\|_{L^4(0,T;L^4(\R^2))}^4
&=\int_0^T\|\nabla M\|_{L^4(\R^2)}^4\,dt
\le C\int_0^T\|\nabla M\|_{L^2(\R^2)}^2\|\nabla^2M\|_{L^2(\R^2)}^2\,dt\\
&\le C\|\nabla M\|_{L^\infty(0,T;L^2(\R^2))}^2\|\nabla^2M\|_{L^2(0,T;L^2(\R^2))}^2\le CD(T)^4 .
\end{align*}
Hence,
\begin{align*}
\sup_{0<T<T^*}\Big(\|(a,\HH)\|_{L^\infty(0,T;L^\infty(\R^2))}
+\|\nabla M\|_{L^4(0,T;L^4(\R^2))}\Big)\le C\varepsilon_0,
\end{align*}
which contradicts $\eqref{blowup_cond}_1$.

\medskip
\noindent\textbf{Case 2: $n=3$.} Take $(s_2,r_2)=(s_3,r_3)=(2,\infty)$, so $\frac{2}{s_i}+\frac{3}{r_i}=1$ for $i=2,3$.
For \(h=u,\nabla M\), by the Agmon inequality, we have 
\begin{align*}
  \|h\|_{L^\infty(\R^3)}^2 \le C \|\nabla h\|_{L^2(\R^3)}\|\nabla^2 h\|_{L^2(\R^3)},
\end{align*}
which further yields
\begin{align*}
\|h\|_{L^2(0,T;L^\infty(\R^3))}^2
\le C\|\nabla h\|_{L^2(0,T;L^2(\R^3))}\|\nabla^2h\|_{L^2(0,T;L^2(\R^3))}.
\end{align*}
Hence, by \eqref{eq:DT} and \eqref{eq:improved}, it follows that
\begin{align*}
\|u\|_{L^2(0,T;L^\infty(\R^3))}^2+\|\nabla M\|_{L^2(0,T;L^\infty(\R^3))}^2
&\le C\|(\nabla u,\nabla^2u,\nabla^2M,\nabla^3M)\|_{L^2(0,T;L^2(\R^3))}^2\le CD(T)^2\le C\varepsilon_0^2,
\end{align*}
which contradicts $\eqref{blowup_cond}_2$.
Therefore, we obtain that \(T^*=\infty\).
By \eqref{eq:small} and \eqref{eq:improved},
\begin{align*}
\sup_{0<T<\infty}D(T)\le 2C_0\Big(\varpi+\|H_{\rm ext}\|_{L^2(0,\infty;H^2(\R^n))}\Big),
\end{align*}
which gives \eqref{eq:global_bound}.
The uniqueness and \eqref{regu} on every finite interval \([0,T]\) follow from Theorem \ref{th11}.
The proof of Theorem \ref{Globalexi} is finished.
\end{proof}

\appendix
\renewcommand{\appendixname}{Appendix~\Alph{section}}

\section{Analytic tools}\label{appendix}


In this section, we present a property of the LLG equation and some useful analytic tools which will be frequently used in this paper.
First, we explain the geometric constraint \(|{M}| = 1\).
\begin{Lemma}\label{Mmochang}
  Let $n=2,3$, $u\in\mathcal S$, and $H_{\rm ext}\in L^\infty(0,T;H^2)$. Suppose that $M\in L^\infty(Q_T)$ is a solution to $\eqref{eq1}_4$ satisfying $\nabla M\in L^\infty(0,T;H^2)$ and $|M_0|=1$. Then it holds that $|M|=1$ on $Q_T$.
  Moreover, the following two identities hold:
\begin{align*}
 0 = \Delta |M|^2 = 2|\nabla M|^2 + 2 M\cdot \Delta M, \qquad
M \times (M \times \Delta M) = -|\nabla M|^2 M - \Delta M. 
\end{align*}
  \end{Lemma}
\begin{proof}
The LLG equation $\eqref{eq1}_4$ can be rewritten as
\begin{align*}
   \frac{D{M}}{D t}= 2A\lambda\Delta M
    +2A\lambda|\nabla M|^2M
    +\lambda\mu_0H_{\rm ext}-\lambda\mu_0(M\cdot H_{\rm ext})M
    -2A\gamma M\times\Delta M
    -\gamma\mu_0M\times H_{\rm ext}.
\end{align*}
Let $\phi=|M|^2-1$. Taking the inner product of the above equality with $2M$ and using $2M\cdot\Delta M=\Delta|M|^2-2|\nabla M|^2$, we obtain
\begin{align*}
\partial_t\phi+u\cdot\nabla\phi-2A\lambda\Delta\phi
=\big(4A\lambda|\nabla M|^2-2\lambda\mu_0M\cdot H_{\rm ext}\big)\phi.
\end{align*}
Since \(M_t\in L^\infty(0,T;L^2)\) by \(\eqref{eq1}_4\), we have \(M-M_0\in L^\infty(0,T;L^2)\) and hence \(\phi\in L^\infty(0,T;L^2)\).
Multiplying the above equation by $\phi$ and integrating it over $\mathbb R^n$ by parts, we derive
\begin{align*}
\frac12\frac{d}{dt}\|\phi\|_{L^2}^2
+2A\lambda\|\nabla\phi\|_{L^2}^2
\le C\big(1+\|\nabla u\|_{L^\infty}\big)\|\phi\|_{L^2}^2.
\end{align*}
Since $\phi(0)=0$ and $\nabla u\in L^1(0,T;L^\infty)$, it follows from Gronwall's inequality that $\phi=0$.
The two identities then follow from \(|M|=1\) by easy calculations. 
\end{proof}

Besides, we recall the following important structural identities regarding the deformation tensor \(\mathbb{F}\):
\begin{Lemma}\label{le2.1}
  Let $n=2,3$ and  $(\rho,u,\mathbb{F},M)$ be a strong solution to system~\eqref{eq1} on $[0,T]$. Then the following identities hold for $t\in[0,T]$:
	\begin{align}
		\label{1}
        \begin{cases}
            \ {\rho}\operatorname{det}\mathbb{F}=1,\\
            \ \diver({\rho}\mathbb{F}^{\top})=0,\\
            \ \mathbb{F}^{lj}\pa_l\mathbb{F}^{ik}
            =\mathbb{F}^{lk}\pa_l\mathbb{F}^{ij},
        \end{cases}
	\end{align}
provided that they are initially valid.
\end{Lemma}
\begin{proof}
  See \cite[Proprosition 1]{bib43}.
\end{proof}

\begin{Lemma}
	\label{reH}
Let $\mathbb{H}=\mathbb{F}-\mathbb{I}$. Under the assumptions of Lemma \ref{le2.1}, the following identities hold for all $t\in[0,T]$:
    \begin{equation}
		\label{1.17}
        \begin{cases}
            \ \rho\operatorname{det}(\mathbb{I}+\mathbb{H})=1,\\
            \ \diver\left[\rho(\mathbb{H}+\mathbb{I})^{\top}\right]=0,\\
            \ \pa_k\mathbb{H}^{ij}-\pa_j\mathbb{H}^{ik}
            =\mathbb{H}^{lj}\pa_l\mathbb{H}^{ik}-\mathbb{H}^{lk}\pa_l\mathbb{H}^{ij}.
		\end{cases}
	\end{equation}
These imply
    \begin{equation}
        \label{ph1-825}
        \begin{cases}
        \frac{1}{\rho}=1+\trace \mathbb{H}+h,\\
        \diver \mathbb{H}^{\top}=-\na \rho-\diver ((\rho-1)\mathbb{H}^{\top}),
        \end{cases}
	\end{equation}
where
    \begin{equation*}
        h\triangleq\begin{cases}
        \operatorname{det}\mathbb{H},&n=2,\\
        \frac{1}{2}[(\trace\mathbb{H})^2-\trace(\mathbb{H}^2)]
        +\operatorname{det}\mathbb{H},&n=3.
        \end{cases}
	\end{equation*}
Furthermore, there hold
    \begin{equation}
		\label{ph2-825}
		\begin{cases}
        \trace \mathbb{H}=-\frac{\rho-1}{\rho}-h,\\
        \diver\diver \mathbb{H}=-\De \rho-\diver\diver ((\rho-1)\mathbb{H}).
        \end{cases}
	\end{equation}
\end{Lemma}
\begin{proof}
First, one can easily get \eqref{1.17} from \eqref{1} in Lemma \ref{le2.1}.
Moreover, invoking the following determinant expansion identity
    \begin{equation*}
        \operatorname{det}(\mathbb{I}+\mathbb{H})
        =\begin{cases}
        1+\trace\mathbb{H}+\operatorname{det}\mathbb{H},&n=2,\\
        1+\trace\mathbb{H}+\frac{1}{2}[(\trace\mathbb{H})^2-\trace(\mathbb{H}^2)]+\operatorname{det}\mathbb{H},&n=3,
        \end{cases}
	\end{equation*}
we conclude \eqref{ph1-825}. This combined with a straightforward computation yields \eqref{ph2-825}.
\end{proof}
It follows from $\eqref{ph1-825}_1$ that
    \begin{equation}\label{rho_inv_bound}
        \|\rho^{-1}\|_{L^\infty(\mathbb{R}^n)}
        \leq C\big(1+\|\mathbb{H}\|_{L^\infty(\mathbb{R}^n)}^n\big),
	\end{equation}
where $C$ is some positive constant depending only on $n$.

We need the following lemma to recover $\nabla a$ and $\nabla\HH$ from $\G$ by applying the div-curl decomposition to each row of $\HH$ in Section~\ref{sec:freq}. 
\begin{Lemma}[\textbf{Div-curl identities and estimate}]\label{lem:divcurl}
Let $n=2,3$, $c_0>0$, and $q$ be some constant satisfying \eqref{qq}. Suppose that $(a,\HH)\in W^{1,q}(\R^n)\cap H^1(\R^n)$ satisfies the constraints in \eqref{1.17}. With the notations of Section~\ref{sec:freq}, we have
\begin{align}
\Q\G&=-(1+c_0)\nabla a-\Q\Div(a\HH),\label{eq:QG}\\
\partial_m\HH^{ij}&=\partial_m\partial_j\Delta^{-1}(\Div\HH)^i+\partial_m\partial_k\Delta^{-1}Q_{ijk}.\label{eq:row}
\end{align}
Moreover, there are constants $\delta,C>0$, depending only on $n,q,c_0$, such that if $\|(a,\HH)\|_{L^\infty(\R^n)}\le\delta$, then for $r=2,q$, it holds that
\begin{equation}\label{eq:divcurl_est}
\|(\nabla a,\nabla\HH)\|_{L^r(\R^n)}\le C\|\G\|_{L^r(\R^n)}.
\end{equation}
\end{Lemma}
\begin{proof}
The proof follows the arguments in \cite[Lemma~2.5]{hu2013decay} and \cite[Lemma~5.2]{hu2015boundary}. By $\eqref{1.17}_2$, we have
\begin{align*}
\Div\Div\HH=-\Delta a-\Div\Div(a\HH).
\end{align*}
It follows from the definition of $\G$ that
\begin{align*}
\Div\G
&=\Div\Div\HH-c_0\Delta a=-(1+c_0)\Delta a-\Div\Div(a\HH).
\end{align*}
Applying $\nabla\Delta^{-1}$ to the above identity yields \eqref{eq:QG}.
On the other hand, by the definition of $Q_{ijk}$, we obtain
\begin{align*}
\partial_kQ_{ijk}
&=\partial_k(\partial_k\HH_{ij}-\partial_j\HH_{ik})=\Delta\HH_{ij}-\partial_j(\Div\HH)_i.
\end{align*}
Applying $\partial_m\Delta^{-1}$ to the above identity gives \eqref{eq:row}. 
For $r=2,q$, it follows from \eqref{eq:QG} that
\begin{align*}
(1+c_0)\|\nabla a\|_{L^r(\R^n)}
&\le C\|\G\|_{L^r(\R^n)}
+C\|\Div(a\HH)\|_{L^r(\R^n)}\\
&\le C\|\G\|_{L^r(\R^n)}
+C\|\HH\|_{L^\infty(\R^n)}\|\nabla a\|_{L^r(\R^n)}+C\|a\|_{L^\infty(\R^n)}\|\nabla\HH\|_{L^r(\R^n)}\\
&\le C\|\G\|_{L^r(\R^n)}
+C\delta\|(\nabla a,\nabla\HH)\|_{L^r(\R^n)}.
\end{align*}
By $\eqref{1.17}_3$, we have
\begin{align*}
Q_{ijk}
=\HH_{lj}\partial_l\HH_{ik}
-\HH_{lk}\partial_l\HH_{ij},
\end{align*}
which implies that
\begin{align*}
\|Q\|_{L^r(\R^n)}
\le C\|\HH\|_{L^\infty(\R^n)}\|\nabla\HH\|_{L^r(\R^n)}
\le C\delta\|\nabla\HH\|_{L^r(\R^n)}.
\end{align*}
Thus, using \eqref{eq:row} and $\Div\HH=\G+c_0\nabla a$, we deduce that
\begin{align*}
\|\nabla\HH\|_{L^r(\R^n)}
&\le C\big(\|\Div\HH\|_{L^r(\R^n)}
+\|Q\|_{L^r(\R^n)}\big)\le C\|\G\|_{L^r(\R^n)}
+Cc_0\|\nabla a\|_{L^r(\R^n)}
+C\delta\|\nabla\HH\|_{L^r(\R^n)}\\
&\le C\|\G\|_{L^r(\R^n)}
+C\delta\|(\nabla a,\nabla\HH)\|_{L^r(\R^n)},
\end{align*}
where we have used the preceding estimate for $\nabla a$ in the last inequality. Combining the above estimates, we obtain
\begin{align*}
\|(\nabla a,\nabla\HH)\|_{L^r(\R^n)}
\le C\|\G\|_{L^r(\R^n)}
+C\delta\|(\nabla a,\nabla\HH)\|_{L^r(\R^n)},
\end{align*}
which implies \eqref{eq:divcurl_est}.
\end{proof}

Next, we recall the well-known Gagliardo-Nirenberg inequality:
\begin{Lemma}[\textbf{Gagliardo-Nirenberg Inequality {\cite{GN}}}]~\label{GN}
Let $m$ be a positive integer and $p,q \in [1, +\infty]$.
Suppose that $u \in L^{q}(\mathbb{R}^{n})$ and $\nabla^m u \in L^{p}(\mathbb{R}^{n})$.
Then, for any integer $k \in [0, m-1]$, it holds that
\begin{align}
\label{eq:GN-Rn}
\|\nabla^{k}u\|_{L^{r}(\mathbb{R}^{n})} \leq
C\|\nabla^{m}u\|_{L^{p}(\mathbb{R}^{n})}^{\alpha}\|u\|_{L^{q}(\mathbb{R}^{n})}^{1-\alpha},
\end{align}
where $\frac{k}{m} \leq \alpha \leq 1$ and
\begin{align*}
\frac{1}{r} - \frac{k}{n} = \alpha \left( \frac{1}{p} - \frac{m}{n} \right) + (1-\alpha)\frac{1}{q}.
\end{align*}
In the above, the constant $C > 0$ depends only on $n,m,p,q,k$ and $\alpha$.
Furthermore, we have the following special cases:
\begin{enumerate}
  \item {If $k=0$, $pm < n$ and $q = +\infty$, we additionally require either $u(x) \to 0$ as $|x| \to +\infty$, or $|u|^{q^{\prime}} \in L^{1}$ for some $q^{\prime} \in (0, \infty)$;}
  \item If $1<p<+\infty$ and $m - k - \frac{n}{p}$ is a nonnegative integer, then~\eqref{eq:GN-Rn} holds only for $\alpha \in \left[\frac{k}{m}, 1\right)$.
\end{enumerate}
\end{Lemma}

Moreover, we state the following regularity results on the Lamé system: 
\begin{Lemma}[\textbf{Lamé Estimates}]~\label{lem_lame}
Let $n=2,3$, $1<q<\infty$, and $k$ be an nonnegative integer. Assume $\mu$ and $\xi$ are constants satisfying
$\mu>0$ and $2\mu+\xi>0$.
Suppose that $u\in H^1(\mathbb R^n)$ is the weak solution to the following Lamé system:
\begin{align*}
  -\mu\Delta u-(\mu+\xi)\nabla\operatorname{div}u=F
\quad\text{in}~\mathbb R^n.
\end{align*}
Then there exists a constant $C>0$ depending only on $n,k,q,\mu$, and $\xi$ such that
\begin{enumerate}
  \item {If $F\in W^{k,q}(\mathbb R^n)$, then 
  \begin{align*}
    \|\nabla^{k+2}u\|_{L^q}
    \le C\|\nabla^k F\|_{L^q}.
  \end{align*}}
  \item If $F=\diver f$ with $f=(f_{ij})_{n\times n}$ and $f_{ij}\in L^q$, then
    \begin{equation*}
        \|\na u\|_{L^q}\leq C\|f\|_{L^q}.
	\end{equation*}
  \item If $F=\diver f$ with $f=(f_{ij})_{n\times n}$ and $f_{ij}\in L^2\cap L^\infty$, then
    \begin{equation*}
      \|\na u\|_{BMO}\leq C(\|f\|_{L^2}+\|f\|_{L^\infty}).
    \end{equation*}
\end{enumerate}


\end{Lemma}
\begin{proof}
  See Proposition 2.1-2.2 in \cite{SunWangZhang2011}.
\end{proof}

We next recall a logarithmic Sobolev inequality used in the proof of the blow-up criterion.
\begin{Lemma}[\textbf{Logarithmic type Sobolev inequality}]\label{lem_log}
Let $n=2,3$.
Suppose $f \in W^{1,q}$ with $q\in(n,\infty)$. Then
\begin{align*}
  \|f\|_{L^\infty} \le C\big(1 + \|f\|_{BMO}\ln(e + \|\nabla f\|_{L^q})\big),
\end{align*}
where $C$ depends on $q$ and $n$.
\begin{proof}
  The proof can refer to \cite[Theorem 1]{Kozono2000}.
\end{proof}

\end{Lemma}

Furthermore, we shall make use of the following two fundamental tools in functional analysis, the Lax-Milgram theorem and the Schauder-Tychonoff fixed-point theorem, which will be crucial in proving the local existence of strong solutions.

\begin{Lemma}[\textbf{Lax-Milgram Theorem {\cite{bibGT}}}]\label{Lax-Milgram}
Let $B$ be a bilinear form on a Hilbert space $\mathscr{H}$. $B$ is called bounded if there exists a constant $K > 0$ such that for all $x, y \in \mathscr{H}$,
    \begin{align*}
    |B(x, y)| \leq K\|x\|_{\mathscr{H}}\|y\|_{\mathscr{H}},
    \end{align*}
and coercive if there exists a constant $\nu > 0$ such that for all $x \in \mathscr{H}$,
    \begin{align*}
    B(x, x) \geqslant \nu\|x\|_{\mathscr{H}}^{2}.
    \end{align*}

Suppose that $B$ is a bounded and coercive bilinear form on a Hilbert space $\mathscr{H}$.
Then for every bounded linear functional $F \in \mathscr{H}^{*}$, there exists a unique element $f \in \mathscr{H}$ such that for all $x \in \mathscr{H}$,
\begin{align*}
B(x, f) = F(x).
\end{align*}
\end{Lemma}

\begin{Lemma}[\textbf{Schauder-Tychonoff Theorem {\cite{browder1959}}}]\label{Schauder-Tychonoff}
Let $X$ be a locally convex space and $K$ be a closed convex subset of $X$. If $f: K \to X$ is a continuous map such that $f(K) \subset K$ and $f(K)$ is contained in a compact subset of $X$, then $f$ has a fixed point $p \in K$.
\end{Lemma}

The following commutator estimates are used to control the transport terms in the high-frequency estimates for $a$ and $\mathbb H$ in Section \ref{Globalprove}.
\begin{Lemma}\label{lem:comm}
Let $n=2,3$, $1<r<\infty$, $R\ge1$, $u\in W^{1,\infty}(\R^n)$ and $b\in L^r(\R^n)$. 
Put\begin{align*}
\C b=[P_\ell,u\cdot\nabla]b.
\end{align*} 
Then there exists a constant $C=C(n,r,\chi)$ ($\chi$ is defined as in  Section \ref{sec:freq}) independent of $R$ such that
\begin{align}
\|\C b\|_{L^r(\R^n)}&\le C \|\nabla u\|_{L^\infty(\R^n)}\|b\|_{L^r(\R^n)} .\label{eq:comm}
\end{align}
If $b\in W^{1,r}(\R^n)$, then
\begin{align}
\|\nabla\C b\|_{L^r(\R^n)}&\le C \|\nabla u\|_{L^\infty(\R^n)}\|\nabla b\|_{L^r(\R^n)} .\label{eq:commgrad}
\end{align}
\end{Lemma}
\begin{proof}
For $1\leq j\leq n$, we set $\theta_j(\eta)=\mathrm{i}\eta_j\chi(\eta)$ and define the Fourier multiplier $T_{j,R}$ by
\begin{align*}
\widehat{T_{j,R}b}(\eta)=\theta_j(\frac{\eta}{R})\widehat b(\eta).
\end{align*}
Since $\partial_jP_\ell=RT_{j,R}$ and $\theta_j\in C_c^\infty(\mathbb R^n)$, it follows from \cite[Lemma~2.97]{BCD2011} that
\begin{align*}
\|[\partial_jP_\ell,u_j]b\|_{L^r(\mathbb R^n)}
&=R\|[T_{j,R},u_j]b\|_{L^r(\mathbb R^n)}\leq C\|\nabla u\|_{L^\infty(\mathbb R^n)}
\|b\|_{L^r(\mathbb R^n)},
\end{align*}
where $C$ is independent of $R$. Observing that
\begin{align*}
\mathcal Cb=\sum_{j=1}^n[\partial_jP_\ell,u_j]b-P_\ell(b\operatorname{div}u),
\end{align*}
it follows from the $L^r(\mathbb R^n)$-boundedness of $P_\ell$ that \eqref{eq:comm} holds. For $b\in W^{1,r}(\mathbb R^n)$, we have
\begin{align*}
\partial_i\mathcal Cb
=\mathcal C(\partial_i b)+P_\ell((\partial_i u)\cdot\nabla b)
-(\partial_i u)\cdot\nabla P_\ell b.
\end{align*}
Applying \eqref{eq:comm} to $\partial_i b$ yields \eqref{eq:commgrad}.
\end{proof}

\section{Estimates for linear evolution equations}\label{sec:linear}
We use the following maximal regularity estimate for the heat equation to control the time and the second-order spatial derivatives of the effective velocities \(w\) and \(Z\) in Section \ref{Globalprove}.
\begin{Lemma}\label{lem:heat}
Let $n=2,3$ and $q$ be some constant satisfying \eqref{qq}. Set $r\in\{2,q\}$, $\nu>0$ and $0<T<\infty$. Let $V_0\in H^2(\R^n)$, $J\in L^2(0,T;L^r(\R^n))$, and $V$ be the mild solution of
\begin{align*}
  \begin{cases}
    \partial_tV-\nu\Delta V=J\quad\text{in }(0,T)\times\R^n,\\
    V(0)=V_0 .
  \end{cases}
\end{align*}
Then, there exists a constant $C>0  $ depending only on $n,\nu$, and $r$ such that
\begin{equation}\label{eq:heat}
\|(\partial_tV,\nabla^2V)\|_{L^2(0,T;L^r(\R^n))}\le C\big(\|V_0\|_{H^2(\R^n)}+\|J\|_{L^2(0,T;L^r(\R^n))}\big).
\end{equation}
\end{Lemma}
\begin{proof}
We decompose $V=V_1+V_2$, where
\begin{align*}
    V_1(t)=e^{\nu t\Delta}V_0,\qquad
    V_2(t)=\int_0^t e^{\nu(t-s)\Delta}J(s)\,ds.
\end{align*}
On one hand, by Plancherel's theorem, we have
\begin{align*}
    \int_0^T\|\nabla^2V_1(t)\|_{H^1(\mathbb R^n)}^2\,dt
    \leq\int_{\mathbb R^n}(1+|\eta|^2)|\eta|^4|\widehat V_0(\eta)|^2
    \int_0^\infty e^{-2\nu t|\eta|^2}\,dt\,d\eta\leq \frac{C}{\nu}\|V_0\|_{H^2(\mathbb R^n)}^2.
\end{align*}
For $r=2,q$, since $H^1(\mathbb R^n)\hookrightarrow L^r(\mathbb R^n)$, it follows that
\begin{align*}
    \|\nabla^2V_1\|_{L^2(0,T;L^r(\mathbb R^n))}
    \leq C \|V_0\|_{H^2(\mathbb R^n)}.
\end{align*}
On the other hand, applying the maximal regularity estimate for the heat equation in \cite[Lemma~2.6]{DFP2020} after rescaling the time variable, we obtain
\begin{align*}
    \nu\|\nabla^2V_2\|_{L^2(0,T;L^r(\mathbb R^n))}
    \leq C_r\|J\|_{L^2(0,T;L^r(\mathbb R^n))}.
\end{align*}
Combining the above estimates with $\partial_tV=\nu\Delta V+J$ yields \eqref{eq:heat}.
\end{proof}

The next lemma provides $L^2$-in-time estimates for $\nabla a^h$ and $\nabla\mathbb H^h$ by exploiting the damping terms in the corresponding transport equations.
\begin{Lemma}\label{lem:damped}
Let $n=2,3$, $2\le r<\infty$, $0<T<\infty$, and $\beta>0$. Assume
\begin{align*}
u\in L^2(0,T;W^{1,\infty}(\R^n)),\quad J\in L^2(0,T;W^{1,r}(\R^n)),\quad b_0\in W^{1,r}(\R^n).
\end{align*}
Suppose that $b\in C([0,T];W^{1,r}(\R^n))$ satisfies
\begin{align*}
  \begin{cases}
    \partial_t b+u\cdot\nabla b+\beta b=J\quad\text{in }(0,T)\times\R^n,\\
     b(0)=b_0.
  \end{cases}
\end{align*}
Then there is a constant $C=C(n,r)$ such that
\begin{align}
\|\nabla b\|_{L^2(0,T;L^r(\R^n))}
&\le (2\beta)^{-1/2}\|\nabla b_0\|_{L^r(\R^n)}
+\beta^{-1}\|\nabla J\|_{L^2(0,T;L^r(\R^n))}\nonumber\\
&\quad+C\beta^{-1}\|\nabla u\|_{L^2(0,T;L^\infty(\R^n))}
\|\nabla b\|_{L^\infty(0,T;L^r(\R^n))}.
\label{eq:trans}
\end{align}
\end{Lemma}
\begin{proof}
The proof of this lemma is inspired by \cite[Section 5]{pan2019global}. We differentiate the equation with respect to $x_i$ to obtain
\begin{align}\label{eq:nabla_b}
    \partial_t\partial_i b+u\cdot\nabla\partial_i b+\beta\partial_i b
    =\partial_i J-(\partial_i u)\cdot\nabla b.
\end{align}
Multiplying \eqref{eq:nabla_b} by $|\nabla b|^{r-2}\partial_i b$, summing over $i$, and integrating it by parts over $\mathbb R^n$, we obtain
\begin{align}\label{eq:nabla_b_energy}
    \frac{1}{r}\frac{d}{dt}\|\nabla b\|_{L^r(\mathbb R^n)}^r
    +\beta\|\nabla b\|_{L^r(\mathbb R^n)}^r
    \leq\big(\|\nabla J\|_{L^r(\mathbb R^n)}
    +C\|\nabla u\|_{L^\infty(\mathbb R^n)}\|\nabla b\|_{L^r(\mathbb R^n)}\big)
    \|\nabla b\|_{L^r(\mathbb R^n)}^{r-1}.
\end{align}
To justify the above calculation, we first apply $P_\ell$ to \eqref{eq:nabla_b}. Since $P_\ell$ commutes with spatial derivatives and $P_\ell f\to f$ in $L^r(\mathbb R^n)$ as $R\to\infty$ for any $f\in L^r(\mathbb R^n)$, we have
\begin{align*}
    [P_\ell,u\cdot\nabla]f\to0
    \quad\text{in }L^r(\mathbb R^n)\quad\text{as }R\to\infty
\end{align*}
for any $f\in C_c^\infty(\mathbb R^n)$ and a.e. $t\in(0,T)$. By Lemma \ref{lem:comm}, it follows that
\begin{align*}
    \|[P_\ell,u\cdot\nabla]f\|_{L^r(\mathbb R^n)}
    \leq C\|\nabla u\|_{L^\infty(\mathbb R^n)}\|f\|_{L^r(\mathbb R^n)},
\end{align*}
where $C$ is independent of $R$. Hence, by the density of $C_c^\infty(\mathbb R^n)$ in $L^r(\mathbb R^n)$ and the dominated convergence theorem, we obtain
\begin{align*}
    [P_\ell,u\cdot\nabla]\nabla b\to0
    \quad\text{in }L^1(0,T;L^r(\mathbb R^n))\quad\text{as }R\to\infty.
\end{align*}
This allows us to pass to the limit in the corresponding energy identity.

For $\delta>0$, dividing \eqref{eq:nabla_b_energy} by $(\|\nabla b\|_{L^r(\mathbb R^n)}^r+\delta^r)^{\frac{r-1}{r}}$ yields
\begin{align*}
    &\frac{d}{dt}\big(\|\nabla b\|_{L^r(\mathbb R^n)}^r+\delta^r\big)^{\frac{1}{r}}
    +\beta\big(\|\nabla b\|_{L^r(\mathbb R^n)}^r+\delta^r\big)^{\frac{1}{r}}\leq\|\nabla J\|_{L^r(\mathbb R^n)}
    +C\|\nabla u\|_{L^\infty(\mathbb R^n)}\|\nabla b\|_{L^r(\mathbb R^n)}
    +\beta\delta.
\end{align*}
Multiplying the above inequality by $e^{\beta t}$, integrating it over $(0,t)$, and letting $\delta\to0$, one has
\begin{align*}
    \|\nabla b(t)\|_{L^r(\mathbb R^n)}
    &\leq e^{-\beta t}\|\nabla b_0\|_{L^r(\mathbb R^n)}+\int_0^t e^{-\beta(t-s)}
    \big(\|\nabla J(s)\|_{L^r(\mathbb R^n)}
    +C\|\nabla u(s)\|_{L^\infty(\mathbb R^n)}
    \|\nabla b(s)\|_{L^r(\mathbb R^n)}\big)\,ds.
\end{align*}
Taking the $L^2(0,T)$ norm on both sides and using Young's convolution inequality give \eqref{eq:trans}.
\end{proof}

\section*{Acknowledgements}
This work was partially supported by National Key R\&D Program of China (No. 2021YFA1002900) and Guangdong Provincial Key Laboratory of Applied Mathematics and Artificial Intelligence (No. 2026B1212020015).

\bigskip

{\bf Data Availability:} No data was used for the research described in the article.

\bigskip

{\bf Conflict of Interest:} The authors declare that they have no conflict of interest.


\end{document}